\documentclass[11pt,leqno,twoside]{amsart}
\usepackage[T1]{fontenc}
\usepackage[utf8]{inputenc}
\usepackage{amssymb,amsmath,amsthm,mathtools,mathrsfs}
\usepackage{a4,indentfirst,latexsym}
\usepackage{lmodern,microtype}
\usepackage{cite,enumitem}
\usepackage{xcolor}
\usepackage{tikz}
\usetikzlibrary{arrows.meta}
\usepackage{comment}
\newif\ifmarkrevisions
\markrevisionsfalse
\definecolor{revisionblue}{RGB}{0,58,162}
\DeclareRobustCommand{\revisioncolor}{\ifmarkrevisions\color{revisionblue}\fi}

\usepackage[colorlinks=true,urlcolor=blue,
citecolor=red,linkcolor=blue,linktocpage,pdfpagelabels,
bookmarksnumbered,bookmarksopen]{hyperref}
\usepackage[english]{babel}
\usepackage[left=2.61cm,right=2.61cm,top=2.72cm,bottom=2.72cm]{geometry}
\usepackage[hyperpageref]{backref}

\newtheorem{theorem}{Theorem}[section]
\newtheorem{proposition}[theorem]{Proposition}
\newtheorem{lemma}[theorem]{Lemma}
\newtheorem{corollary}[theorem]{Corollary}
\newtheorem{assumption}[theorem]{Assumption}
\newtheorem{maintheorem}{Theorem}

\theoremstyle{remark}
\newtheorem{remark}[theorem]{Remark}

\newcommand{\R}{\mathbb R}
\newcommand{\C}{\mathbb C}
\newcommand{\I}{\mathrm i}
\newcommand{\dd}{\,\mathrm{d}}
\newcommand{\Div}{\operatorname{div}}

\newcommand{\cV}{\mathcal V}

\newcommand{\cQ}{\mathcal Q}

\numberwithin{equation}{section}
\setlist[enumerate]{leftmargin=*,itemsep=2pt,topsep=4pt}

\title{High-Contrast Thermoelastic Resonances}

\author[I. Arkoudis]{Ioannis Arkoudis}
\author[M. Sini]{Mourad Sini}

\address[I. Arkoudis]{\newline\indent
	{Institute of Mathematics,
		\newline\indent
		Polish Academy of Sciences,
		\newline\indent
		ul. \'Sniadeckich 8, 00-656 Warsaw, Poland
	}
}
\email{\href{mailto:jarkoudis@impan.pl}{jarkoudis@impan.pl}}

\address[M. Sini]{\newline\indent
	{RICAM, Austrian Academy of Sciences,
		\newline\indent
		Altenbergerstrasse 69, 4040 Linz, Austria
	}
}
\email{\href{mailto:mourad.sini@oeaw.ac.at}{mourad.sini@oeaw.ac.at}}


\hypersetup{hidelinks}
\begin{document}
\begin{abstract}
We study scattering resonances of a thermoelastic inclusion whose
elastic moduli, density and two coupling coefficients grow as
$\tau^{-1}$, with fixed thermal conductivity and diffusivity.
We characterize resonances as poles of the inverse of the outgoing transmission pencil and obtain two asymptotic regimes as $\tau\to0$.
(i) \emph{Wavelength-scale resonances.} For a bounded connected Lipschitz inclusion in two or three dimensions, each admissible positive eigenfrequency of traction-free incompressible elasticity generates as many resonances as its multiplicity. The limiting temperature $\theta_0$ provides the pressure $p=\gamma_-\theta_0$ that enforces incompressibility. If the pressures of the eigenspace belong to $H^1$, which is the case for inclusions of class $C^{2,1}$, an effective matrix characterizes the first-order complex shifts and strictly positive widths of order $\tau$.
(ii) \emph{Subwavelength resonances.} For three-dimensional inclusions with connected boundary and exterior, the static exterior elastic stiffness on rigid motions gives rise to resonances of order $\sqrt{\tau}$. In a coupled exterior, a nonzero resultant force produces a rigid-mode width of order $\tau^{3/4}$. For force-free modes, exterior compression determines the width coefficient at order $\tau$.
Thermal relaxation poles lie near $-i\tau\sigma$ for each fixed eigenvalue $\sigma$ of the conductivity--capacity problem, whose effective capacity is determined by elastic compliance.
For a planar disk, the constant-temperature mode has the relaxation scale $\tau/|\log\tau|$.
\end{abstract}

\maketitle

\section{Introduction}
It is well known that a wave, in general, can remain concentrated near a scatterer long after the incident pulse has passed or the source has stopped emitting. The oscillations that persist and the rate at which they decay are described by scattering resonances. Mathematically, these resonances are the poles of the inverse of the operator associated with the outgoing problem, as a function of the frequency. With the time convention $e^{-\I zt}$, a resonance $z$ corresponds to a state oscillating at frequency $\operatorname{Re}z$ and decaying at rate $-\operatorname{Im}z$ \cite{Zworski2017}. Resonances close to the real axis thus correspond to long-lived oscillations. One source of long-lived oscillations is geometric confinement. In a transmission problem with slower interior wave speed, for example, rays can undergo successive internal reflections near the interface, giving
rise to resonances close to the real axis at high frequency
\cite{PopovVodev}. Rayleigh surface waves also generate such resonances
in the exterior Neumann problem of linear elasticity
\cite{StefanovVodev1994,VP-95,VP-96}.

Material contrast provides another way to confine energy \cite{J19}. It can produce long-lived oscillations in a single inclusion even when its diameter is much smaller than the wavelength in the surrounding medium. A characteristic example of such a subwavelength resonance is the gas bubble in water considered by Minnaert \cite{Minnaert1933}, where the compressibility of the gas and the inertia of the surrounding liquid determine the frequency of radial pulsation. A rigorous derivation, for bubbles of general shape, was given by Ammari, Fitzpatrick, Gontier, Lee and Zhang \cite{AmmariEtAl2018}, see also \cite{ADHO, AZ-17}, who obtained the resonant frequency and justified the monopole approximation by combining layer potentials with Gohberg--Sigal theory. For several bubbles the corresponding modes interact through the capacitance matrix, which enters the leading coefficients of the finite-dimensional reduction of Feppon and Ammari \cite{FepponAmmari2022}. From the resolvent viewpoint, Li and Sini showed that the Minnaert resonance is indeed a pole of the acoustic Hamiltonian and that it emerges from the zero Neumann eigenvalue of the inclusion \cite{LiSiniMinnaert,LiSiniAcoustic}, and that positive interior Neumann eigenfrequencies also generate resonance clusters, called Fabry--P\'erot resonances, whose locations and widths they obtained through a variational reduction of the Lippmann--Schwinger equation \cite{LiSiniAcoustic}.

In elasticity, the role of the zero Neumann eigenvalue is played by the rigid motions. These rigid motions underlie the dipolar
resonances studied by Li and Zou \cite{LiZou}, see also \cite{LX} and the three-dimensional subwavelength reduction of Chen, Gao, Li and Ren \cite{ChenEtAl}, in which an exterior Dirichlet-to-Neumann (DtN) map determines a matrix on the rigid-motion space. Li and Sini \cite{LiSiniLame2026} treated the positive Neumann spectrum and the rigid-motion kernel within the same three-dimensional Lam\'e transmission problem, obtaining both wavelength-scale clusters and a classification of subwavelength widths. These results are three-dimensional. In two dimensions the exterior field at zero frequency behaves differently already in pure elasticity, as the logarithmic terms in the analysis of circular planar inclusions by Ren and Gao \cite{RenGao} illustrate. A different, but related, notion of resonant behavior in elasticity is discussed by Diao, Tang and Liu in \cite{DRL}.

The present paper concerns high-contrast resonances in linear
thermoelasticity. In the time-harmonic formulation of Biot's model
\cite{Biot1956}, the divergence of the displacement enters the heat
equation and the temperature gradient enters the equation of motion.
This coupling attenuates the longitudinal waves, while shear waves
propagate with zero temperature variation \cite{DassiosKostopoulos}.
Exterior thermoelastic problems have been studied by means of modified Green functions \cite{ArgyropoulosArgyropoulouKiriaki2018}, time-domain
boundary integral methods \cite{HsiaoSanchezVizuet2020} and an exact
planar DtN condition \cite{WangLiXuYin2025}.

Here, we consider one bounded connected inclusion $D$ whose elastic moduli, density and both thermoelastic coupling coefficients scale as $\tau^{-1}$, while its thermal conductivity and diffusivity remain fixed. Multiplied by $\tau$, the interior equation of motion is independent of $\tau$, whereas the coefficient of $\operatorname{div}u$ in the interior heat equation is proportional to $z/\tau$. We identify the interior eigenvalue problem governing the positive limiting frequencies and determine how radiation and heat conduction contribute to the corresponding resonance widths. Near zero, we study the resonances associated with rigid motions and thermal relaxation.

Under the coefficient hypotheses of Section~\ref{c:setup-model}, a
\emph{thermoelastic scattering resonance} is a pole of
$z\mapsto\mathscr A_\tau(z)^{-1}$, where $\mathscr A_\tau(z)$ is the
operator of the outgoing transmission problem, continued holomorphically
to complex $z$ in Sections~\ref{c:fred-section}
and~\ref{sec:zero-audited}.
Equivalently, the homogeneous problem admits a nonzero outgoing state at
$z$. For fixed $D$, we call resonances $z(\tau)$ \emph{wavelength-scale}
if $z(\tau)\to\omega>0$ and \emph{subwavelength} if $z(\tau)\to0$ as
$\tau\to0$. The term subwavelength refers to the exterior elastic
wavelength. These resonances include thermal relaxation poles, whose
leading term is purely imaginary. At a positive limiting frequency, the
heat equation gives $\Div u=0$ in the limit, and $\gamma_-\theta$ becomes
the pressure of the incompressible elastic eigenproblem in our first
theorem.

\begin{maintheorem}[Wavelength-scale resonances in two and three dimensions]\label{main:wavelength}
Let $D\subset\mathbb R^d$, $d\in\{2,3\}$, be a bounded connected Lipschitz domain satisfying the material hypotheses of Section~\ref{c:setup-model}. Let $\omega>0$ lie in an admissible
outgoing neighborhood of Section~\ref{c:fred-section}, and suppose that the
traction-free incompressible elastic eigenproblem
\[
 -\mu_-\Delta e+\nabla p=\rho_-\omega^2e,\qquad
 \Div e=0\ \text{in }D,\qquad
 (2\mu_-\varepsilon(e)-pI)\nu=0\ \text{on }\partial D
\]
has displacement eigenspace of dimension $N$. A sufficiently small fixed
disk about $\omega$ contains exactly $N$ resonances for all sufficiently
small $\tau$, counted with algebraic multiplicity. They converge to
$\omega$, and the limiting temperature is $p/\gamma_-$. Compact subsets
of the admissible neighborhood disjoint from the limiting spectrum contain
no resonances for small $\tau$. If the eigenspace pressures belong to
$H^1(D)$, the resonances can be labeled so that
\[
 z_j(\tau)=\omega-\frac{\tau}{2\omega}\varkappa_j+o(\tau)
 \quad\text{as }\tau\to0,
 \qquad \operatorname{Im}\varkappa_j>0,\quad 1\le j\le N,
\]
where the $\varkappa_j$ are the eigenvalues of the matrix
in \eqref{eq:te-effective-H-explicit}. For $N=1$ the resonance near $\omega$ is simple.
\end{maintheorem}

\begin{figure}[htbp]
\centering
\begin{tikzpicture}[
  x=1cm,y=1cm,font=\small,inner sep=1.5pt,
  axis/.style={line width=.52pt,dash pattern=on .62pt off 2pt,
               -{Stealth[length=2mm,width=1.55mm]}},
  guide/.style={line width=.45pt,dash pattern=on .6pt off 2pt},
  width mark/.style={line width=.44pt,
               {Stealth[length=1.35mm,width=1mm]}-{Stealth[length=1.35mm,width=1mm]}},
  key/.style={anchor=west,font=\footnotesize,inner sep=0pt}]
  \draw[axis] (-1.68,0) -- (10.45,0) node[above left,yshift=2pt] {$\operatorname{Re}z$};
  \draw[axis] (0,-1.34) -- (0,1.93) node[below right,xshift=2pt] {$\operatorname{Im}z$};
  \node[above left,xshift=-1pt,yshift=1pt] at (0,0) {$0$};
  \draw[guide] (-1.68,-.81) -- (10.45,-.81);
  \draw[width mark] (9.17,0) -- (9.17,-.81)
     node[midway,right=1.5pt] {$\Theta(\tau)$};
  \foreach \x/\j in {1.38/1,3.54/2,5.92/3,8.10/4}{
    \fill[blue] (\x,0) circle[radius=1.65pt];
    \node[above=1.3pt] at (\x,0) {$\omega_{\j}$};
  }
  \foreach \x/\y in {1.30/-.48,3.38/-.39,3.54/-.64,3.68/-.26,
                      5.79/-.56,6.03/-.35,8.03/-.28,8.23/-.51}{
    \fill[red] (\x,\y) circle[radius=1.65pt];
  }
  \draw[line width=.42pt] (6.13,.83) rectangle (10.45,1.84);
  \fill[red]  (6.38,1.565) circle[radius=1.65pt];
  \fill[blue] (6.38,1.105) circle[radius=1.65pt];
  \node[key] at (6.65,1.565) {Scattering resonances};
  \node[key] at (6.65,1.105) {Limiting eigenfrequencies};
\end{tikzpicture}
\caption{Wavelength-scale resonance clusters for pressures in $H^1(D)$ (Theorem~\ref{main:wavelength}).}\label{fig:te-wavelength}
\end{figure}
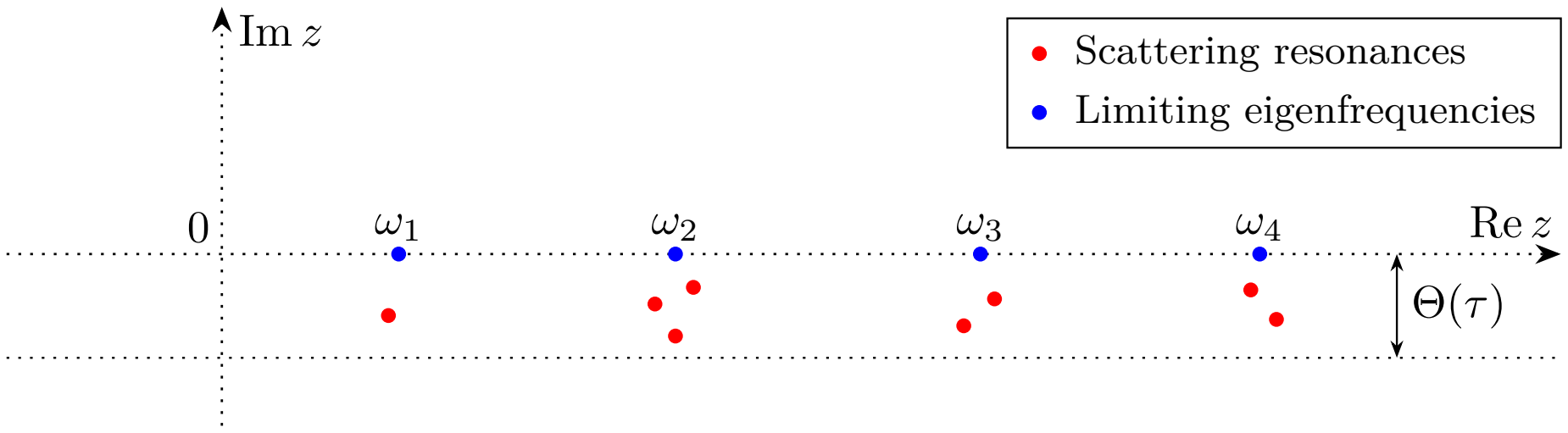

Admissibility excludes double roots of the exterior longitudinal
dispersion relation and, when the exterior has bounded components, the
cavity frequencies specified in Section~\ref{c:fred-section}. The count
and the first-order formula are proved in
Theorems~\ref{c:sp-resonance-count}
and~\ref{thm:te-first-order-resonances}. The imaginary part of the
effective matrix is the sum of the contributions of shear radiation and
of heat dissipation inside and outside the inclusion
(Proposition~\ref{prop:te-positive-damping}). Figure~\ref{fig:te-wavelength}
shows the resonance clusters schematically.

Near zero, the factor $z/\tau$ in the heat equation makes the
limiting problem depend on the scale of $z$ relative to $\tau$.
In three dimensions, at frequencies of order $\tau$ the limit is governed by the
conductivity--capacity eigenproblem \eqref{eq:te-slow-eigenproblem}.
We denote its eigenvalues by $0<\sigma_1\le\sigma_2\le\cdots$.
At frequencies of order $\sqrt\tau$, the limit is governed by the
static exterior elastic stiffness on the space of rigid motions. These
scales give rise to the following two families of resonances.

\begin{maintheorem}[Subwavelength resonances in three dimensions]\label{main:subwavelength}
Let $D\subset\mathbb R^3$ be a bounded Lipschitz domain with connected
boundary and connected exterior, under the hypotheses of
Section~\ref{sec:zero-audited}. On a fixed sheet of $\sqrt z$, the following counts hold with algebraic multiplicity.
\begin{enumerate}[label=\textup{(\roman*)},leftmargin=*]
\item Each fixed eigenvalue $\sigma>0$ of the conductivity--capacity
problem \eqref{eq:te-slow-eigenproblem}, of multiplicity $m$, gives
exactly $m$ resonances near $-\I\sigma$ in the scaled variable $z/\tau$.
They satisfy
\[
z_j(\tau)=-\I\tau\sigma+O(\tau^{3/2})
 \quad\text{as }\tau\to0,\qquad 1\le j\le m.
\]
\item Suppose the exterior coupling is nonzero (i.e.\ $\gamma_+\ne 0$), as in~\eqref{c:setup-coefficients}. Each eigenvalue $\kappa=\nu^2$
of the static exterior elastic stiffness matrix $K$ on mass-normalized
rigid motions gives exactly $m_\kappa=\dim\ker(K-\kappa I)$ resonances near $\nu>0$ in
the variable $z/\sqrt\tau$. On this eigenspace let $0\le d_1\le\cdots\le d_{m_\kappa}$ be the eigenvalues
of the Gram matrix of the resultant force. Then
\[
 z_j(\tau)=\nu\sqrt\tau+(1-\I)\frac{\beta_+d_j}{2\sqrt\nu}\,\tau^{3/4}+O(\tau)
 \quad\text{as }\tau\to0,\qquad 1\le j\le m_\kappa,
\]
with $\beta_+>0$ given by \eqref{eq:z-exterior-constants}. On the
force-free subspace of dimension $m_\kappa^{(0)}$, the expansion becomes
\[
 z_j(\tau)=\nu\sqrt\tau-\frac{\I b_j}{2}\,\tau+o(\tau)
 \quad\text{as }\tau\to0,\qquad 1\le j\le m_\kappa^{(0)},
\]
where the $b_j\ge0$ are the eigenvalues of the compressed thermal
dissipation form \eqref{eq:z-B}.
\end{enumerate}
\end{maintheorem}

\begin{figure}[htbp]
\centering
\begin{tikzpicture}[
  x=1cm,y=1cm,font=\small,inner sep=1.5pt,
  axis/.style={line width=.52pt,dash pattern=on .62pt off 2pt,
               -{Stealth[length=2mm,width=1.55mm]}},
  guide/.style={line width=.45pt,dash pattern=on .6pt off 2pt},
  width mark/.style={line width=.44pt,
               {Stealth[length=1.35mm,width=1mm]}-{Stealth[length=1.35mm,width=1mm]}},
  key/.style={anchor=west,font=\footnotesize,inner sep=0pt}]
  \draw[axis] (-1.68,0) -- (10.45,0) node[above left,yshift=2pt] {$\operatorname{Re}z$};
  \draw[axis] (0,-2.14) -- (0,1.93) node[below right,xshift=2pt] {$\operatorname{Im}z$};
  \node[above left,xshift=-1pt,yshift=1pt] at (0,0) {$0$};
  \foreach \j/\y/\dx/\dy in {1/-.49/-.143/-.023,2/-1.10/-.15/.035,3/-1.75/-.14/-.04}{
    \node[left=1pt] at (-.29,\y) {$-\mathrm i\tau\sigma_{\j}$};
    \draw[guide] (0,\y) circle[radius=.242cm];
    \fill[blue] (0,\y) circle[radius=1.65pt];
    \fill[red] (\dx,{\y+\dy}) circle[radius=1.65pt];
  }
  \node[right=1pt] at (.32,-1.10) {$O(\tau^{3/2})$};
  \draw[guide] (2.24,0) -- (3.52,-1.28) -- (3.99,-1.28);
  \draw[width mark] (3.99,0) -- (3.99,-1.28)
     node[midway,right=1.5pt] {$\Theta(\tau^{3/4})$};
  \fill[blue] (2.24,0) circle[radius=1.65pt];
  \fill[red] (3.52,-1.28) circle[radius=1.65pt];
  \node[above=1.3pt] at (2.24,0) {$\nu_1\sqrt{\tau}$};
  \node at (3.38,-1.83) {$d_j>0$};
  \draw[guide] (7.41,0) -- (7.41,-.64) -- (7.92,-.64);
  \draw[width mark] (7.92,0) -- (7.92,-.64)
     node[midway,right=1.5pt] {$\Theta(\tau)$};
  \fill[blue] (7.41,0) circle[radius=1.65pt];
  \fill[red] (7.41,-.64) circle[radius=1.65pt];
  \node[above=1.3pt] at (7.41,0) {$\nu_2\sqrt{\tau}$};
  \node at (7.86,-1.83) {$d_j=0,\ b_j>0$};
  \draw[line width=.42pt] (6.13,.83) rectangle (10.45,1.84);
  \fill[red]  (6.38,1.565) circle[radius=1.65pt];
  \fill[blue] (6.38,1.105) circle[radius=1.65pt];
  \node[key] at (6.65,1.565) {Scattering resonances};
  \node[key] at (6.65,1.105) {Leading-order locations};
\end{tikzpicture}
\caption{Thermal relaxation poles and rigid-mode resonances (Theorem~\ref{main:subwavelength}).}\label{fig:te-subwavelength}
\end{figure}
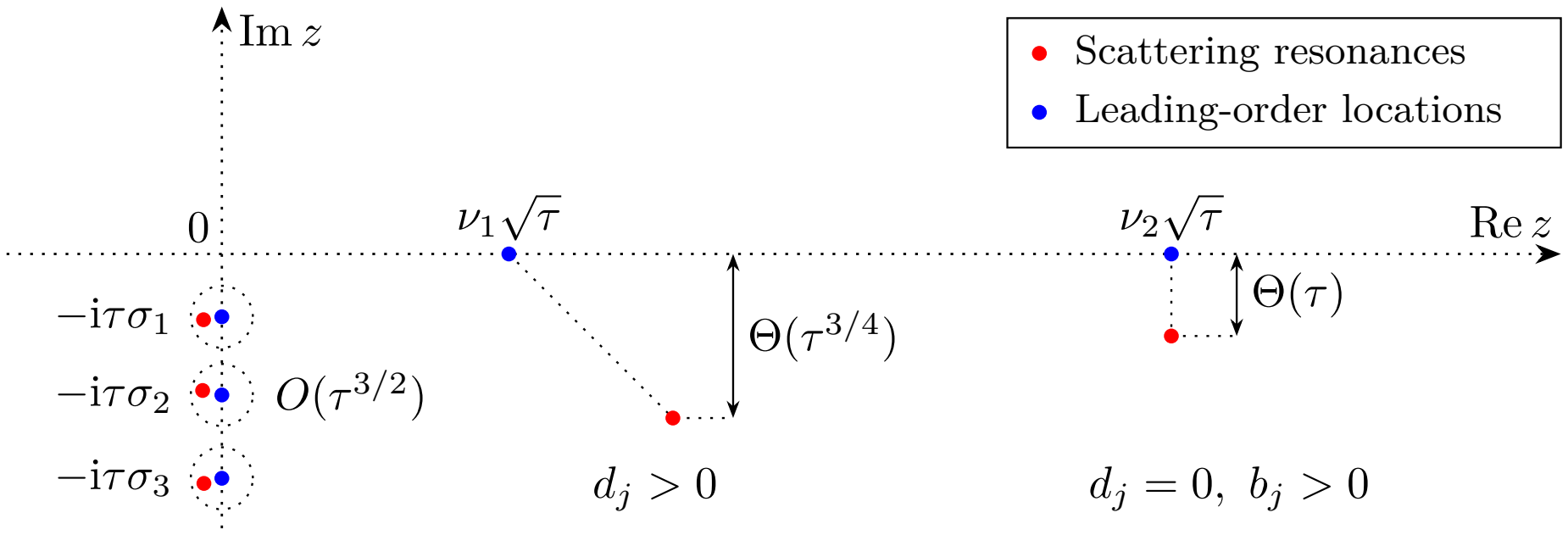

Theorem~\ref{main:subwavelength} is proved in Theorems~\ref{thm:z-slow3}
and~\ref{thm:z-rigid3} and Proposition~\ref{prop:z-forcefree-next}.
In (ii), for a rigid boundary displacement, the quadratic form of $K$
gives the elastic energy of its decaying exterior extension, and the
resultant, defined in~\eqref{eq:z-force}, is the total force that this field exerts on the exterior.
When that force vanishes, the divergence of the static exterior field
drives the temperature correction that determines $b_j$. Figure~\ref{fig:te-subwavelength}
shows the two families schematically near the origin. For each fixed
$\sigma_j$, the dotted disk about $-\I\tau\sigma_j$ has radius
$O(\tau^{3/2})$ and contains the corresponding thermal poles.

At the wavelength scale, thermoelastic coupling enforces
incompressibility (Theorem~\ref{main:wavelength}).
Near zero, Theorem~\ref{main:subwavelength} shows that rigid oscillations
and thermal relaxation occur on asymptotically distinct scales in three
dimensions. The separation concerns the frequency scales and not the fields. Every limiting thermal mode
induces elastic strain (Proposition~\ref{prop:te-joint-zero-kernel}),
while exterior heat diffusion can dominate the damping of rigid modes
whose leading interior temperature vanishes
(Lemma~\ref{lem:z-rigid-temperature} and
Theorem~\ref{main:subwavelength}\textup{(ii)}).

The proofs of Theorems~\ref{main:wavelength} and~\ref{main:subwavelength}
eliminate the exterior field and count zeros of a reduced determinant, as
in the acoustic modal decomposition of Feppon and Ammari
\cite{FepponAmmari2022} and the elastic variational reductions of
\cite{ChenEtAl,LiSiniLame2026}. The choice of the space on which to reduce
the problem is different here because the mechanical and thermal equations
retain different powers of $\tau$. At a fixed positive frequency, the energy
estimate controls only $\sqrt\tau\,\nabla\theta$, but the divergence
inf--sup estimate controls the full temperature in $L^2(D)$, including its
mean. This allows us to identify $p=\gamma_-\theta$ in the limit and to
perform the finite-rank reduction on the traction-free \emph{incompressible}
eigenspace. For pressures in $H^1(D)$, the wavelength-scale widths are still of order
$\tau$, as for the Lam\'e system \cite{LiSiniLame2026}, and their
coefficients now include thermal dissipation.

At zero frequency, static elastic compliance associates a displacement with
each interior temperature, so the joint limiting kernel is
infinite-dimensional. Eliminating the thermal response gives a matrix on
rigid motions, while eliminating the rigid coordinates gives the
conductivity--capacity problem for thermal relaxation. For the
three-dimensional
Lam\'e system, Li and Sini \cite{LiSiniLame2026} found generic
subwavelength widths of order $\tau$ and an exceptional class of order
$\tau^2$. In the coupled problem, the exterior thermal wavenumber is
proportional to $\sqrt z$ at leading order, and the mechanical DtN map
acquires a term proportional to $\sqrt z\,\mathcal F^*\mathcal F$, where
$\mathcal F$ is the static resultant. At $z\sim\nu\sqrt\tau$ this term
produces the order-$\tau^{3/4}$ width of Theorem~\ref{main:subwavelength}.
It vanishes for a force-free mode, in which case exterior compression
determines the order-$\tau$ coefficient. For a ball, both thermal
contributions vanish on rotations and shear radiation gives a width of
order $\tau^2$.

The ball illustrates both theorems. A translation has nonzero resultant.
By spherical symmetry a rotation belongs to a separate toroidal sector,
where a single scalar equation describes both the branches near positive
shear eigenfrequencies and the branch emerging from rigid rotation
(Sections~\ref{subsec:sphere-positive} and~\ref{subsec:z-sphere-rotation}).
In this sector the limiting temperature vanishes and the widths at
positive frequencies are purely radiative. In the spheroidal sector of
degree one the limiting temperature is nonzero and the width contains the
interior thermal loss (Section~\ref{subsec:sphere-positive}).

The two dimensions differ in the thermal reduction.
In three dimensions the decaying harmonic extension of unit boundary
temperature has strictly positive Dirichlet energy, the Newtonian capacity of the
inclusion. In two dimensions the bounded harmonic extension of
the same datum is constant and carries zero heat flux. Consequently the
static comparison problem on a general planar inclusion has a constant zero mode
(Proposition~\ref{prop:te-slow-comparison}). For a disk, the first
logarithmic correction to the flux of this mode gives a relaxation rate of
order $\tau/|\log\tau|$, while the fixed
nonconstant radial thermal modes remain at scale $\tau$
(Theorem~\ref{thm:z-disk-slow}). The disk also admits a rotational branch of width of order $\tau^{3/2}$
(Theorem~\ref{thm:te-disk-rotation}).

The rest of the paper is organized as follows. Sections~\ref{c:setup-model} and~\ref{c:fred-section} construct the outgoing
transmission pencil in both dimensions. The uniform estimate in
Section~\ref{c:hc-section} leads to the wavelength-scale counts and first
corrections in Section~\ref{c:sp-section}, with examples in a ball.
Section~\ref{sec:zero-audited}
derives the three-dimensional subwavelength expansions and applies them to a ball.
Section~\ref{sec:planar-threshold} treats the planar comparison problem and
the disk. The spherical transmission matrices are given in
Appendix~\ref{subsec:z-spherical-matrices}.

\section{The transmission problem}
\label{c:setup-model}

Let $D\subset\mathbb R^d$ be a bounded connected Lipschitz domain,
$d\in\{2,3\}$. Put $D^-=D$, $D^+=\mathbb R^d\setminus\overline D$ and
$\Gamma=\partial D$, with normal $\nu$ pointing into $D^+$. We use this
notation in both dimensions for the transmission problem and its
positive-frequency limit. The hypotheses specific to the zero-frequency
expansions are given in Sections~\ref{sec:zero-audited} and~\ref{sec:planar-threshold}.

All coefficients are real and constant in each phase. We assume
\begin{equation}
\label{c:setup-coefficients}
 \mu_j>0,\quad d\lambda_j+2\mu_j>0,\quad
 \rho_j,\kappa_j,\lambda_{0,j}>0,\quad
 \gamma_j\ne0,\quad \lambda_{0,j}\eta_j=T_0\gamma_j,
 \qquad j\in\{+,-\},
\end{equation}
where $\lambda_j$ and $\mu_j$ are the Lam\'e parameters, $\rho_j$ is the mass density, $\kappa_j$ is the thermal diffusivity, $\lambda_{0,j}$ is the thermal conductivity, $\gamma_j,\eta_j$ are thermo-mechanical coupling coefficients and $T_0>0$ is the common reference temperature of the two phases. The Lam\'e operator $\Delta_j^*$, the strain $\varepsilon$, the elastic stress $\sigma_j^{\mathrm{el}}$ and the
 thermoelastic stress $\sigma_j$ satisfy
\begin{equation}
\label{c:setup-stress}
 \begin{aligned}
 \Delta_j^*u&=\mu_j\Delta u+(\lambda_j+\mu_j)\nabla\operatorname{div}u,\qquad
 \varepsilon(u)=\tfrac12(\nabla u+\nabla u^\top),\\
 \sigma_j^{\mathrm{el}}(u)&=2\mu_j\varepsilon(u)
       +\lambda_j(\operatorname{div}u)I_{d},\qquad
 \sigma_j(u,\theta)=\sigma_j^{\mathrm{el}}(u)-\gamma_j\theta I_{d}.
 \end{aligned}
\end{equation}
Write
$\mathcal E_{d,j}(u,\overline v)=
2\mu_j\varepsilon(u):\varepsilon(\overline v)
+\lambda_j\Div u\Div\overline v$ and
$q_j(z)=iz/\kappa_j$.
For a normal \(n\), set \(\mathcal T_{j,n}(u,\theta)=\sigma_j(u,\theta)n\). The physical heat flux in the direction \(n\) is \(-\lambda_{0,j}\partial_n\theta\).

We introduce a dimensionless parameter $0<\tau\le1$ to describe
the material contrast between the inclusion $D$ and the surrounding
medium $D^+$. All exterior coefficients are kept fixed, while the
elastic moduli, density and thermoelastic coupling coefficients
inside $D$ are scaled by $\tau^{-1}$. Thus, $\tau\to0$ corresponds
to an inclusion with increasingly large material contrast.
The thermal conductivity, diffusivity, reference temperature and
expansion coefficient remain independent of $\tau$. More precisely,
\begin{equation}
\label{c:setup-scaling}
\begin{aligned}
 \lambda_{0,-},\ \kappa_-,\ T_0,\ \alpha_-
   &=O(1) \qquad (\tau\to0),\\
 (\lambda_-^\tau,\mu_-^\tau,\rho_-^\tau,
       \gamma_-^\tau,\eta_-^\tau)
   &=\tau^{-1}(\lambda_-,\mu_-,\rho_-,\gamma_-,\eta_-),
   \qquad 0<\tau\le1.
\end{aligned}
\end{equation}
In the three-dimensional isotropic constitutive law, writing $\alpha_-$
for the volumetric thermal expansion coefficient gives
$\gamma_-^\tau=(\lambda_-^\tau+2\mu_-^\tau/3)\alpha_-$.
Together with $\eta_-^\tau=T_0\gamma_-^\tau/\lambda_{0,-}$, this yields
\eqref{c:setup-scaling}. For $d=2$ we prescribe the coupling coefficients directly by
\eqref{c:setup-coefficients}--\eqref{c:setup-scaling}.
Only these relations enter the proofs.

Write $U^j=(u^j,\theta^j):D^j\to\mathbb C^{d+1}$, where $u^j$ is
the displacement and $\theta^j$ the scalar temperature variation.
We assume time-harmonic dependence
of the form $e^{-i\omega t}$.
For real $\omega>0$, define the exterior and interior operators by
\begin{equation}
\label{c:setup-biot}
\begin{aligned}
 \mathcal L_+(\omega)
 :=
 \begin{pmatrix}
    \Delta_+^*+\rho_+\omega^2 & -\gamma_+\nabla\\
    i\omega\eta_+\operatorname{div} & \Delta+i\omega/\kappa_+
 \end{pmatrix}\ , \qquad
 \mathcal L_-^\tau(\omega)
 :=
 \begin{pmatrix}
    \Delta_-^*+\rho_-\omega^2 & -\gamma_-\nabla\\
    i\omega\tau^{-1}\eta_-\operatorname{div}
       & \Delta+i\omega/\kappa_-
 \end{pmatrix}.
\end{aligned}
\end{equation}
Let \(U^{\mathrm{inc}}=(u^{\mathrm{inc}},\theta^{\mathrm{inc}})\) be a prescribed incident thermoelastic field satisfying
$\mathcal L_+(\omega)U^{\mathrm{inc}}=0$
in a sufficiently large neighborhood of \(\overline D\). This includes plane waves and fields generated by point sources located outside this neighborhood. We seek a scattered field
$U^{\mathrm{sct}}\in[H^1_{\mathrm{loc}}(\overline{D^+})]^{d+1}$
and an interior field $U^-\in[H^1(D)]^{d+1}$.
The scattered field is radiating and the fields solve
\begin{equation}
\label{c:setup-full}
\begin{cases}
 \mathcal L_+(\omega)U^{\mathrm{sct}}=0
       &\text{in }D^+,\\
 \mathcal L_-^\tau(\omega)U^-=0
       &\text{in }D,\\
 U^+=U^-,\quad
 \tau\mathcal T_{+,\nu}(u^+,\theta^+)
       =\mathcal T_{-,\nu}(u^-,\theta^-)
       &\text{on }\Gamma,\\
 \lambda_{0,+}\partial_\nu\theta^+
       =\lambda_{0,-}\partial_\nu\theta^-
       &\text{on }\Gamma,\\
U^{\mathrm{sct}}\text{ satisfies a radiation condition}
\qquad &\text{as }|x|\to\infty.
\end{cases}
\end{equation}
where $U^+=U^{\mathrm{inc}}+U^{\mathrm{sct}}$.

To specify the radiation condition on \(U^{\mathrm{sct}}\), we use its decomposition into two coupled longitudinal thermoelastic modes and a purely elastic shear mode. The corresponding wavenumbers satisfy
\begin{equation}
\label{c:setup-modal}
 \begin{aligned}
 k_{s,+}^2&=\frac{\rho_+\omega^2}{\mu_+},\qquad
 k_{p,+}^2=\frac{\rho_+\omega^2}{\lambda_++2\mu_+},
 \qquad q_+=\frac{i\omega}{\kappa_+},\\
 k_{1,+}^2+k_{2,+}^2
 &=q_+\left(1+\frac{\gamma_+\eta_+\kappa_+}
                         {\lambda_++2\mu_+}\right)+k_{p,+}^2,
 \qquad
 k_{1,+}^2k_{2,+}^2=q_+k_{p,+}^2.
 \end{aligned}
\end{equation}
These relations express the factorization
\begin{equation}
\label{c:setup-factorization}
 (\Delta+k_{p,+}^2)(\Delta+q_+)
 +q_+\frac{\gamma_+\eta_+\kappa_+}{\lambda_++2\mu_+}\,\Delta
 =(\Delta+k_{1,+}^2)(\Delta+k_{2,+}^2).
\end{equation}
For $U=(u,\theta)$ with $\mathcal L_+(\omega)U=0$, taking the divergence
of the first row and applying $\Delta+k_{p,+}^2$ to the second gives
$(\Delta+k_{1,+}^2)(\Delta+k_{2,+}^2)\theta=0$, and the curl of the first
row gives $(\Delta+k_{s,+}^2)\operatorname{curl}u=0$.
We write $\xi_j=k_{j,+}^2$ for the two longitudinal roots
($j=1,2$) and $\xi_s=k_{s,+}^2$ for the squared shear wavenumber.
Writing $U^{\mathrm{sct}}=U_1+U_2+(u_s,0)$, we impose
\begin{equation}
\label{c:setup-radiation}
 r^{(d-1)/2}\,(\partial_rU_\ell-ik_{\ell,+}U_\ell)\longrightarrow0,
 \qquad
 r^{(d-1)/2}\,(\partial_ru_s-ik_{s,+}u_s)\longrightarrow0
 \quad(r\to\infty),
\end{equation}
for $\ell=1,2$, uniformly in $\widehat x=x/|x|$, where $r=|x|$.
The wavenumbers are chosen with positive real part and
nonnegative imaginary part. At a double longitudinal root the outgoing
longitudinal space is spanned by the outgoing mode and its derivative
with respect to the squared wavenumber, as constructed in
Lemma~\ref{c:setup-exterior-dirichlet}.

\subsection{An exact bounded-domain formulation}
\label{c:setup-variational}

Fix $R$ with $\overline D\subset B_R$ and set
$D_R=B_R\setminus\overline D$, $\Gamma_R=\partial B_R$ and
$\nu_R=x/R$. For a domain $G$ and a Lipschitz hypersurface $\Sigma$, use
\begin{equation*}
  \mathbb H(G)=H^1(G)^{{d}}\times H^1(G),\qquad
 \mathbb H^s(\Sigma)=H^s(\Sigma)^{{d}}\times H^s(\Sigma),
 \quad s=\pm 1/2.
\end{equation*}
Throughout the variational analysis, boundary integrals involving
weak traces are understood as duality pairings between the appropriate
$H^{-1/2}$ and $H^{1/2}$ trace spaces. All volume inner products and
boundary duality pairings are linear in the first argument and
conjugate-linear in the second. The symbols
$\gamma_\Gamma$ and $\gamma_R$ denote Dirichlet traces. Boundary brackets $\langle \cdot ,\cdot \rangle$ denote the duality between
$H^{-1/2}(\Sigma)$ and $H^{1/2}(\Sigma)$, summed over
components where appropriate; the boundary is omitted when clear
from the context. Consistently with the untruncated formulation, we choose $R$ so that
$U^{\mathrm{inc}}$ satisfies
$\mathcal L_+(\omega)U^{\mathrm{inc}}=0$
in a neighborhood of $\overline{B_R}$.

\begin{lemma}
\label{c:setup-exterior-dirichlet}
For every $\omega>0$
and $g\in\mathbb H^{1/2}(\Gamma_R)$ there exists a unique outgoing weak
solution $U_g$ of $\mathcal L_+(\omega)U_g=0$ in
$\mathbb R^{{d}}\setminus\overline{B_R}$ with $\gamma_RU_g=g$.
Furthermore, for every $R_1>R$,
\begin{equation}
\label{c:setup-exterior-bound}
 \|U_g\|_{\mathbb H(B_{R_1}\setminus\overline{B_R})}
 \le C_{\omega,R_1}\|g\|_{\mathbb H^{1/2}(\Gamma_R)}.
\end{equation}
\end{lemma}

\begin{proof}
The longitudinal dispersion relation \eqref{c:setup-modal} is independent of
dimension. If a root $\xi$ were real at $\omega>0$, the real part of the
polynomial would give $\xi(\xi-k_{p,+}^2)=0$, and the
imaginary part excludes both possibilities since $\gamma_+\eta_+>0$.
Dividing the dispersion relation by $\xi(\xi-k_{p,+}^2)$ gives
\begin{equation*}
 \frac{\omega}{\kappa_+ \xi}
 +\frac{\omega\gamma_+\eta_+}
 {(\lambda_++2\mu_+)(\xi-k_{p,+}^2)}=-i,
\end{equation*}
and taking imaginary parts gives $\operatorname{Im}\xi>0$.
Choose the outgoing square roots of $\xi_1$ and $\xi_2$ with positive
imaginary part. Their real parts are then positive, as required below
\eqref{c:setup-radiation}. For uniqueness, let $U=(u,\theta)$ be an outgoing solution with
$\gamma_RU=0$. Multiply the thermal equation by $\lambda_{0,+}$ and apply
Green's formula on $B_A\setminus\overline{B_R}$, $A>R$, with test field
$(u,\I\theta/(\omega T_0))$. By \eqref{c:setup-coefficients}, the two
coupling terms are then complex conjugates, so their imaginary parts
cancel. The longitudinal modes decay exponentially, including a differentiated
mode at a double root. The outgoing shear wave satisfies
$u_s(x)=r^{-(d-1)/2}e^{\I k_{s,+}r}
\bigl(u_\infty(\widehat x)+O(r^{-1})\bigr)$ with
$\widehat x\cdot u_\infty=0$, since $\operatorname{div}u_s=0$. The corresponding expansion for $\nabla u_s$ and
\eqref{c:setup-stress} give
$\mathcal T_{+,\nu_A}(u_s,0)
=\I\mu_+k_{s,+}u_s+O(A^{-(d+1)/2})$ on $\partial B_A$.
Letting $A\to\infty$ gives
\begin{equation}
\label{c:setup-dirichlet-uniqueness}
 \frac{\lambda_{0,+}}{\omega T_0}
 \int_{\mathbb R^d\setminus\overline{B_R}}|\nabla\theta|^2\,dx
 +\mu_+ k_{s,+}\lim_{A\to\infty}\int_{\partial B_A}|u_s|^2\,dS=0 .
\end{equation}
Consequently $\theta=0$. The heat equation gives $\Div u=0$, so $u=u_s$,
and Rellich's lemma applied to each Helmholtz component gives $u=0$.

For existence we construct the outgoing solution on the sphere or circle.
Set $L=\lambda_++2\mu_+$ and
$b(\xi)=(\rho_+\omega^2-L\xi)/\gamma_+$. For a scalar outgoing
Helmholtz potential $\phi_\xi$ with squared wavenumber $\xi$, the pair
$(\nabla\phi_\xi,b(\xi)\phi_\xi)$ is a longitudinal field whenever
$\xi$ is a dispersion root.

At a double root $\xi_*=\xi_1=\xi_2$, a second longitudinal field
is obtained by differentiating this pair with respect to $\xi$ at
$\xi=\xi_*$. The mechanical residual vanishes identically in
$\xi$, and the thermal residual is proportional to the dispersion
polynomial times $\phi_\xi$. Both the polynomial and its derivative
vanish at $\xi_*$. Writing
$\dot\phi_{\xi_*}=\partial_\xi\phi_\xi|_{\xi=\xi_*}$, we obtain the field
$(\nabla\dot\phi_{\xi_*},\,b'(\xi_*)\phi_{\xi_*}+b(\xi_*)\dot\phi_{\xi_*})$.
The identity $(\Delta+\xi_*)\dot\phi_{\xi_*}=-\phi_{\xi_*}$ shows that
the two longitudinal fields are linearly independent. The shear fields
are the outgoing divergence-free Helmholtz fields at squared wavenumber
$\xi_s$.
By \eqref{c:setup-factorization}, the temperature of every outgoing
solution satisfies $(\Delta+\xi_1)(\Delta+\xi_2)\theta=0$.
Here $b(\xi_j)\ne0$ since $\xi_j\ne k_{p,+}^2$, so the longitudinal fields
span these temperature profiles, including the differentiated profile for a
double root. After subtraction the heat equation forces $\Div u=0$ and the
mechanical equation reduces to the shear equation.

Let $\ell$ denote the spherical harmonic degree in three dimensions.
In two dimensions put $\ell=|n|$, where $n$ is the Fourier index.
For sufficiently large $\ell$ normalize the outgoing radial potential
$f_\xi$ by $f_\xi(R)=1$ and put $a_{\ell}(\xi)=f_\xi'(R)$. In three dimensions
$f_\xi(r)=h_{\ell}^{(1)}(\sqrt{\xi}r)/h_{\ell}^{(1)}(\sqrt{\xi}R)$.
In the coordinates $y_{\ell m}\nu$, $\nabla_S y_{\ell m}$, the boundary coefficients of the longitudinal
and poloidal shear fields are, respectively,
\[
 L_{\ell}(\xi)=(a_{\ell}(\xi),1/R,b(\xi))^\top,\qquad
 P_{\ell}=(\ell(\ell+1)/R,a_{\ell}(\xi_s)+1/R,0)^\top .
\]
These are the columns of the $3\times3$ system for the amplitudes.
The formulas follow by radial differentiation as in
Appendix~\ref{subsec:z-spherical-matrices}. The toroidal harmonic
$\nu\times\nabla_S {y_{\ell m}}$ supplies an independent scalar shear block
with normalized boundary value one. At degree zero only the two radial
longitudinal columns occur. In two dimensions $f_\xi$ is the corresponding
ratio of $H_{\ell}^{(1)}$, and polar Fourier coordinates give
\[
 L_{\ell}(\xi)=(a_{\ell}(\xi),\I n/R,b(\xi))^\top,\qquad
 P_{\ell}=(\I n/R,-a_{\ell}(\xi_s),0)^\top
\]
as in \cite[Section~2]{WangLiXuYin2025}. For the low orders unnormalized
outgoing functions may always be used. Uniqueness and independence of the
outgoing columns imply invertibility of each of these finite square blocks.
We need an estimate uniform in angular order. The first correction to
the singular radial power in the large-order Bessel expansion gives
\[
 a_{\ell}(\xi)=
 \begin{cases}
 -\ell/R+\xi R/[2(\ell-1)]+O(\ell^{-2}),&d=2,\\
 -(\ell+1)/R+\xi R/(2\ell-1)+O(\ell^{-2}),&d=3 .
 \end{cases}
\]
The expansions hold locally uniformly for $\xi$ on the chosen nonzero
branches and may be differentiated there by Cauchy's formula
\cite[\S\S10.8, 10.19, 10.47, 10.53]{NISTDLMF10}. Let $C_{\ell}(\xi)$ be the
two-by-two displacement minor of the columns $L_{\ell}(\xi),P_{\ell}$. Thus
\[
 C_{\ell}(\xi)=
 \begin{cases}
 -a_{\ell}(\xi)a_{\ell}(\xi_s)+\ell^2/R^2,&d=2,\\
 a_{\ell}(\xi)(a_{\ell}(\xi_s)+1/R)-\ell(\ell+1)/R^2,&d=3 .
 \end{cases}
\]
The terms of order $\ell^2$ cancel and
$C_{\ell}(\xi)=(-1)^d(\xi+\xi_s)/2+O(\ell^{-1})$. For roots $\xi_1,\xi_2$ use as second
longitudinal column the divided difference of $L_{\ell}$ (its derivative for
coincident roots). Note that for $\xi_1\ne \xi_2$ this is an invertible column operation, so
the system is unchanged. Expansion along the temperature row gives
\[
 \begin{aligned}
 \det\!\left[L_{\ell}(\xi_1),
 \frac{L_{\ell}(\xi_2)-L_{\ell}(\xi_1)}{\xi_2-\xi_1},P_{\ell}\right]
 &=\frac{b(\xi_1)C_{\ell}(\xi_2)-b(\xi_2)C_{\ell}(\xi_1)}{\xi_2-\xi_1}\\
 &\longrightarrow (-1)^d\frac{\rho_+\omega^2+L\xi_s}{2\gamma_+}\ne0 .
 \end{aligned}
\]
The same limit holds at a double root by differentiation. All cofactors
grow at most polynomially in $\ell$. The choice of unnormalized tangential
spherical harmonics introduces only polynomial weights in the trace norms.

Fix $\delta>0$. At $r=R+\delta$ the normalized radial potentials, together
with the derivatives entering the columns, are bounded by a polynomial in
$\ell$ times $(R/(R+\delta))^{\ell}$. Hence for a finite angular sum with datum $g$
and solution $U_g$,
\begin{equation}
\label{c:setup-outer-trace-bound}
 \|U_g\|_{\mathbb H^{1/2}(\partial B_{R+\delta})}
 \le C_{\omega,\delta}\|g\|_{\mathbb H^{1/2}(\Gamma_R)} .
\end{equation}
On the thin annulus $A_\delta=B_{R+\delta}\setminus\overline{B_R}$,
$\|v\|_{L^2(A_\delta)}\le C\delta\|\nabla v\|_{L^2(A_\delta)}$ for
$v\in H_0^1(A_\delta)$.
Together with Korn's inequality for zero trace (by extension by zero),
this yields coercivity of the volume form on
$H_0^1(A_\delta)^{d+1}$ for small fixed $\delta$.
Trace lifting, Lax--Milgram and \eqref{c:setup-outer-trace-bound} give
\begin{equation*}
 \|U_g\|_{\mathbb H(A_\delta)}
 \le C\bigl(\|g\|_{\mathbb H^{1/2}(\Gamma_R)}
 +\|U_g\|_{\mathbb H^{1/2}(\partial B_{R+\delta})}\bigr)
 \le C'\|g\|_{\mathbb H^{1/2}(\Gamma_R)}.
\end{equation*}
On any closed annulus farther
from $\Gamma_R$ the radial series and its first derivatives satisfy
the same bound by geometric decay in $\ell$. The constants are independent
of the number of modes. Density of finite angular
sums now gives \eqref{c:setup-exterior-bound} for every datum.
The radiation condition follows from the outgoing expansion of $U_g$
outside a larger ball.
\end{proof}
For data
$g=(g_u,g_\theta)\in\mathbb H^{1/2}(\Gamma_R)$ and 
$U_g=(u_g,\theta_g)$ the corresponding unique solution of Lemma \ref{c:setup-exterior-dirichlet}, the exterior Dirichlet-to-Neumann operator
$\Lambda_R(\omega):
\mathbb H^{1/2}(\Gamma_R)\to\mathbb H^{-1/2}(\Gamma_R)$
is defined by
\begin{equation}
\label{c:setup-dtn}
 \Lambda_R(\omega)g
 :=
 \left.
 \begin{pmatrix}
  \mathcal T_{+,\nu_R}(u_g,\theta_g)\\
  \lambda_{0,+}\partial_{\nu_R}\theta_g
 \end{pmatrix}
 \right|_{\Gamma_R},
\end{equation}
where the thermoelastic traction and heat flux are defined
by Green's formula as weak normal traces. Applying Green's formula with a bounded lifting of test traces
from $\Gamma_R$ into $B_{R_1}\setminus\overline{B_R}$,
$R_1>R$, vanishing on $\partial B_{R_1}$, together with
\eqref{c:setup-exterior-bound}, shows that $\Lambda_R(\omega)$
is bounded.

The variational space is
\begin{equation}
\label{c:setup-space}
 \mathbb V=\{(U^+,U^-)\in\mathbb H(D_R)\times\mathbb H(D):
                   \gamma_\Gamma U^+=\gamma_\Gamma U^-\},
\end{equation}
equipped with the norm $ \|U\|_{\mathbb V}^2=
 \|U^+\|_{\mathbb H(D_R)}^2+\|U^-\|_{\mathbb H(D)}^2.$
It is a closed Hilbert subspace by the trace theorem
\cite[Chapter~3]{McLean2000}.
For fixed $\omega>0$ and $0<\tau\le1$, define the sesquilinear forms
\begin{equation*}
\begin{aligned}
 a_+(\omega;\cdot,\cdot):
 \mathbb H(D_R)\times\mathbb H(D_R)\longrightarrow\mathbb C, \qquad a_-^\tau(\omega;\cdot,\cdot):
 \mathbb H(D)\times\mathbb H(D)\longrightarrow\mathbb C.
\end{aligned}
\end{equation*}
For $U=(u,\theta)$ and $V=(v,\vartheta)$ in the respective spaces,
these are given by
\begin{equation}
\label{c:setup-volume-forms}
\begin{aligned}
 a_+(\omega;U,V)={}&
 2\mu_+(\varepsilon(u),\varepsilon(v))_{D_R}
 +\lambda_+(\operatorname{div}u,\operatorname{div}v)_{D_R}
 -\rho_+\omega^2(u,v)_{D_R}
 -\gamma_+(\theta,\operatorname{div}v)_{D_R}\\
 &+\lambda_{0,+}(\nabla\theta,\nabla\vartheta)_{D_R}
 -i\omega\lambda_{0,+}\kappa_+^{-1}(\theta,\vartheta)_{D_R}
 -i\omega\lambda_{0,+}\eta_+
       (\operatorname{div}u,\vartheta)_{D_R},\\
 a_-^\tau(\omega;U,V)={}&\tau^{-1}\bigl[
 2\mu_-(\varepsilon(u),\varepsilon(v))_D
 +\lambda_-(\operatorname{div}u,\operatorname{div}v)_D
 -\rho_-\omega^2(u,v)_D
 -\gamma_-(\theta,\operatorname{div}v)_D\\
 &\hspace{29mm}
 -i\omega\lambda_{0,-}\eta_-
       (\operatorname{div}u,\vartheta)_D\bigr]
 +\lambda_{0,-}(\nabla\theta,\nabla\vartheta)_D
 -i\omega\lambda_{0,-}\kappa_-^{-1}(\theta,\vartheta)_D.
\end{aligned}
\end{equation}
For $U=(U^+,U^-),V=(V^+,V^-)\in\mathbb V$, define the global
sesquilinear form
$\mathfrak a_\tau(\omega;\cdot,\cdot):
\mathbb V\times\mathbb V\to\mathbb C$ by
\begin{equation}
\label{c:setup-global-form}
 \mathfrak a_\tau(\omega;U,V)
 =a_+(\omega;U^+,V^+)+a_-^\tau(\omega;U^-,V^-)
 -\langle\Lambda_R(\omega)\gamma_RU^+,\gamma_RV^+\rangle.
\end{equation}
On $\Gamma_R$, write
\begin{equation*}
 \mathcal B_{N,+}^{R}U
 :=
 \left.
 \begin{pmatrix}
  \mathcal T_{+,\nu_R}(u,\theta)\\
  \lambda_{0,+}\partial_{\nu_R}\theta
 \end{pmatrix}
 \right|_{\Gamma_R}.
\end{equation*}
Define the incident boundary datum and the corresponding functional by
\begin{equation*}
\begin{aligned}
 f_R^{\mathrm{inc}}:=
 \mathcal B_{N,+}^{R}U^{\mathrm{inc}}
 -\Lambda_R(\omega)\gamma_RU^{\mathrm{inc}}
 \in\mathbb H^{-1/2}(\Gamma_R),
 \qquad F_R(V):=\langle f_R^{\mathrm{inc}},\gamma_RV^+\rangle,
 \quad V\in\mathbb V.
\end{aligned}
\end{equation*}
The variational problem is to find $U\in\mathbb V$ such that
\begin{equation}
\label{c:setup-weak}
 \mathfrak a_\tau(\omega;U,V)=F_R(V)
 \qquad\text{for every }V\in\mathbb V.
\end{equation}
The Cauchy--Schwarz inequality, the trace theorem and the boundedness
of $\Lambda_R(\omega)$ imply that
$\mathfrak a_\tau(\omega;\cdot,\cdot)$ is bounded on
$\mathbb V\times\mathbb V$ and $F_R\in\mathbb V^*$, where
$\mathbb V^*$ denotes the anti-dual of $\mathbb V$.
The associated bounded linear operator
$\mathscr A_\tau(\omega):\mathbb V\to\mathbb V^*$ is given by
\begin{equation}
\label{c:setup-operator}
 \langle\mathscr A_\tau(\omega)U,V\rangle
 =\mathfrak a_\tau(\omega;U,V),
 \qquad U,V\in\mathbb V.
\end{equation}

Green's formula in $D_R$ and $D$, with the thermal equation multiplied
by the corresponding $\lambda_{0,j}$, shows that \eqref{c:setup-weak} is equivalent
to the field equations in $D_R$ and $D$, the transmission conditions
on $\Gamma$, and the following exact representation of the radiation condition
for $U^+-U^{\mathrm{inc}}$ on the artificial boundary $\Gamma_R$:
\begin{equation*}
 \mathcal B_{N,+}^{R}U^+
 -\Lambda_R(\omega)\gamma_RU^+
 =f_R^{\mathrm{inc}}
 \qquad\text{on }\Gamma_R.
\end{equation*}
The interface terms cancel by continuity of the thermoelastic
traction and heat flux and the common traces of the test fields.
To recover the unbounded formulation, extend the truncated scattered
field $U^+-U^{\mathrm{inc}}$ by the unique outgoing exterior solution
with Dirichlet datum $\gamma_R(U^+-U^{\mathrm{inc}})$.
The outer condition ensures that the thermoelastic traction and
heat flux also agree across $\Gamma_R$. The resulting field solves
\eqref{c:setup-full}. Conversely, restriction of a solution of
\eqref{c:setup-full} gives \eqref{c:setup-weak}.
Thus no approximation is introduced by truncation.

\section{Well-posedness and outgoing operator pencils}
\label{c:fred-section}

Throughout this section, $\tau>0$ is fixed and constants may
depend on $\tau$.

\subsection{An auxiliary exterior problem}

Choose $\beta_u,\beta_\theta>0$ and let $U_g^0=(u_g^0,\theta_g^0)$ be the
finite-energy solution in $D_R^{\mathrm{ext}}:=\mathbb R^{d}\setminus\overline{B_R}$ of
\begin{equation}\label{c:fred-auxiliary}
 (\Delta_+^*-\beta_u)u_g^0=0,\qquad
 (\Delta-\beta_\theta)\theta_g^0=0,\qquad
 \gamma_RU_g^0=g.
\end{equation}
Its flux-weighted Dirichlet-to-Neumann map, with the normal $\nu_R$
pointing into $D_R^{\mathrm{ext}}$, is
\begin{equation}\label{c:fred-auxiliary-map}
 \Lambda_R^0g=
 \big(\sigma_+^{\rm el}(u_g^0)\nu_R,
       \lambda_{0,+}\partial_{\nu_R}\theta_g^0\big).
\end{equation}

\begin{lemma}\label{c:fred-auxiliary-lemma}
The map $\Lambda_R^0:\mathbb H^{1/2}(\Gamma_R)\to
\mathbb H^{-1/2}(\Gamma_R)$ is bounded and
\begin{equation}\label{c:fred-aux-coercivity}
 -\operatorname{Re}\langle\Lambda_R^0g,g\rangle
 \ge c_0\|g\|_{\mathbb H^{1/2}(\Gamma_R)}^2.
\end{equation}
At every real frequency for which the exterior Dirichlet problem is
well posed, $\Lambda_R(\omega)-\Lambda_R^0$ is compact from
$\mathbb H^{1/2}(\Gamma_R)$ into $\mathbb H^{-1/2}(\Gamma_R)$.
\end{lemma}

\begin{proof}
The auxiliary problem \eqref{c:fred-auxiliary} is associated
with the sesquilinear form
\begin{equation}
\label{c:fred-auxiliary-form}
\begin{aligned}
 b_R^0(U,V):={}&
 2\mu_+(\varepsilon(u),\varepsilon(v))_{D_R^{\mathrm{ext}}}
 +\lambda_+(\operatorname{div}u,\operatorname{div}v)_{D_R^{\mathrm{ext}}}
 +\beta_u(u,v)_{D_R^{\mathrm{ext}}}\\
 &+\lambda_{0,+}(\nabla\theta,\nabla\vartheta)_{D_R^{\mathrm{ext}}}
 +\lambda_{0,+}\beta_\theta
       (\theta,\vartheta)_{D_R^{\mathrm{ext}}},
\end{aligned}
\end{equation}
where $U=(u,\theta),V=(v,\vartheta)\in
\mathbb H(D_R^{\mathrm{ext}})$. Since $\beta_u,\beta_\theta>0$, elastic positivity and Korn's
inequality imply that $b_R^0$ is coercive on
$\mathbb H(D_R^{\mathrm{ext}})$.
After choosing a bounded trace lifting of $g$, Lax--Milgram gives
a unique solution $U_g^0\in\mathbb H(D_R^{\mathrm{ext}})$ with
$\|U_g^0\|_{\mathbb H(D_R^{\mathrm{ext}})}
\le C\|g\|_{\mathbb H^{1/2}(\Gamma_R)}$.
The auxiliary equations and continuity of the normal-trace
operators on a fixed exterior collar of $\Gamma_R$ then give
\begin{equation*}
 \|\Lambda_R^0g\|_{\mathbb H^{-1/2}(\Gamma_R)}
 \le C\|U_g^0\|_{\mathbb H(D_R^{\mathrm{ext}})}
 \le C'\|g\|_{\mathbb H^{1/2}(\Gamma_R)},
\end{equation*}
which proves the boundedness of $\Lambda_R^0$. Green's identity
and the orientation of $\nu_R$ give:
\begin{equation}\label{c:fred-aux-energy}
\begin{aligned}
 -\langle\Lambda_R^0g,g\rangle
 =\int_{{D_R^{\mathrm{ext}}}}\bigl[
 2\mu_+|\varepsilon(u_g^0)|^2+\lambda_+|\operatorname{div}u_g^0|^2
 +\beta_u|u_g^0|^2
 +\lambda_{0,+}|\nabla\theta_g^0|^2
 +\lambda_{0,+}\beta_\theta|\theta_g^0|^2\bigr]\,dx.
\end{aligned}
\end{equation}
Korn's inequality and the trace theorem imply
\eqref{c:fred-aux-coercivity}.

For compactness, let $U_g=(u_g,\theta_g)$ be the solution of
the exterior Dirichlet problem with datum $g$, used in
\eqref{c:setup-dtn}, and set
$W_g=(w_g,\chi_g):=U_g-U_g^0$.
Since both solutions have trace $g$, we have $\gamma_RW_g=0$.
Subtracting \eqref{c:fred-auxiliary} from the equations for $U_g$
gives
\begin{equation}
\label{c:fred-difference-system}
\begin{aligned}
 (\Delta_+^*-\beta_u)w_g
 &=-(\rho_+\omega^2+\beta_u)u_g+\gamma_+\nabla\theta_g,\\
 (\Delta-\beta_\theta)\chi_g
 &=-(q_+(\omega)+\beta_\theta)\theta_g
   -i\omega\eta_+\operatorname{div}u_g
\end{aligned}
\qquad\text{in }D_R^{\mathrm{ext}}.
\end{equation}
Fix $R<R_0<R_1$ and set
$A_{R,R_j}:=B_{R_j}\setminus\overline{B_R}$ for $j=0,1$.
By \eqref{c:setup-exterior-bound} and the estimate for $U_g^0$,
the right-hand sides of \eqref{c:fred-difference-system}
are bounded in $L^2(A_{R,R_1})$ by
$C\|g\|_{\mathbb H^{1/2}(\Gamma_R)}$.
Local boundary regularity for the Lam\'e and scalar elliptic
operators \cite[Theorem~4.18(i)]{McLean2000} therefore gives
\begin{equation}
\label{c:fred-difference-h2}
 \|w_g\|_{[H^2(A_{R,R_0})]^{d}}
 +\|\chi_g\|_{H^2(A_{R,R_0})}
 \le C\|g\|_{\mathbb H^{1/2}(\Gamma_R)}.
\end{equation}
The definitions of the two DtN maps and the trace theorem,
together with \eqref{c:fred-difference-h2} and
$g_\theta\in H^{1/2}(\Gamma_R)$, yield
\begin{equation}
\label{c:fred-difference-smoothing}
 \|(\Lambda_R(\omega)-\Lambda_R^0)g\|_{\mathbb H^{1/2}(\Gamma_R)}
 \le C\|g\|_{\mathbb H^{1/2}(\Gamma_R)}.
\end{equation}
The compact embedding
$\mathbb H^{1/2}(\Gamma_R)\hookrightarrow
\mathbb H^{-1/2}(\Gamma_R)$ completes the proof.
\end{proof}

\subsection{The real-frequency problem}

Let $\mathbb L^2$ denote the corresponding product of volume $L^2$
spaces. Positivity of the elastic energy under \eqref{c:setup-coefficients}, Korn's second inequality
and Young's inequality applied to the coupling terms give
\begin{equation}\label{c:fred-volume-garding}
 \operatorname{Re}\{a_+(\omega;U^+,U^+)
             +a_-^\tau(\omega;U^-,U^-)\}
 \ge c_\tau\|U\|_{\mathbb V}^2
       -C_{\tau,\omega}\|U\|_{\mathbb L^2}^2 \ , \quad \forall U\in \mathbb V.
\end{equation}

\begin{theorem}\label{c:fred-real-wellposed}
Under the assumptions \eqref{c:setup-coefficients}, for every $0<\tau\le1$ and $\omega>0$, the operator
$\mathscr A_\tau(\omega):\mathbb V\to\mathbb V^*$ associated with
$\mathfrak a_\tau(\omega)$ is an isomorphism. Consequently the transmission
scattering problem has a unique weak solution and
\begin{equation}\label{c:fred-fixed-estimate}
 \|U\|_{\mathbb V}\le C_{\tau,\omega}\|F_R\|_{\mathbb V^*}.
\end{equation}
\end{theorem}

\begin{proof}
With $C_{\tau,\omega}$ as in \eqref{c:fred-volume-garding},
consider the form
\begin{equation}
\label{c:fred-coercive-form}
 \mathfrak a_{\tau,0}(\omega;U,V):=
 a_+(\omega;U^+,V^+)+a_-^\tau(\omega;U^-,V^-)-\langle\Lambda_R^0\gamma_RU^+,\gamma_RV^+\rangle
 +C_{\tau,\omega}(U,V)_{\mathbb L^2},
\end{equation}
for $U,V\in\mathbb V.$ 
By \eqref{c:fred-aux-coercivity} and
\eqref{c:fred-volume-garding},
\begin{equation}
\label{c:fred-reference-coercivity}
 \operatorname{Re}\mathfrak a_{\tau,0}(\omega;U,U)
 \ge c_\tau\|U\|_{\mathbb V}^2,
 \qquad \forall U\in\mathbb V.
\end{equation}
Lax--Milgram implies that the associated operator
$\mathscr A_{\tau,0}(\omega):\mathbb V\to\mathbb V^*$,
given by
$\langle\mathscr A_{\tau,0}(\omega)U,V\rangle
=\mathfrak a_{\tau,0}(\omega;U,V)$,
is an isomorphism. Moreover,
\begin{equation}
\label{c:fred-compact-remainder}
\begin{aligned}
 \langle(\mathscr A_\tau(\omega)
       -\mathscr A_{\tau,0}(\omega))U,V\rangle
 =-C_{\tau,\omega}(U,V)_{\mathbb L^2}-\langle(\Lambda_R(\omega)-\Lambda_R^0)
              \gamma_RU^+,\gamma_RV^+\rangle.
\end{aligned}
\end{equation}
The first term defines a compact operator by Rellich's theorem.
For the second, Lemma~\ref{c:fred-auxiliary-lemma} and continuity
of the trace operators give compactness.
Hence, $\mathscr A_\tau(\omega)$ is Fredholm of index zero.

For the injectivity, let $U=(U^+,U^-)\in\mathbb V$ satisfy
$\mathscr A_\tau(\omega)U=0$.
By \eqref{c:setup-operator}, $U$ solves
\eqref{c:setup-weak} with $F_R=0$.
Set $g=\gamma_RU^+$ and let $U_g$ be the solution of the
exterior Dirichlet problem with datum $g$, as in
\eqref{c:setup-dtn}.
The homogeneous boundary condition on $\Gamma_R$ gives
$\mathcal B_{N,+}^{R}U^+
=\Lambda_R(\omega)g=\mathcal B_{N,+}^{R}U_g$.
Since $\gamma_RU^+=\gamma_RU_g=g$, the two fields can be joined
across $\Gamma_R$.
Retaining the notation $U^+$ for the extended field,
$(U^+,U^-)$ is a weak solution of \eqref{c:setup-full}
with $U^{\mathrm{inc}}=0$. For $r>R$, apply Green's formula in
$B_r\setminus\overline D$ and $D$, with the thermal equations
multiplied by $\lambda_{0,j}$ and test fields
$(u^j,i\theta^j/(\omega T_0))$.
The transmission conditions cancel the boundary contributions
on $\Gamma$.
Using \eqref{c:setup-coefficients} and the interior coefficients
in \eqref{c:setup-scaling}, the coupling terms have real sum.
Taking the imaginary parts gives
\begin{equation}
\label{c:fred-uniqueness-finite}
 \sum_{j=+,-}\frac{\lambda_{0,j}}{\omega T_0}
       \int_{D^j\cap B_r}|\nabla\theta^j|^2\,dx
 +\operatorname{Im}\int_{\partial B_r}
 \left[
  \mathcal T_{+,\nu_r}(u^+,\theta^+)\cdot\overline{u^+}
  +\frac{\lambda_{0,+}}{i\omega T_0}
       \partial_{\nu_r}\theta^+\,\overline{\theta^+}
 \right]\,ds=0,
\end{equation}
where $\nu_r=x/r$.
As in the proof of Lemma~\ref{c:setup-exterior-dirichlet}, the
longitudinal components decay exponentially and the traction of
$u_s^+$ has leading term $i\mu_+k_{s,+}u_s^+$. Hence the boundary term
in \eqref{c:fred-uniqueness-finite} converges to
$\mu_+k_{s,+}\lim_{r\to\infty}
\int_{\partial B_r}|u_s^+|^2\,ds$.
Since $\mu_+k_{s,+}=\omega\sqrt{\rho_+\mu_+}$,
letting $r\to\infty$ gives
\begin{equation}\label{c:fred-uniqueness-identity}
 \sum_{j=+,-}\frac{\lambda_{0,j}}{\omega T_0}
     \int_{D^j}|\nabla\theta^j|^2\,dx
 +\omega\sqrt{\rho_+\mu_+}
       \lim_{r\to\infty}\int_{\partial B_r}|u_s^+|^2\,ds=0.
\end{equation}
Equation \eqref{c:fred-uniqueness-identity} implies that
$\nabla\theta^+=0$ in $D^+$, $\nabla\theta^-=0$ in $D$, and
$\lim_{r\to\infty}\int_{\partial B_r}|u_s^+|^2\,ds=0$.
Let $D_\infty^+$ denote the unbounded component of $D^+$.
The decay at infinity gives $\theta^+=0$ in $D_\infty^+$.
Since $D$ is connected, $\theta^-$ is constant, and continuity
across $\Gamma$ forces this constant to be zero.
Continuity then gives $\theta^+=0$ in every bounded component
of $D^+$ as well. The thermal equations and
\eqref{c:setup-coefficients} now give $\operatorname{div}u^\pm=0$,
so that
\begin{equation}
\label{c:fred-uniqueness-elastic}
 \Delta_\pm^*u^\pm+\rho_\pm\omega^2u^\pm=0\ \ \text{in }D^\pm,
 \qquad
 u^+=u^-,\quad
 \tau\sigma_+^{\rm el}(u^+)\nu=\sigma_-^{\rm el}(u^-)\nu
 \ \ \text{on }\Gamma.
\end{equation}

In $D_\infty^+$ we have $u^+=u_s^+$, and Rellich's lemma, applied
componentwise, together with unique continuation, gives $u^+=0$.
To propagate this across $\Gamma$ we use the following fact: if a
solution of one of the equations in
\eqref{c:fred-uniqueness-elastic} has zero Dirichlet and traction
traces on a portion of the boundary, then its extension by zero
across that portion solves the same constant-coefficient equation
\cite[proof of Lemma~4.19]{McLean2000}, and hence vanishes in the
adjacent component by unique continuation. By
\eqref{c:fred-uniqueness-elastic}, this applies first to $u^-$ on
the part of $\Gamma$ adjacent to $D_\infty^+$, giving $u^-=0$ in
the connected domain $D$, and then to $u^+$ on the boundary of
every bounded component of $D^+$.

Hence $U=0$, so $\mathscr A_\tau(\omega)$ is injective.
Since it is Fredholm of index zero, it is an isomorphism.
The bounded inverse theorem gives \eqref{c:fred-fixed-estimate}.
\end{proof}

\subsection{Holomorphic continuation and resonances}

For complex $z$, the squared longitudinal wavenumbers
$\xi_1(z)=k_{1,+}^2(z)$ and $\xi_2(z)=k_{2,+}^2(z)$ are the roots of
\begin{equation}\label{c:fred-modal-polynomial}
 \xi^2-
 \left[
 \frac{\rho_+z^2}{\lambda_++2\mu_+}
 +\frac{iz}{\kappa_+}
  \left(1+\frac{\gamma_+\eta_+\kappa_+}
                  {\lambda_++2\mu_+}\right)
 \right]\xi
 +\frac{i\rho_+z^3}{\kappa_+(\lambda_++2\mu_+)}
 =0.
\end{equation}
Let $\mathfrak D_+(z)$ denote its discriminant.
With $L_+=\lambda_++2\mu_+$ and
$\epsilon_+=\gamma_+\eta_+\kappa_+/L_+>0$ as in
\eqref{eq:z-exterior-constants}, we obtain
\[
 \mathfrak D_+(z)=\frac{\rho_+^2}{L_+^2}\,z^2(z-z_+)(z-z_-),
 \qquad
 z_\pm=\frac{L_+}{\rho_+\kappa_+}
 \left(\pm 2\sqrt{\epsilon_+}+\I(1-\epsilon_+)\right).
\]
The origin is a double zero. The two simple zeros $z_\pm$ lie in the
upper half-plane if $0<\epsilon_+<1$, in the lower half-plane if
$\epsilon_+>1$, and on the real axis if $\epsilon_+=1$. Thus the two
longitudinal roots can coincide at a positive frequency only when
$\epsilon_+=1$, in which case the sole such frequency is
$\omega_{\rm exc}=2L_+/(\rho_+\kappa_+)$.
Choose a real reference frequency $\omega_*>0$
such that $\mathfrak D_+(\omega_*)\ne0$.

On a sufficiently small disk $\mathcal O$ centered at
$\omega_*$, avoiding the origin and the zeros of
$\mathfrak D_+$, the two roots are distinct and nonzero.
Their square roots $k_{1,+}(z)$ and $k_{2,+}(z)$ can therefore
be chosen holomorphically, agreeing at $\omega_*$ with the
real-frequency outgoing wavenumbers. The shear wavenumber is
$k_{s,+}(z)=z\sqrt{\rho_+/\mu_+}$.
Reduce the disk so that all three wavenumbers avoid the
chosen Hankel branch cut. The outgoing condition for complex
$z$ is defined using these continued branches.

The real-frequency construction in Lemma~\ref{c:setup-exterior-dirichlet}
also gives a local continuation in both dimensions. After decreasing the radius of $\mathcal O$ if necessary, the radial columns depend holomorphically on $z\in\mathcal O$, with
$\omega$ replaced by $z$ in $\xi_s$ and $b$. For the high orders their normalized
boundary determinants are bounded away from zero uniformly there because the
large-order expansions in the lemma are locally uniform in the squared
wavenumbers and their limiting determinant is nonzero at $\omega_*$.
For the finitely many remaining orders use unnormalized columns and shrink
the disk so their boundary determinants stay nonzero. The spherical
toroidal block is treated in the same way. An outgoing solution with zero
trace thus has every angular coefficient zero, also for the continued
radiation condition.

For finite sums the outgoing solution is holomorphic on the disk. The
outer-trace and thin-annulus estimates in the lemma hold locally uniformly
in $z$, since the lower-order coefficients remain bounded and the principal
energy is fixed. By density, on every fixed annulus
$A_{R,R_1}=B_{R_1}\setminus\overline{B_R}$ the solution for any datum
is a locally uniform $\mathbb H(A_{R,R_1})$ limit of these holomorphic
finite sums. Local boundedness in the operator norm and Cauchy's formula
therefore give a holomorphic exterior solution operator
\[
 g\longmapsto U_g(z)|_{A_{R,R_1}}:
 \mathbb H^{1/2}(\Gamma_R)\longrightarrow\mathbb H(A_{R,R_1}).
\]
For $z\in\mathcal O$, $\Lambda_R(z)$ is defined by \eqref{c:setup-dtn}
with $U_g$ replaced by $U_g(z)$.
The same continuation can be represented by outgoing layer potentials
via Green's formula, as in the planar construction of
\cite[Lemma~3.4]{KongPintoYin}. The modal argument supplies the estimates
on the artificial boundary in either dimension for an arbitrary Lipschitz
inclusion inside it.

\begin{proposition}\label{c:fred-holomorphic}
The exterior map $\Lambda_R(z)$ is holomorphic in operator norm on
$\mathcal O$. The difference $\Lambda_R(z)-\Lambda_R^0$ is a holomorphic
compact-operator-valued map, and
\begin{equation}\label{c:fred-smoothing-complex}
 \sup_{z\in \mathfrak K}\|\Lambda_R(z)-\Lambda_R^0\|_{
 \mathcal L(\mathbb H^{1/2}(\Gamma_R),\mathbb H^{1/2}(\Gamma_R))}<\infty,
 \qquad \mathfrak K\Subset\mathcal O.
\end{equation}
\label{prop:complex-dtn-compact-difference}
\end{proposition}

\begin{proof}
Fix $R_1>R$ and choose a bounded trace lifting
$\mathcal R:\mathbb H^{1/2}(\Gamma_R)\to
\mathbb H(A_{R,R_1})$, independent of $z$, such that
$\gamma_R\mathcal R\Phi=\Phi$ and $\mathcal R\Phi=0$
on $\partial B_{R_1}$.
Denote by $a_{+,A_{R,R_1}}$ the form $a_+$ in
\eqref{c:setup-volume-forms}, with $D_R$ replaced by
$A_{R,R_1}$. Then
\begin{equation}\label{c:fred-dtn-holomorphy-identity}
 \langle\Lambda_R(z)g,\Phi\rangle
 =-a_{+,A_{R,R_1}}
   \bigl(z;U_g(z)|_{A_{R,R_1}},\mathcal R\Phi\bigr).
\end{equation}
The solution operator $g\mapsto U_g(z)|_{A_{R,R_1}}$ and the
frequency-dependent coefficients in
\eqref{c:setup-volume-forms} are holomorphic in $\mathcal O$ and uniformly bounded
on every $\mathfrak K\Subset\mathcal O$. Thus, by the weak-holomorphy criterion
\cite[Chapter~VII, Section~1.1]{Kato1995},
$\Lambda_R$ is holomorphic in $\mathcal O$.
Denote by $f_{u,g}(z)$ and $f_{\theta,g}(z)$ the right-hand
sides of \eqref{c:fred-difference-system}, with $\omega$
replaced by $z$. For every compact set $\mathfrak K\Subset\mathcal O$,
the same local bounds give
\begin{equation*}
 \|f_{u,g}(z)\|_{[L^2(A_{R,R_1})]^{{d}}}
 +\|f_{\theta,g}(z)\|_{L^2(A_{R,R_1})}
 \le C_{\mathfrak K}\|g\|_{\mathbb H^{1/2}(\Gamma_R)},
 \qquad z\in \mathfrak K.
\end{equation*}
Set $W_g(z):=U_g(z)-U_g^0=(w_g(z),\chi_g(z))$
and fix $R<R_0<R_1$.
Since $\gamma_RW_g(z)=0$, local boundary regularity
\cite[Theorem~4.18(i)]{McLean2000} gives
\begin{equation*}
\begin{aligned}
 \|w_g(z)\|_{[H^2(A_{R,R_0})]^{{d}}}
  +\|\chi_g(z)\|_{H^2(A_{R,R_0})}\le C_{\mathfrak K}\|g\|_{\mathbb H^{1/2}(\Gamma_R)},
 \qquad z\in \mathfrak K.
\end{aligned}
\end{equation*}
Here the regularity constant $C$ is independent of $z$,
since the shifted operators are fixed, the last inequality
also uses the bound for $U_g^0$.
The trace estimates used to prove
\eqref{c:fred-difference-smoothing} now give
\eqref{c:fred-smoothing-complex}.
Compactness follows as before from the compact embedding
$\mathbb H^{1/2}(\Gamma_R)\hookrightarrow
\mathbb H^{-1/2}(\Gamma_R)$.
\end{proof}

Replace $\omega$ by $z$ in the volume forms and define
$\langle\mathscr A_\tau(z)U,V\rangle=\mathfrak a_\tau(z;U,V)$. Freeze the
coercive reference form in the proof of
Theorem~\ref{c:fred-real-wellposed} at $\omega_*$. Then
\begin{equation}\label{c:fred-frozen-decomposition}
 \mathscr A_\tau(z)=\mathscr A_{\tau,0}+\mathscr K_\tau(z),
 \qquad \mathscr A_{\tau,0}\text{ invertible},\quad
 \mathscr K_\tau(z)\text{ compact and holomorphic}.
\end{equation}
The zero-order volume terms, including the added $L^2$ term,
define compact operators by the Rellich embeddings.
The operators associated with $(\operatorname{div}u,\vartheta)$
factor through the compact adjoints of these embeddings.
The boundary difference is compact by
Proposition~\ref{c:fred-holomorphic} and the boundedness
of the trace map.
Holomorphy follows from \eqref{c:setup-volume-forms}
and the same proposition.

\begin{theorem}\label{c:fred-meromorphic}
For each $\tau>0$, $\mathscr A_\tau(z)$ is a holomorphic Fredholm
family of index zero. Its inverse is meromorphic on $\mathcal O$, with
finite-rank principal parts. The following conditions on $z_0\in\mathcal O$
are equivalent:
\begin{enumerate}[label=\textup{(\roman*)}]
\item $z_0$ is a pole of $\mathscr A_\tau^{-1}$;
\item $\mathscr A_\tau(z_0)$ is not invertible;
\item $\ker\mathscr A_\tau(z_0)\ne\{0\}$;
\item the homogeneous transmission problem has a nonzero outgoing state
at $z_0$.
\end{enumerate}
These points are called thermoelastic scattering resonances
and form a discrete set $\Sigma_\tau\subset\mathcal O$. 
\end{theorem}

\begin{proof}
Apply analytic Fredholm theory to
\eqref{c:fred-frozen-decomposition}, using invertibility
at $\omega_*$ from Theorem~\ref{c:fred-real-wellposed};
see \cite[Chapter~VII, Theorem~1.9, and Supplementary
Note~3 to Chapter~VII]{Kato1995}.
Since $\mathscr A_\tau(z_0)$ is Fredholm of index zero,
it is invertible if and only if its kernel is trivial.
Hence (ii)$\Leftrightarrow$(iii).

The equivalence between \eqref{c:setup-weak} and
\eqref{c:setup-full} extends to $\omega=z_0$ with zero
incident field, by the same Green identity and the
outgoing exterior Dirichlet well-posedness at $z_0$
established above.
Hence (iii)$\Leftrightarrow$(iv). If $\mathscr A_\tau(z_0)$ is invertible, the holomorphic
inverse theorem implies that $\mathscr A_\tau(z)^{-1}$
is holomorphic near $z_0$. Hence $z_0$ is not a pole.
Conversely, suppose that $\mathscr A_\tau(z_0)$ is not
invertible. If the inverse admitted a holomorphic
extension to $z_0$, continuity would imply that its value
there is an inverse of $\mathscr A_\tau(z_0)$, a contradiction.
Since the inverse is meromorphic, $z_0$ must therefore
be a pole.
Thus (i)$\Leftrightarrow$(ii).
\end{proof}
The local statements combine on intervals. Let $I\subset(0,\infty)$ be
a compact interval containing no zero of $\mathfrak D_+$. Finitely many
of the disks $\mathcal O$ centered in $I$ cover a closed strip
\begin{equation}\label{c:fred-strip}
 S=\{z:\Re z\in I,\ |\Im z|\le\eta\},\qquad\eta>0.
\end{equation}
On overlapping disks the continuations of $\Lambda_R$ agree on a real
interval by uniqueness, hence throughout the overlap by the identity
theorem. Thus, for each fixed $\tau>0$, $\mathscr A_\tau$ is holomorphic
on the union of these disks and its inverse is meromorphic there by
Theorem~\ref{c:fred-meromorphic}. Its poles in $S$ are the
resonances in $S$.

\subsection{Reduction to the physical interface}
To reduce the homogeneous transmission problem to a problem
for $U^-$ in $D$, we express the outgoing exterior field
$U^+$ through its Dirichlet trace on $\Gamma$, which by the
transmission conditions is $\gamma_\Gamma U^-$.
For $z\in\mathcal O$, put
\begin{equation}\label{c:fred-shell-form}
\begin{aligned}
 \mathbb W_R&=\{V\in\mathbb H(D_R):\gamma_\Gamma V=0\},\\
 b_R(z;U,V)&=a_+(z;U,V)
       -\langle\Lambda_R(z)\gamma_RU,\gamma_RV\rangle,
\end{aligned}
\end{equation}
and let $\mathscr B_R(z):\mathbb W_R\to\mathbb W_R^*$ be the
operator of $b_R(z)$ on $\mathbb W_R$. The same coercive plus compact argument used for
\eqref{c:fred-frozen-decomposition} shows that
$\mathscr B_R(z)$ is Fredholm of index zero.
Its holomorphy follows from the volume coefficients
and Proposition~\ref{c:fred-holomorphic}.
Let $\omega>0$ and $W=(w,\chi)\in\ker\mathscr B_R(\omega)$.
Extending $W$ across $\Gamma_R$ as in the proof of
Theorem~\ref{c:fred-real-wellposed} gives an outgoing solution
in $D^+$ with zero trace on $\Gamma$. The uniqueness argument based on
\eqref{c:setup-dirichlet-uniqueness}, applied on $D^+$, gives
$\chi=0$ and $\operatorname{div}w=0$ in $D^+$, and $w=0$ in the
unbounded component. If $W\ne0$, then on some bounded
component $G$ of $D^+$,
\begin{equation}\label{c:fred-cavity}
 0\ne w\in H_0^1(G)^{d},\qquad -\Delta_+^*w=\rho_+\omega^2w .
\end{equation}
There are finitely many such components, each with a discrete
set of Dirichlet eigenfrequencies
\cite[Theorem~4.12]{McLean2000}. We choose $\omega_*$ additionally outside these sets. This is no restriction if $D^+$ is connected.
Then $\mathscr B_R(\omega_*)$ is invertible and, after
decreasing the radius of $\mathcal O$,
$\mathscr B_R(z)^{-1}$ is holomorphic on $\mathcal O$.

Fix a bounded lifting
$\mathcal R_\Gamma:\mathbb H^{1/2}(\Gamma)\to\mathbb H(D_R)$
with $\gamma_\Gamma\mathcal R_\Gamma\phi=\phi$ and
$\gamma_R\mathcal R_\Gamma\phi=0$. For $z\in\mathcal O$ and
$\phi\in\mathbb H^{1/2}(\Gamma)$, set
\begin{equation}\label{c:fred-poisson-dr}
 P(z)\phi:=\mathcal R_\Gamma\phi
 -\mathscr B_R(z)^{-1}\bigl[\,b_R(z;\mathcal R_\Gamma\phi,\cdot)
      |_{\mathbb W_R}\bigr]\in\mathbb H(D_R).
\end{equation}
Then $P(z)\phi$ is the unique weak solution of
$\mathcal L_+(z)U=0$ in $D_R$ with trace $\phi$ on $\Gamma$ and
the exact DtN condition
$\mathcal B_{N,+}^{R}U=\Lambda_R(z)\gamma_RU$ on $\Gamma_R$. Since $\mathcal R_\Gamma$, $b_R(z)$ and $\mathscr B_R(z)^{-1}$ are
bounded, and the last two are holomorphic,
$P:\mathcal O\to\mathcal L(\mathbb H^{1/2}(\Gamma),\mathbb H(D_R))$
is holomorphic. Extending $P(z)\phi$ across
$\Gamma_R$ by the outgoing solution outside $B_R$ with Dirichlet
datum $\gamma_RP(z)\phi$, as in the proof of
Theorem~\ref{c:fred-real-wellposed}, yields the unique outgoing
solution $U_\phi^+(z)$ in $D^+$ with Dirichlet trace $\phi$ on
$\Gamma$. In particular $U_\phi^+(z)|_{D_R}=P(z)\phi$.

\begin{lemma}\label{c:fred-physical-map}
For $z\in\mathcal O$ and $\phi\in\mathbb H^{1/2}(\Gamma)$, write
$U_\phi^+(z)=(u_\phi^+,\theta_\phi^+)$. The physical-interface
exterior map
\begin{equation}\label{c:fred-physical-dtn}
 \Lambda_\Gamma^+(z)\phi=
 \big(\mathcal T_{+,\nu}(u_\phi^+,\theta_\phi^+),
       \lambda_{0,+}\partial_\nu\theta_\phi^+\big)|_\Gamma,
\end{equation} is bounded
from $\mathbb H^{1/2}(\Gamma)$ to $\mathbb H^{-1/2}(\Gamma)$ and
holomorphic in $\mathcal O$.
\end{lemma}

\begin{proof}
Since $\nu$ points into $D_R$ on $\Gamma$ and
$\gamma_R\mathcal R_\Gamma\psi=0$, Green's formula in $D_R$ gives,
as in \eqref{c:fred-dtn-holomorphy-identity},
\begin{equation}\label{c:fred-physical-identity}
 \langle\Lambda_\Gamma^+(z)\phi,\psi\rangle_\Gamma
 =-a_+\bigl(z;P(z)\phi,\mathcal R_\Gamma\psi\bigr),
 \qquad \phi,\psi\in\mathbb H^{1/2}(\Gamma).
\end{equation}
Since $a_+(z)$, $P(z)$ and $\mathcal R_\Gamma$ are bounded,
\begin{equation*}
 |\langle\Lambda_\Gamma^+(z)\phi,\psi\rangle_\Gamma|
 \le C_z\|P(z)\phi\|_{\mathbb H(D_R)}
        \|\mathcal R_\Gamma\psi\|_{\mathbb H(D_R)}
 \le C_z'\|\phi\|_{\mathbb H^{1/2}(\Gamma)}
         \|\psi\|_{\mathbb H^{1/2}(\Gamma)},
\end{equation*}
which proves boundedness. Holomorphy follows from
\eqref{c:fred-physical-identity}, since $P$ and the coefficients
of $a_+(z)$ are holomorphic on $\mathcal O$.
\end{proof}

For a weak solution $U=(u,\theta)\in\mathbb H(D)$ of
$\mathcal L_-^\tau(z)U=0$ in $D$, define the weak conormal trace
\begin{equation}\label{c:fred-interior-flux}
 \mathcal B_-U:=
 \big(\sigma_-^{\rm el}(u)\nu-\gamma_-\theta\nu,
       \lambda_{0,-}\partial_\nu\theta\big),\qquad
 \mathsf D_\tau=\operatorname{diag}(\tau I_{d},1).
\end{equation}
Since $U^+=U_\phi^+(z)$ with $\phi=\gamma_\Gamma U^-$, the
transmission conditions in \eqref{c:setup-full} for the traction
and the heat flux read
$\mathcal B_-U^-=\mathsf D_\tau\Lambda_\Gamma^+(z)\gamma_\Gamma U^-$.
Define the reduced form and its operator
$\mathscr J_\tau(z):\mathbb H(D)\to\mathbb H(D)^*$ by
\begin{equation}\label{c:fred-reduced-form}
 J_\tau(z;U,V)=a_-^\tau(z;U,V)
 -\langle\Lambda_\Gamma^+(z)\gamma_\Gamma U,\gamma_\Gamma V\rangle, \quad
 \langle\mathscr J_\tau(z)U,V\rangle=J_\tau(z;U,V).
\end{equation}

\begin{proposition}\label{c:fred-reduction}
Let $\tau>0$.
\begin{enumerate}[label=\textup{(\roman*)}]
\item $\mathscr J_\tau(z):\mathbb H(D)\to\mathbb H(D)^*$,
$z\in\mathcal O$, is a holomorphic family of bounded Fredholm
operators of index zero.
\item A point $z\in\mathcal O$ belongs to $\Sigma_\tau$ if and only
if $\ker\mathscr J_\tau(z)\ne\{0\}$. For a resonant state in the
sense of Theorem~\ref{c:fred-meromorphic}\textup{(iv)}, the
exterior component is $U^+=U_\phi^+(z)$ with
$\phi=\gamma_\Gamma U^-$.
\item $\mathscr A_\tau$ and $\mathscr J_\tau$ have the same
characteristic values in $\mathcal O$, with the same algebraic
multiplicities.
\end{enumerate}
\end{proposition}

\begin{proof}
Boundedness and holomorphy follow from the trace theorem and
Lemma~\ref{c:fred-physical-map}. In the holomorphic trial
coordinates $(U,w)\mapsto(P(z)\gamma_\Gamma U+w,U)$ and the fixed
test coordinates
$(V,w')\mapsto(\mathcal R_\Gamma\gamma_\Gamma V+w',V)$, with
$w,w'\in\mathbb W_R$, the full pencil $\mathscr A_\tau(z)$ becomes
\begin{equation}\label{c:fred-schur-equivalence}
 \begin{pmatrix}
 \mathscr J_\tau(z)&\mathscr C_R(z)\\0&\mathscr B_R(z)
 \end{pmatrix},
 \qquad
 \langle\mathscr C_R(z)w,V\rangle
   =b_R(z;w,\mathcal R_\Gamma\gamma_\Gamma V).
\end{equation}
Indeed, $\mathfrak a_\tau(z;\cdot,\cdot)
=b_R(z;\cdot,\cdot)+a_-^\tau(z;\cdot,\cdot)$; the lower-left block
vanishes since $b_R(z;P(z)\phi,w')=0$ by
\eqref{c:fred-poisson-dr}, and the upper-left block is
$\mathscr J_\tau(z)$ by \eqref{c:fred-physical-identity}, since
$\gamma_R\mathcal R_\Gamma=0$. As $\mathscr B_R(z)$ is invertible,
holomorphic triangular elimination makes this matrix equivalent to
$\operatorname{diag}(\mathscr J_\tau(z),\mathscr B_R(z))$.
Theorem~\ref{c:fred-meromorphic} then gives \textup{(i)}, and
\textup{(iii)} follows from
\cite[Theorems~3.2 and~5.2]{GohbergSigal1971}. Moreover,
$(U^+,U^-)\in\ker\mathscr A_\tau(z)$ if and only if
$U^-\in\ker\mathscr J_\tau(z)$ and
$U^+=P(z)\gamma_\Gamma U^-$, which gives the first part of
\textup{(ii)}.

By Green's formula in $D$, with the mechanical equation multiplied
by $\tau^{-1}$ and the thermal equation by $\lambda_{0,-}$,
$U^-\in\ker\mathscr J_\tau(z)$ if and only if
\begin{equation}\label{c:fred-reduced-strong}
 \mathcal L_-^\tau(z)U^-=0\quad\text{in }D,\qquad
 \mathcal B_-U^-=\mathsf D_\tau\Lambda_\Gamma^+(z)\gamma_\Gamma U^-
 \quad\text{on }\Gamma.
\end{equation}
Hence, with $\phi=\gamma_\Gamma U^-$, the pair $(U_\phi^+(z),U^-)$ is
an outgoing solution of the homogeneous transmission problem at $z$,
and every such solution has this form by uniqueness of
$U_\phi^+(z)$.
\end{proof}

\section{Uniform estimates in the high-contrast limit}
\label{c:hc-section}

Throughout this section, $\mathfrak K\Subset\mathcal O$ and all constants
are independent of $0<\tau\le1$. Put $h_-:=\lambda_{0,-}\eta_-
=T_0\gamma_-$ and assume $T_0>0$ and $\gamma_-\ne0$.
Let $\mathbb X_\tau$ denote $\mathbb H(D)$ equipped with the
$\tau$-dependent norm
\begin{equation}
\label{c:hc-norm}
 \|U\|_{\mathbb X_\tau}^2
 :=\|u\|_{H^1(D)}^2+\|\theta\|_{L^2(D)}^2
       +\tau\|\nabla\theta\|_{L^2(D)}^2,
 \qquad U=(u,\theta).
\end{equation}
For fixed $\tau>0$ this norm is equivalent to that of
$\mathbb H(D)$.  Accordingly, $\mathbb X_\tau^*$ denotes
$\mathbb H(D)^*$ equipped with the corresponding anti-dual norm.
The rescaled reduced form $\widetilde J_\tau:=\tau J_\tau$ and its
associated operator $A_\tau(z)=\widetilde{\mathscr J}_\tau(z)$ are given by
\begin{equation}
\label{c:hc-form}
\begin{aligned}
 \langle A_\tau(z)U,V\rangle
 ={}&\int_D\bigl[\mathcal E_{d,-}(u,\overline v)
       -\rho_-z^2u\cdot\overline v
       -\gamma_-\theta\Div\overline v
       -iz h_-(\Div u)\overline\vartheta\bigr]\,dx\\
 &+\tau\lambda_{0,-}\bigl[(\nabla\theta,\nabla\vartheta)_D
                -q_-(z)(\theta,\vartheta)_D\bigr]
 -\tau\langle\Lambda_\Gamma^+(z)\gamma_\Gamma U,
                       \gamma_\Gamma V\rangle_\Gamma .
\end{aligned}
\end{equation}
Here $(\cdot,\cdot)_D$ is linear in its first argument and vector-valued
Sobolev norms are denoted without component indices e.g.\ $\|u\|_{H^1(D)}$ for $u\in H^1(D)^{d}$. The qualitative conclusions of Section~\ref{c:fred-section} hold
in $\mathbb X_\tau$, but only the norm \eqref{c:hc-norm} admits
bounds uniform as $\tau\to0$, since \eqref{c:hc-form} controls
$\nabla\theta$ only with weight $\tau$.

The next result is the analogue of
Lemma~\ref{c:fred-auxiliary-lemma} on the physical interface.
Since $\Gamma$ is only Lipschitz, compactness is obtained from the
variational formulation in $D_R$ rather than from boundary
regularity at $\Gamma$.

\begin{proposition}
\label{c:hc-dtn}
There is a block-diagonal, self-adjoint, $z$-independent map
$\Lambda_\Gamma^{+,0}:\mathbb H^{1/2}(\Gamma)
\to\mathbb H^{-1/2}(\Gamma)$ such that
\begin{equation}
\label{c:hc-dtn-decomposition}
 \Lambda_\Gamma^+(z)=\Lambda_\Gamma^{+,0}+K_\Gamma(z),
 \qquad
 -\langle\Lambda_\Gamma^{+,0}\phi,\phi\rangle_\Gamma
 \ge c\|\phi\|_{\mathbb H^{1/2}(\Gamma)}^2,
\end{equation}
where $K_\Gamma(z):\mathbb H^{1/2}(\Gamma)
\to\mathbb H^{-1/2}(\Gamma)$ is compact and holomorphic in $z\in\mathcal O$.
Consequently,
\begin{equation}
\label{c:hc-dtn-garding}
 -\Re\langle\Lambda_\Gamma^+(z)\phi,\phi\rangle_\Gamma
 \ge c\|\phi\|_{\mathbb H^{1/2}(\Gamma)}^2
        -C_{\mathfrak K}\|\phi\|_{\mathbb L^2(\Gamma)}^2,
 \qquad z\in\mathfrak K.
\end{equation}
\end{proposition}

\begin{proof}
Recall the form $b_R(z)$ on $D_R$ from \eqref{c:fred-shell-form}. Let $b_0$ be the corresponding form of the shifted problem
\eqref{c:fred-auxiliary}, with outer map $\Lambda_R^0$ given by:
\begin{equation}
\label{c:hc-shell0}
\begin{aligned}
 b_0(U,V)={}&
 2\mu_+(\varepsilon(u),\varepsilon(v))_{D_R}
 +\lambda_+(\operatorname{div}u,\operatorname{div}v)_{D_R}
 +\beta_u(u,v)_{D_R}\\
 &+\lambda_{0,+}(\nabla\theta,\nabla\vartheta)_{D_R}
 +\lambda_{0,+}\beta_\theta(\theta,\vartheta)_{D_R}
 -\langle\Lambda_R^0\gamma_RU,\gamma_RV\rangle_{\Gamma_R}.
\end{aligned}
\end{equation}
It is block diagonal, since the shifted problem
\eqref{c:fred-auxiliary} is decoupled, Hermitian by
\eqref{c:fred-aux-energy}, and coercive on $\mathbb H(D_R)$
by Korn's inequality and \eqref{c:fred-aux-coercivity}.
Let $B_0:\mathbb W_R\to\mathbb W_R^*$ be the operator of $b_0$ on $\mathbb W_R$, an isomorphism by Lax--Milgram. Let $P_0$ be defined as $P(z)$ in \eqref{c:fred-poisson-dr}, with
$b_0$ and $B_0$ in place of $b_R(z)$ and $\mathscr B_R(z)$. Thus
$\gamma_\Gamma P_0\phi=\phi$ and $b_0(P_0\phi,V)=0$ for
$V\in\mathbb W_R$.
Define $\Lambda_\Gamma^{+,0}$ by the first identity below. Since
$P_0\psi-\mathcal R_\Gamma\psi\in\mathbb W_R$,
\begin{equation}
\label{c:hc-interface0}
 \langle\Lambda_\Gamma^{+,0}\phi,\psi\rangle_\Gamma
 :=-b_0(P_0\phi,\mathcal R_\Gamma\psi)
 =-b_0(P_0\phi,P_0\psi),
 \qquad\phi,\psi\in\mathbb H^{1/2}(\Gamma).
\end{equation}
Hence $\Lambda_\Gamma^{+,0}$ is independent of the lifting and, as
$b_0$ and $P_0$, self-adjoint and block diagonal. For $\psi=\phi$,
the coercivity of $b_0$ and the trace theorem give the lower bound in \eqref{c:hc-dtn-decomposition}.

The form $c_z=b_R(z)-b_0$ defines a compact holomorphic operator
$C(z):\mathbb H(D_R)\to\mathbb H(D_R)^*$ by the same
lower-order factorizations used in
\eqref{c:fred-frozen-decomposition} and the outer DtN compactness
of Proposition~\ref{c:fred-holomorphic}.
Let $\iota:\mathbb W_R\hookrightarrow\mathbb H(D_R)$. Since
$b_R(z;P(z)\phi,V)=b_0(P_0\phi,V)=0$ for $V\in\mathbb W_R$ and
$(P(z)-P_0)\phi\in\mathbb W_R$, subtraction, together with
\eqref{c:fred-physical-identity} and \eqref{c:hc-interface0}, gives
\begin{equation}
\label{c:hc-poisson-difference}
\begin{aligned}
 P(z)-P_0&=-B_0^{-1}\iota^*C(z)P(z),\\
 \langle K_\Gamma(z)\phi,\psi\rangle_\Gamma
 &=-b_0((P(z)-P_0)\phi,\mathcal R_\Gamma\psi)
   -c_z(P(z)\phi,\mathcal R_\Gamma\psi).
\end{aligned}
\end{equation}
Both terms of $K_\Gamma(z)$ are compact, since $C(z)$ is.
Holomorphy follows from that of $P$ and $C$.
Finally, compactness and operator-norm continuity on $\mathfrak K$
imply the Ehrling-type estimate
\begin{equation}
\label{c:hc-compact-interpolation}
 \|K_\Gamma(z)\phi\|_{\mathbb H^{-1/2}(\Gamma)}
 \le\epsilon\|\phi\|_{\mathbb H^{1/2}(\Gamma)}
       +C_{\mathfrak K,\epsilon}\|\phi\|_{\mathbb L^2(\Gamma)},
 \qquad z\in\mathfrak K,
\end{equation}
for every $\epsilon>0$.
Indeed, otherwise normalized counterexamples with vanishing
$\mathbb L^2$ norm converge weakly to zero in $\mathbb H^{1/2}$,
contradicting compactness after extracting $z_n\to z_*$.
Combining this estimate with \eqref{c:hc-dtn-decomposition} proves
\eqref{c:hc-dtn-garding}.
\end{proof}
\begin{proposition}[Uniform weighted estimate]
\label{c:hc-stability}
The operators $A_\tau(z):\mathbb X_\tau\to\mathbb X_\tau^*$ are
bounded uniformly in $z\in\mathfrak K$ and $0<\tau\le1$. Moreover,
there are $\tau_{\mathfrak K}>0$ and $C_{\mathfrak K}>0$ such that,
for all $U=(u,\theta)\in\mathbb H(D)$,
\begin{equation}
\label{c:hc-stability-estimate}
 \|U\|_{\mathbb X_\tau}
 \le C_{\mathfrak K}\bigl(\|A_\tau(z)U\|_{\mathbb X_\tau^*}
                         +\|u\|_{L^2(D)}\bigr),
 \qquad z\in\mathfrak K,\quad0<\tau\le\tau_{\mathfrak K}.
\end{equation}
\end{proposition}

\begin{proof}
The volume terms are uniformly bounded by Cauchy--Schwarz. For the
boundary term, Lemma~\ref{c:fred-physical-map} bounds
$\Lambda_\Gamma^+(z)$ uniformly on $\mathfrak K$, and the trace
theorem gives, since $\tau\le1$,
\begin{equation}
\label{c:hc-weighted-trace}
 \sqrt\tau\,\|\gamma_\Gamma U\|_{\mathbb H^{1/2}(\Gamma)}
 \le C\|U\|_{\mathbb X_\tau}.
\end{equation}
This proves the uniform boundedness of $A_\tau$.

For the estimate \eqref{c:hc-stability-estimate}, we test
$A_\tau(z)U$ against $\mathsf M(z)U=(\alpha(z)u,\beta(z)\theta)$,
where $\alpha(z),\beta(z)\in\mathbb C$ are chosen
so that the real part of the coupling terms in \eqref{c:hc-form}
vanishes, while the elastic and thermal energies keep a positive
real part. Specifically, $\Re z>0$ on $\mathcal O$, a disk centered
at $\omega_*>0$ not containing the origin, so $|\arg z|<\pi/2$ and
we may set
\begin{equation}
\label{c:hc-phase}
 \alpha(z)=e^{-i(\pi/4-\frac12\arg z)},\qquad
 \beta(z)=\frac{\alpha(z)}{T_0|z|},
 \qquad \mathsf M(z)U=(\alpha(z)u,\beta(z)\theta).
\end{equation}
Then $\mathsf M(z)$ is bounded on $\mathbb X_\tau$ uniformly in
$z\in\mathfrak K$ and $\tau$, depends continuously on $z$, and
\begin{equation*}
 \Re\overline{\alpha(z)}=T_0|z|\,\Re\overline{\beta(z)}
 =\cos\bigl(\tfrac\pi4-\tfrac12\arg z\bigr)\ge c>0,
 \qquad z\in\mathfrak K.
\end{equation*}
Moreover, since $\alpha(z)^2=-iz/|z|$ and $h_-=T_0\gamma_-$,
\begin{equation}
\label{c:hc-phase-cancellation}
 \gamma_-\alpha(z)+iz h_-\overline{\beta(z)}=0.
\end{equation}
Thus the real part of the two interior coupling terms in
$\langle A_\tau(z)U,\mathsf M(z)U\rangle$ vanishes.
Let $\phi=\phi_u+\phi_\theta$ be the splitting into displacement and
temperature components. By Proposition~\ref{c:hc-dtn},
$-\Lambda_\Gamma^{+,0}$ is block diagonal, self-adjoint and coercive,
hence
\begin{equation*}
 -\Re\langle\Lambda_\Gamma^{+,0}\phi,\mathsf M(z)\phi\rangle_\Gamma
 =-\Re\overline{\alpha(z)}\,
    \langle\Lambda_\Gamma^{+,0}\phi_u,\phi_u\rangle_\Gamma
  -\Re\overline{\beta(z)}\,
    \langle\Lambda_\Gamma^{+,0}\phi_\theta,\phi_\theta\rangle_\Gamma
 \ge c\|\phi\|_{\mathbb H^{1/2}(\Gamma)}^2 .
\end{equation*}
Bounding the term with $K_\Gamma(z)$ by
\eqref{c:hc-compact-interpolation}, we get
\begin{equation}
\label{c:hc-modified-garding}
 -\Re\langle\Lambda_\Gamma^+(z)\phi,\mathsf M(z)\phi\rangle_\Gamma
 \ge c\|\phi\|_{\mathbb H^{1/2}(\Gamma)}^2
       -C_{\mathfrak K}\|\phi\|_{\mathbb L^2(\Gamma)}^2,
 \qquad z\in\mathfrak K.
\end{equation}

For every $\epsilon>0$ and $w\in H^1(D)$, the compactness of the
trace $H^1(D)\to L^2(\Gamma)$ gives
\begin{equation}
\label{c:hc-compact-trace}
 \|\gamma_\Gamma w\|_{L^2(\Gamma)}^2
 \le\epsilon\|w\|_{H^1(D)}^2+C_\epsilon\|w\|_{L^2(D)}^2 .
\end{equation}
Testing with $\mathsf M(z)U$, using elastic positivity,
\eqref{c:hc-modified-garding}, the second Korn inequality, and
\eqref{c:hc-compact-trace} for $u$ and, with weight $\tau$, for
$\theta$, yields
\begin{equation}
\label{c:hc-energy}
 \|u\|_{H^1(D)}^2+\tau\|\nabla\theta\|_{L^2(D)}^2
 \le C_{\mathfrak K}\bigl(
   \|A_\tau(z)U\|_{\mathbb X_\tau^*}\|U\|_{\mathbb X_\tau}
   +\|u\|_{L^2(D)}^2+\tau\|\theta\|_{L^2(D)}^2\bigr).
\end{equation}

Testing the mechanical row of \eqref{c:hc-form} with $V=(v,0)$ and
applying the inf-sup estimate in \eqref{eq:te-infsup-korn} to
$q=\theta$, we obtain from \eqref{c:hc-weighted-trace} and
$\gamma_-\ne0$
\begin{equation}
\label{c:hc-temperature}
 \|\theta\|_{L^2(D)}\le C_{\mathfrak K}\bigl(
   \|u\|_{H^1(D)}+\|A_\tau(z)U\|_{\mathbb X_\tau^*}
   +\sqrt\tau\,\|U\|_{\mathbb X_\tau}\bigr).
\end{equation}
Since
$\|U\|_{\mathbb X_\tau}\le
(\|u\|_{H^1(D)}^2+\tau\|\nabla\theta\|_{L^2(D)}^2)^{1/2}
+\|\theta\|_{L^2(D)}$, absorption gives, for small $\tau$,
\begin{equation}
\label{c:hc-norm-by-energy}
 \|U\|_{\mathbb X_\tau}+\|\theta\|_{L^2(D)}
 \le C_{\mathfrak K}\bigl(
 (\|u\|_{H^1(D)}^2+\tau\|\nabla\theta\|_{L^2(D)}^2)^{1/2}
 +\|A_\tau(z)U\|_{\mathbb X_\tau^*}\bigr).
\end{equation}
Substituting in \eqref{c:hc-energy} and using Young's inequality, an absorption of the term
$C_{\mathfrak K}\tau(\|u\|_{H^1(D)}^2+\tau\|\nabla\theta\|_{L^2(D)}^2)$
proves \eqref{c:hc-stability-estimate}.
\end{proof}

\begin{corollary}
\label{c:hc-normalization}
Let $z\in\mathfrak K$ and $0<\tau\le\tau_{\mathfrak K}$. Every nonzero
$U=(u,\theta)\in\ker A_\tau(z)$ has $u\ne0$. If it is normalized by
$\rho_-\|u\|_{L^2(D)}^2=1$, then
\begin{equation}
\label{c:hc-normalized-bound}
 \|u\|_{H^1(D)}+\|\theta\|_{L^2(D)}
       +\sqrt\tau\,\|\nabla\theta\|_{L^2(D)}\le C_{\mathfrak K}.
\end{equation}
\end{corollary}

\begin{proof}
If $u=0$, the mechanical equation in \eqref{c:fred-reduced-strong}
and $\gamma_-\ne0$ give $\nabla\theta=0$. The thermal equation then
gives $q_-(z)\theta=0$, hence $\theta=0$ and $U=0$. Thus $u\ne0$
for $U\ne0$, and the normalization is admissible. Then the bound
\eqref{c:hc-normalized-bound} follows from
\eqref{c:hc-stability-estimate} with $A_\tau(z)U=0$.
\end{proof}

\begin{remark}
\label{c:hc-vanishing-remark}
By \eqref{c:hc-weighted-trace}, Lemma~\ref{c:fred-physical-map} and
the Cauchy--Schwarz inequality, for all $U=(u,\theta)$ and
$V=(v,\vartheta)$ in $\mathbb H(D)$ and $z\in\mathfrak K$,
\begin{equation}
\label{c:hc-vanishing-terms}
 \tau|\langle\Lambda_\Gamma^+(z)\gamma_\Gamma U,
                      \gamma_\Gamma V\rangle_\Gamma|
 +\tau|(\nabla\theta,\nabla\vartheta)_D|
 \le C_{\mathfrak K}\sqrt\tau\,
             \|U\|_{\mathbb X_\tau}\|V\|_{\mathbb H(D)}.
\end{equation}
\end{remark}

\section[Wavelength-scale resonances in two and three dimensions]{Wavelength-scale resonances in two and three dimensions}
\label{c:sp-section}

Put $\cV=[H^1(D)]^{d}$, $\cQ=L^2(D)$, and let
\begin{equation}
\label{c:sp-forms}
\begin{aligned}
a(u,v)&=\int_D\bigl[2\mu_-\varepsilon(u):\varepsilon(\overline v)
                  +\lambda_-\Div u\Div\overline v\bigr]\dd x,
 \qquad m(u,v)=\rho_-\int_Du\cdot\overline v\dd x,\\
\cV_\sigma&=\ker(\Div:\cV\to \cQ), \quad
\mathcal R=\{x\mapsto b+Bx:\ b\in\mathbb C^{d},\
             B\in\mathbb C^{d\times d},\ B^\top=-B\}.
\end{aligned}
\end{equation}
The mass inner product $m$ is used for all mechanical orthogonal
projections below. Write
$\cV_{\mathcal R}=\cV\cap\mathcal R^{\perp_m}$,
$\cV_{\sigma,\mathcal R}=\cV_\sigma\cap\mathcal R^{\perp_m}$, and
$\mathcal H_\sigma=\overline{\cV_\sigma}^{\,L^2(D)^{d}}$.

\begin{lemma}
\label{c:sp-korn-pressure}
There are $c,C>0$ such that
\begin{equation}
\label{eq:te-infsup-korn}
a(v,v)\ge c\|v\|_{H^1(D)^{{d}}}^2\quad(v\in \mathcal V_{\mathcal R}),
\qquad
\|q\|_{L^2(D)}\le C\sup_{0\ne v\in \mathcal V}
       \frac{|(q,\Div v)_{L^2(D)}|}{\|v\|_{H^1(D)^{{d}}}}.
\end{equation}
\end{lemma}
\begin{proof}
The first two conditions in \eqref{c:setup-coefficients} give
$a(v,v)\ge c_E\|\varepsilon(v)\|_{L^2(D)}^2$. By Korn's inequality
modulo rigid motions,
$\inf_{r\in\mathcal R}\|v-r\|_{H^1(D)}
\le C\|\varepsilon(v)\|_{L^2(D)}$.
For $v\in\mathcal V_{\mathcal R}$ the infimum may be replaced by
$\|v\|_{H^1(D)}$, since $v$ is $m$-orthogonal to $\mathcal R$ and
the $H^1$ and $L^2$ norms are equivalent on the finite-dimensional
space $\mathcal R$.
Hence $\|v\|_{H^1(D)}\le C\|\varepsilon(v)\|_{L^2(D)}$ on
$\mathcal V_{\mathcal R}$, which, combined with the first bound,
proves the first assertion in \eqref{eq:te-infsup-korn}.

For the second assertion, let $q\in L^2(D)$ and write
$q=q_0+q_D$, where $q_D=|D|^{-1}\int_Dq\dd x$ and $q_0$ has mean
zero. The Bogovski\u{\i}\ operator
\cite[Theorem~4.9(c), (4.12) and Remark~4.10]{CostabelMcIntosh2010}
gives $v_0\in H^1_0(D)^{{d}}$ with $\Div v_0=q_0$ and
$\|v_0\|_{H^1(D)}\le C\|q_0\|_{L^2(D)}$, while $v_1={q_Dx/d}$
satisfies $\Div v_1=q_D$. Hence $v=v_0+v_1$, depending linearly on
$q$, satisfies
\begin{equation}
\label{c:sp-divergence-lift}
 \Div v=q,\qquad \|v\|_{H^1(D)}\le C\|q\|_{L^2(D)} .
\end{equation}
For $q\ne0$, evaluating the quotient in \eqref{eq:te-infsup-korn} at
this $v$ gives $\|q\|_{L^2(D)}^2/\|v\|_{H^1(D)}\ge C^{-1}\|q\|_{L^2(D)}$.
\end{proof}
\begin{remark}\label{c:sp-infsup-rigid}
The inf--sup estimate in \eqref{eq:te-infsup-korn} remains valid with
the supremum taken over $\mathcal V_{\mathcal R}$. Indeed, let $v$ be
as in \eqref{c:sp-divergence-lift} and let $r\in\mathcal R$ be its
$m$-orthogonal projection onto $\mathcal R$. Then
$v-r\in\mathcal V_{\mathcal R}$, $\Div(v-r)=q$, and
$\|v-r\|_{H^1(D)}\le C\|q\|_{L^2(D)}$, since
$\|r\|_{H^1(D)}\le C\|r\|_{L^2(D)}\le C\|v\|_{L^2(D)}$ on the
finite-dimensional space $\mathcal R$.
\end{remark}

\begin{corollary}
\label{c:sp-pressure-recovery}
Let $F\in\mathcal V^*$ vanish on $\mathcal V_\sigma$. Then there is a
unique $p\in \cQ$ such that
$F(v)=(p,\Div v)_{L^2(D)}$ for all $v\in\mathcal V$, and
$\|p\|_{L^2(D)}\le C\|F\|_{\mathcal V^*}$.
\end{corollary}

\begin{proof}
Let $\mathcal R_{\Div}:L^2(D)\to\mathcal V$ denote the bounded
linear map $q\mapsto v$ of \eqref{c:sp-divergence-lift}, so that
$\Div\mathcal R_{\Div}q=q$.
The functional $q\mapsto F(\mathcal R_{\Div}q)$ is bounded and
conjugate-linear on $L^2(D)$, so the Riesz representation theorem
gives $p\in \cQ$ with $F(\mathcal R_{\Div}q)=(p,q)_{L^2(D)}$. For
$v\in\mathcal V$ we have
$v-\mathcal R_{\Div}\Div v\in\mathcal V_\sigma$, hence
$F(v)=F(\mathcal R_{\Div}\Div v)=(p,\Div v)_{L^2(D)}$. Uniqueness
and the bound follow from the inf--sup estimate in
\eqref{eq:te-infsup-korn}.
\end{proof}
\begin{theorem}
\label{c:sp-spectrum}
The form $a$ on $\mathcal V_\sigma$ defines a nonnegative self-adjoint
operator $A_\sigma$ on $\mathcal H_\sigma$ with compact resolvent and
$\ker A_\sigma=\mathcal R$. Its positive eigenvalues, repeated
according to multiplicity, are $\zeta_j^2$, where
\begin{equation}
\label{eq:te-positive-spectrum}
0<\zeta_1\le\zeta_2\le\cdots,\qquad \zeta_j\to\infty,
\qquad \Lambda_{\rm TE}=\{\zeta_j:j\ge1\}.
\end{equation}
For every $z\ne0$, the constrained equation
\begin{equation}
\label{eq:te-constrained-eigenproblem}
u\in\mathcal V_\sigma,\qquad a(u,v)=z^2m(u,v)
\quad(v\in\mathcal V_\sigma)
\end{equation}
holds if and only if there is $p\in \cQ$ such that $(u,p)$ solves the
mixed problem
\begin{equation}
\label{eq:te-mixed-eigenproblem}
a(u,v)-(p,\Div v)_{L^2(D)}=z^2m(u,v),\qquad
(\Div u,q)_{L^2(D)}=0
\quad((v,q)\in\mathcal V\times \cQ).
\end{equation}
In that case $p$ is unique, and
\begin{equation}
\label{c:sp-pressure-bound}
\|p\|_{L^2(D)}\le C\bigl(2\mu_-\|\varepsilon(u)\|_{L^2(D)}
                            +\rho_-|z|^2\|u\|_{L^2(D)}\bigr).
\end{equation}
The nonzero mixed eigenfrequencies in the right half-plane are
precisely $\Lambda_{\rm TE}$; their displacement eigenspaces are
finite-dimensional and lie in $\mathcal V_{\sigma,\mathcal R}$. At
zero, the mixed kernel is $\mathcal R\times\{0\}$.
\end{theorem}

\begin{proof}
Korn's second inequality makes $a+m$ equivalent to the $H^1$ norm on
$\mathcal V_\sigma$, so the form $a$, which is Hermitian, nonnegative
and densely defined in $\mathcal H_\sigma$, is closed. The representation theorem
\cite[Chapter~VI, Theorems~2.1 and~2.6]{Kato1995} therefore yields a
unique nonnegative self-adjoint operator $A_\sigma$ in
$\mathcal H_\sigma$, such that
\begin{equation}\label{c:sp-domain}
 \operatorname{dom}A_\sigma=\bigl\{u\in\mathcal V_\sigma:\
 \exists\,w\in\mathcal H_\sigma,\ a(u,v)=m(w,v)\ \text{for all }
 v\in\mathcal V_\sigma\bigr\},\qquad A_\sigma u=w .
\end{equation}
By the Lax--Milgram theorem \cite[Proposition~11.28]{Brezis2011},
applied to $a+m$ on $\mathcal V_\sigma$, the operator
$(A_\sigma+I)^{-1}$ maps $\mathcal H_\sigma$ boundedly into
$\mathcal V_\sigma$. By Rellich compactness it is compact on
$\mathcal H_\sigma$. If $A_\sigma u=0$, then
$a(u,u)=m(A_\sigma u,u)=0$, hence $\varepsilon(u)=0$ and
$u\in\mathcal R$, since $D$ is connected. Conversely, if $r\in\mathcal R$, then $r\in\mathcal V_\sigma$ and
$a(r,v)=0=m(0,v)$ for all $v\in\mathcal V_\sigma$. Hence
$r\in\operatorname{dom}A_\sigma$ and $A_\sigma r=0$ by
\cite[Chapter~VI, Theorem~2.1]{Kato1995}. Thus
$\ker A_\sigma=\mathcal R$. The spectral
theorem for compact self-adjoint operators
\cite[Theorem~6.8 and Proposition~11.34]{Brezis2011}, applied to
$(A_\sigma+I)^{-1}$ on the separable space $\mathcal H_\sigma$,
shows that the eigenvalues of $A_\sigma$ have finite multiplicity
and tend to $+\infty$. There are infinitely many positive
eigenvalues, because $\mathcal H_\sigma$ contains the fields
$(\partial_2\phi)\mathbf e_1-(\partial_1\phi)\mathbf e_2$,
$\phi\in C_c^\infty(D)$, in either dimension. These span an
infinite-dimensional space, while $\dim\mathcal R=d(d+1)/2$.

By \eqref{c:sp-domain}, $u\in\mathcal V_\sigma$ solves
\eqref{eq:te-constrained-eigenproblem} if and only if
$u\in\operatorname{dom}A_\sigma$ and $A_\sigma u=z^2u$. The functional
$F(v)=a(u,v)-z^2m(u,v)$ belongs to $\mathcal V^*$ and vanishes on
$\mathcal V_\sigma$, so Corollary~\ref{c:sp-pressure-recovery} gives a
unique $p\in \cQ$ with $F(v)=(p,\Div v)_{L^2(D)}$ for all
$v\in\mathcal V$. Together with $\Div u=0$, this is
\eqref{eq:te-mixed-eigenproblem}. Since $\Div u=0$,
\[
 |F(v)|\le\bigl(2\mu_-\|\varepsilon(u)\|_{L^2(D)}
 +\rho_-|z|^2\|u\|_{L^2(D)}\bigr)\|v\|_{H^1(D)},
 \qquad v\in\mathcal V,
\]
and the bound $\|p\|_{L^2(D)}\le C\|F\|_{\mathcal V^*}$ of
Corollary~\ref{c:sp-pressure-recovery} proves
\eqref{c:sp-pressure-bound}. Conversely, the second
equation in \eqref{eq:te-mixed-eigenproblem} gives $\Div u=0$, and
restricting the first to $v\in\mathcal V_\sigma$ gives
\eqref{eq:te-constrained-eigenproblem}.
Testing \eqref{eq:te-constrained-eigenproblem} with
$r\in\mathcal R\subset\mathcal V_\sigma$ gives $z^2m(u,r)=a(u,r)=0$,
hence $m(u,r)=0$ for $z\ne0$. Let $z\ne0$ and let $(u,p)\ne0$ solve
\eqref{eq:te-mixed-eigenproblem}. Then \(u\ne0\), since the unique pressure to \(u=0\) is \(p=0\), and $A_\sigma u=z^2u$. Hence $z^2=\zeta_j^2$ for
some $j$, and $z=\zeta_j$ if $\Re z>0$. Conversely, every $\zeta_j$ is
a mixed eigenfrequency by the equivalence above. For $z=0$, testing with $v=u$ gives
$a(u,u)=0$, hence $u\in\mathcal R$. Then $(p,\Div v)_{L^2(D)}=0$ for
all $v\in\mathcal V$, and the inf--sup estimate in
\eqref{eq:te-infsup-korn} gives $p=0$.
\end{proof}

The mixed equations are equivalently
\begin{equation}
\label{c:sp-strong-limit}
-\mu_-\Delta u+\nabla p=\rho_-z^2u,\qquad \Div u=0\quad\hbox{in }D,
\qquad (2\mu_-\varepsilon(u)-pI_{d})\nu=0\quad\hbox{on }\Gamma.
\end{equation}
Here the boundary condition is the weak normal trace of the total stress;
no separate pressure trace is required. In particular $\Delta p=0$ in
$\mathcal D'(D)$. The pressure is not taken modulo constants, since
mechanical tests range over all of $\mathcal V$.

Recall that $A_\tau(z)=\tau\mathscr J_\tau(z)$ and $h_-=T_0\gamma_-$.
The limiting mixed pencil on $\mathbb Y=\mathcal V\times \cQ$ is
\begin{equation}
\label{c:sp-limiting-pencil}
\langle A_0(z)(u,\theta),(v,\vartheta)\rangle
=a(u,v)-z^2m(u,v)-\gamma_-(\theta,\Div v)_{L^2(D)}
                         -\I zh_-(\Div u,\vartheta)_{L^2(D)}.
\end{equation}
For $z\ne0$, $A_0(z)(u,\theta)=0$ if and only if
$(u,\gamma_-\theta)$ solves \eqref{eq:te-mixed-eigenproblem}.
The operator $A_0(z)$ is used only to identify weak limits in the
following lemma. No convergence $A_\tau(z)\to A_0(z)$ in operator norm
on the varying spaces $\mathbb X_\tau$ is asserted.

\begin{lemma}
\label{c:sp-compactness}
Suppose $\tau_n\downarrow0$, $z_n\in\mathfrak K\Subset\mathcal O$,
$z_n\to z_*$, and
\begin{equation}
\label{eq:te-approx-null}
\sup_n\|U_n\|_{\mathbb X_{\tau_n}}<\infty,
\qquad
\|A_{\tau_n}(z_n)U_n\|_{\mathbb X_{\tau_n}^*}\to0.
\end{equation}
After passing to a subsequence, $u_n\rightharpoonup u_0$ in $\cV$,
$u_n\to u_0$ in $L^2(D)^{d}$, and $\theta_n\rightharpoonup\theta_0$ in $\cQ$.
The pair $(u_0,\gamma_-\theta_0)$ solves
\eqref{eq:te-mixed-eigenproblem} at $z_*$, and
\begin{equation}
\label{c:sp-limit-size}
\limsup_n\|U_n\|_{\mathbb X_{\tau_n}}\le C_{\mathfrak K}\|u_0\|_{L^2(D)}.
\end{equation}
In particular, if $\|U_n\|_{\mathbb X_{\tau_n}}=1$ for all $n$, then
$u_0\ne0$.
For resonant states with $m(u_n,u_n)=1$, which are bounded by
\eqref{c:hc-normalized-bound}, this normalization passes to the
limit and $z_*\in\Lambda_{\rm TE}$.
\end{lemma}
\begin{proof}
By \eqref{eq:te-approx-null} and the definition \eqref{c:hc-norm} of
the weighted norm, $(u_n)$ is bounded in $\mathcal V$ and $(\theta_n)$
is bounded in $\cQ$, while
$\tau_n^{1/2}\|\nabla\theta_n\|_{L^2(D)}\le C$. Weak compactness
\cite[Theorem~3.18]{Brezis2011} and Rellich compactness then give the
stated convergences.
For fixed $W=(v,\vartheta)\in\mathcal V\times H^1(D)$,
$\|W\|_{\mathbb X_{\tau_n}}$ is bounded, so
$\langle A_{\tau_n}(z_n)U_n,W\rangle\to0$ by
\eqref{eq:te-approx-null}. The thermal gradient and DtN terms in
\eqref{c:hc-form} are $O(\tau_n^{1/2})$ by
\eqref{c:hc-vanishing-terms}, and the thermal mass term is
$O(\tau_n)$. Testing with $(0,\vartheta)$ and using
$\Div u_n\rightharpoonup\Div u_0$ in $L^2(D)$, we obtain
$-\I z_*h_-(\Div u_0,\vartheta)_{L^2(D)}=0$ for
$\vartheta\in H^1(D)$, and by density for all $\vartheta\in\cQ$.
Testing with $(v,0)$ and passing to the limit gives
\[
 a(u_0,v)-z_*^2m(u_0,v)-\gamma_-(\theta_0,\Div v)_{L^2(D)}=0,
 \qquad v\in\mathcal V.
\]
Hence $A_0(z_*)(u_0,\theta_0)=0$, that is, $(u_0,\gamma_-\theta_0)$
solves \eqref{eq:te-mixed-eigenproblem} at $z_*$. Taking the limsup
in \eqref{c:hc-stability-estimate}, applied to $U_n$, gives
\eqref{c:sp-limit-size}.
For resonant states with $m(u_n,u_n)=1$, the same convergence gives
$m(u_0,u_0)=1$, hence $u_0\ne0$, and Theorem~\ref{c:sp-spectrum} gives
$z_*\in\Lambda_{\rm TE}$.
\end{proof}
\begin{remark}\label{c:sp-forced-limit}
Let $P$ be a bounded finite-rank operator on $L^2(D)^{d}$, let
$f_n\to f$ in $L^2(D)^{d}$, and set
$\langle\mathscr PU,(v,\vartheta)\rangle=m(Pu,v)$ and
$\langle F_n,(v,\vartheta)\rangle=m(f_n,v)$.
The convergences of Lemma~\ref{c:sp-compactness} still hold if its
residual condition is replaced by
$\|A_{\tau_n}(z_n)U_n+\mathscr PU_n-F_n\|_{\mathbb X_{\tau_n}^*}\to0$.
Since the additional terms enter only the mechanical row,
$\Div u_0=0$ as before, and
\begin{equation}\label{c:sp-forced-limit-eq}
 a(u_0,v)-z_*^2m(u_0,v)-\gamma_-(\theta_0,\Div v)_{L^2(D)}
 +m(Pu_0,v)=m(f,v),\qquad v\in\mathcal V,
\end{equation}
because $Pu_n\to Pu_0$ in $L^2(D)^{d}$. Moreover, since
$(F_n-\mathscr PU_n)(v,\vartheta)=m(f_n-Pu_n,v)$,
\eqref{c:hc-stability-estimate} gives
\begin{equation}\label{c:sp-forced-limit-size}
 \limsup_n\|U_n\|_{\mathbb X_{\tau_n}}\le
 C\bigl(\|u_0\|_{L^2(D)}+\|f-Pu_0\|_{L^2(D)}\bigr).
\end{equation}
In particular, if $f=0$ and $\|U_n\|_{\mathbb X_{\tau_n}}=1$ for all
$n$, then $u_0\ne0$.
\end{remark}
\begin{theorem}
\label{c:sp-uniform-inverse}
Let $\mathfrak K\Subset\mathcal O$. There are
$\tau_{\mathfrak K},C_{\mathfrak K}>0$ such that the following hold for
$0<\tau\le\tau_{\mathfrak K}$ and $z\in\mathfrak K$.
\begin{enumerate}
\item[(i)] If $\mathfrak K\cap\Lambda_{\rm TE}=\varnothing$, then
$A_\tau(z)$ is invertible and
\begin{equation}
\label{eq:te-off-spectrum-inverse}
\|A_\tau(z)^{-1}\|_{\mathcal L(\mathbb X_\tau^*,\mathbb X_\tau)}
\le C_{\mathfrak K}.
\end{equation}
Equivalently, $\|\mathscr J_\tau(z)^{-1}\|_{\mathcal L(\mathbb
X_\tau^*,\mathbb X_\tau)}\le C_{\mathfrak K}\tau$.
\item[(ii)] If $\mathfrak K\cap\Lambda_{\rm TE}\subset\{\omega\}$ for
some $\omega\in\Lambda_{\rm TE}$, then for all
$U=(u,\theta)\in\mathbb H(D)$,
\begin{equation}
\label{eq:uniform-eigenspace-projected-estimate}
\|U\|_{\mathbb X_\tau}\le C_{\mathfrak K}\bigl(
\|A_\tau(z)U\|_{\mathbb X_\tau^*}+\|P_\omega u\|_{L^2(D)}\bigr),
\end{equation}
where $P_\omega$ is the $m$-orthogonal projection of $L^2(D)^{d}$ onto
$E_\omega=\ker(A_\sigma-\omega^2I)$.
\end{enumerate}
\end{theorem}
\begin{proof}
(i) We first prove the uniform estimate
$\|U\|_{\mathbb X_\tau}\le C_{\mathfrak K}
\|A_\tau(z)U\|_{\mathbb X_\tau^*}$ for all $U\in\mathbb H(D)$.
If it fails, there are $\tau_n\downarrow0$, $z_n\in\mathfrak K$ and
$U_n$ with $\|U_n\|_{\mathbb X_{\tau_n}}=1$ such that
$\|A_{\tau_n}(z_n)U_n\|_{\mathbb X_{\tau_n}^*}\to0$. After passing to
a subsequence, $z_n\to z_*\in\mathfrak K$, and
Lemma~\ref{c:sp-compactness} gives $u_0\ne0$ such that
$(u_0,\gamma_-\theta_0)$ solves \eqref{eq:te-mixed-eigenproblem} at
$z_*$. Hence $z_*\in\Lambda_{\rm TE}$ by Theorem~\ref{c:sp-spectrum},
which contradicts $\mathfrak K\cap\Lambda_{\rm TE}=\varnothing$.
The estimate shows that $A_\tau(z)$ is injective. Since it is Fredholm
of index zero by Proposition~\ref{c:fred-reduction}, it is invertible,
and the estimate is then equivalent to
\eqref{eq:te-off-spectrum-inverse}. The bound for
$\mathscr J_\tau(z)^{-1}$ follows from
$\mathscr J_\tau^{-1}=\tau A_\tau^{-1}$.

(ii) If \eqref{eq:uniform-eigenspace-projected-estimate} fails, we
obtain $\tau_n$, $z_n$, $U_n$, $z_*$ and $u_0\ne0$ by the same compactness argument as in (i), with
$z_*\in\Lambda_{\rm TE}$ and, in addition,
$\|P_\omega u_n\|_{L^2(D)}\to0$. Then $z_*=\omega$ and
$u_0\in E_\omega$, while $P_\omega u_n\to P_\omega u_0$ in $L^2(D)^{d}$
gives $P_\omega u_0=0$. Thus $u_0=0$, a contradiction.
\end{proof}

\subsection{Finite-dimensional reduction}
\label{c:sp-finite-reduction}
Fix $\omega\in\Lambda_{\rm TE}\cap\mathcal O$, let $N=\dim E_\omega$,
and choose a real mass-orthonormal basis $e_1,\ldots,e_N$ of
$E_\omega$. Let $p_j\in\cQ$ be the pressure associated with $e_j$ by
Theorem~\ref{c:sp-spectrum}, so that $(e_j,p_j)$ solves
\eqref{eq:te-mixed-eigenproblem} at $z=\omega$, and set
$\Theta_j=p_j/\gamma_-$. Define $\Pi:\mathbb X_\tau\to\mathbb C^N$,
$F:\mathbb C^N\to\mathbb X_\tau^*$ and $\widehat A_\tau(z)$ by
\begin{equation}
\label{c:sp-augmentation}
(\Pi U)_j=m(u,e_j),\qquad
\langle Fc,(v,\vartheta)\rangle
=m\Bigl(\sum_{j=1}^Nc_je_j,v\Bigr),\qquad
\widehat A_\tau(z)=A_\tau(z)+F\Pi.
\end{equation}
We have $|\Pi U|\le C\|u\|_{L^2(D)}$ and
$\|Fc\|_{\mathbb X_\tau^*}\le C|c|$ with $C$ independent of
$0<\tau\le1$. Moreover,
$\langle F\Pi U,(v,\vartheta)\rangle=m(P_\omega u,v)$, that is,
$F\Pi$ is the operator $\mathscr P$ of
Remark~\ref{c:sp-forced-limit} with $P=P_\omega$.

\begin{proposition}
\label{c:sp-augmented}
There are $r,\tau_0,C>0$ such that
$\overline{B_r(\omega)}\Subset\mathcal O$ contains no other limiting
frequency and
\begin{equation}
\label{eq:te-augmented-inverse}
\sup_{z\in\overline{B_r(\omega)}}
\|\widehat A_\tau(z)^{-1}\|_{\mathcal L(\mathbb X_\tau^*,\mathbb X_\tau)}
\le C\qquad(0<\tau<\tau_0).
\end{equation}
The inverse is holomorphic. With
$d(z)=1+\omega^2-z^2$ and $W_\tau(z)=\widehat A_\tau(z)^{-1}F$,
\begin{equation}
\label{c:sp-observed-limit}
\Pi W_\tau(z)\longrightarrow d(z)^{-1}I_N
\quad\hbox{uniformly on }\overline{B_r(\omega)}
\hbox{ as }\tau\to0.
\end{equation}
\end{proposition}
\begin{proof}
Let $\widehat A_0(z):=A_0(z)+F\Pi$ be the limiting augmented pencil
on $\mathbb Y$. The operator
$A_\sigma+P_\omega$ is self-adjoint in $\mathcal H_\sigma$ since $P_\omega$ is the $m$-orthogonal projection onto $E_\omega\subset\mathcal H_\sigma$, and has the
same eigenbasis as $A_\sigma$, with eigenvalue $\omega^2+1$ on
$E_\omega$ and unchanged eigenvalues elsewhere. Hence $\omega^2$ is
not in its spectrum, which is discrete, and we choose $r$ such that
$\overline{B_r(\omega)}\Subset\mathcal O$ and $z^2$ is not an
eigenvalue of $A_\sigma+P_\omega$ for $z\in\overline{B_r(\omega)}$.
In particular, $\overline{B_r(\omega)}\cap\Lambda_{\rm TE}=\{\omega\}$
and $d(z)\ne0$ there.

Let $z\in\overline{B_r(\omega)}$ and $\widehat A_0(z)(u,\theta)=0$. As
in the proof of Theorem~\ref{c:sp-spectrum}, $\Div u=0$ and, by
\eqref{c:sp-domain}, $u\in\operatorname{dom}A_\sigma$ with
$(A_\sigma+P_\omega)u=z^2u$. Hence $u=0$. Then
$(\theta,\Div v)_{L^2(D)}=0$ for all $v\in\mathcal V$, so $\theta=0$
by \eqref{eq:te-infsup-korn}. Thus $\ker\widehat A_0(z)=\{0\}$.

We first prove that
$\|U\|_{\mathbb X_\tau}\le C\|\widehat A_\tau(z)U\|_{\mathbb X_\tau^*}$
for $z\in\overline{B_r(\omega)}$ and small $\tau$. If this fails,
there are $\tau_n\downarrow0$, $z_n\to z_*$ in
$\overline{B_r(\omega)}$ and $U_n$ with
$\|U_n\|_{\mathbb X_{\tau_n}}=1$ and
$\|\widehat A_{\tau_n}(z_n)U_n\|_{\mathbb X_{\tau_n}^*}\to0$.
Remark~\ref{c:sp-forced-limit} with $P=P_\omega$ and $f=0$ gives
$u_0\ne0$, $\Div u_0=0$ and \eqref{c:sp-forced-limit-eq}, that is,
$\widehat A_0(z_*)(u_0,\theta_0)=0$, which contradicts
$\ker\widehat A_0(z_*)=\{0\}$. As a finite-rank perturbation of
$A_\tau(z)$, the operator $\widehat A_\tau(z)$ is Fredholm of index
zero. Hence it is invertible, \eqref{eq:te-augmented-inverse} holds,
and the inverse is holomorphic in $z$.

For \eqref{c:sp-observed-limit}, let $\mathbf e_j$ be the $j$th unit
vector of $\mathbb C^N$ and $W_\tau^j(z)=W_\tau(z)\mathbf e_j$. Since
$(e_j,\gamma_-\Theta_j)$ solves \eqref{eq:te-mixed-eigenproblem} at
$\omega$, $\Div e_j=0$ and $P_\omega e_j=e_j$, we have
$\widehat A_0(z)(e_j,\Theta_j)=d(z)F\mathbf e_j$. As
$\ker\widehat A_0(z)=\{0\}$, the unique solution of
$\widehat A_0(z)W=F\mathbf e_j$ is $d(z)^{-1}(e_j,\Theta_j)$.

If \eqref{c:sp-observed-limit} fails, there are $\epsilon>0$, an index
$j$, $\tau_n\downarrow0$ and $z_n\to z_*$ in $\overline{B_r(\omega)}$
such that
$|\Pi W_{\tau_n}^j(z_n)-d(z_n)^{-1}\mathbf e_j|\ge\epsilon$. The
sequence $U_n=W_{\tau_n}^j(z_n)$ is bounded by
\eqref{eq:te-augmented-inverse} and satisfies
$\widehat A_{\tau_n}(z_n)U_n=F\mathbf e_j$. By
Remark~\ref{c:sp-forced-limit} with $P=P_\omega$ and $f_n=e_j$, a
subsequence such that $u_n\to u_0$ in $L^2(D)^{d}$ with
$\widehat A_0(z_*)(u_0,\theta_0)=F\mathbf e_j$. Hence
$u_0=d(z_*)^{-1}e_j$ and $\Pi U_n\to d(z_*)^{-1}\mathbf e_j$. Since
$d(z_n)\to d(z_*)\ne0$, this is a contradiction.
\end{proof}
The distinction between exclusion and existence is important.
Lemma~\ref{c:sp-compactness} shows that any limit in $\mathcal O$ of
resonances as $\tau\to0$ belongs to $\Lambda_{\rm TE}$. The following
theorem gives the converse for each
$\omega\in\Lambda_{\rm TE}\cap\mathcal O$ and counts the nearby
resonances with algebraic multiplicity.
\begin{theorem}[Local resonance count]
\label{c:sp-resonance-count}
Let $\omega\in\Lambda_{\rm TE}\cap\mathcal O$, let $N=\dim E_\omega$,
and let $r$ be as in Proposition~\ref{c:sp-augmented}.
\begin{enumerate}
\item[(i)] For all sufficiently small $\tau>0$, the disk
$B_r(\omega)$ contains exactly $N$ resonances in $\Sigma_\tau$,
counted with algebraic multiplicity, and
$\Sigma_\tau\cap\partial B_r(\omega)=\varnothing$. These resonances
converge to $\omega$ as $\tau\to0$.
\item[(ii)] For every compact set
$\mathfrak K\subset\mathcal O\setminus\Lambda_{\rm TE}$ there is
$\tau_{\mathfrak K}>0$ such that
$\Sigma_\tau\cap\mathfrak K=\varnothing$ for
$0<\tau\le\tau_{\mathfrak K}$.
\end{enumerate}
\end{theorem}
\begin{proof}
(i) Let $0<\tau<\tau_0$ and $z\in\overline{B_r(\omega)}$, with
$\tau_0$ as in Proposition~\ref{c:sp-augmented}. Since
$\widehat A_\tau=A_\tau+F\Pi$ and $W_\tau=\widehat A_\tau^{-1}F$,
\begin{equation}
\label{c:sp-characteristic-matrix}
A_\tau(z)=\widehat A_\tau(z)(I-W_\tau(z)\Pi),\qquad
H_\tau(z):=I_N-\Pi W_\tau(z).
\end{equation}
The operators $I-W_\tau\Pi$ and $H_\tau$ are the two Schur complements
of the holomorphic block matrix
$\left(\begin{smallmatrix}I&W_\tau\\\Pi&I_N\end{smallmatrix}\right)$.
Since $\widehat A_\tau(z)$ is invertible, holomorphic block elimination
with invertible factors shows that $A_\tau$ and $H_\tau$ have the same
characteristic values in $\overline{B_r(\omega)}$, with the same
algebraic multiplicities. For the matrix function $H_\tau$, these
multiplicities are the orders of the zeros of $\det H_\tau$
\cite[Theorems~5.1 and~5.2]{GohbergSigal1971}. By Proposition~\ref{c:fred-reduction}\textup{(iii)} and
$A_\tau=\tau\mathscr J_\tau$, these zeros are the resonances in
$\Sigma_\tau\cap\overline{B_r(\omega)}$, with their algebraic
multiplicities.
By \eqref{c:sp-observed-limit},
\begin{equation}
\label{c:sp-determinant-limit}
H_\tau(z)\longrightarrow H_0(z):=
\frac{\omega^2-z^2}{1+\omega^2-z^2}I_N,
\qquad
\det H_\tau(z)\longrightarrow\det H_0(z)=
\left(\frac{\omega^2-z^2}{1+\omega^2-z^2}\right)^N
\end{equation}
uniformly on $\overline{B_r(\omega)}$ as $\tau\to0$. The function
$\det H_0$ has the single zero $\omega$ in $\overline{B_r(\omega)}$,
of order $N$, and does not vanish on $\partial B_r(\omega)$. Hence
$|\det H_\tau-\det H_0|<|\det H_0|$ on $\partial B_r(\omega)$ for
small $\tau$. By Rouch\'e's theorem, $\det H_\tau$ then has exactly
$N$ zeros in $B_r(\omega)$, counted with multiplicity, and none on
$\partial B_r(\omega)$. The same argument on $B_\rho(\omega)$,
$0<\rho<r$, shows that they converge to $\omega$.

(ii) By Theorem~\ref{c:sp-uniform-inverse}\textup{(i)},
$A_\tau(z)=\tau\mathscr J_\tau(z)$ is invertible for
$z\in\mathfrak K$ and $0<\tau\le\tau_{\mathfrak K}$. Hence
$\Sigma_\tau\cap\mathfrak K=\varnothing$ by
Proposition~\ref{c:fred-reduction}\textup{(ii)}.
\end{proof}
Here algebraic multiplicity means the characteristic multiplicity of
the holomorphic Fredholm pencil $\mathscr A_\tau$, equivalently, by
Proposition~\ref{c:fred-reduction} and
\eqref{c:sp-characteristic-matrix}, the order of the zero of
$\det H_\tau$. In general, this multiplicity can differ from both the
dimension of the kernel and the pole order of an entry of
$H_\tau^{-1}$. In particular, there need not be
$N$ distinct resonances.

Let $I$ and $S$ be as in \eqref{c:fred-strip}, and suppose that $I$
contains no Dirichlet eigenfrequency in \eqref{c:fred-cavity}.
After decreasing $\eta$, if necessary, $S$ is covered by disks on which
Proposition~\ref{c:fred-reduction} applies. Let
$\omega_1,\ldots,\omega_J$ be the elements of $\Lambda_{\rm TE}\cap I$
and let $B_{\rho_j}(\omega_j)$ be disjoint disks, with $\rho_j$ not
larger than the radius in Proposition~\ref{c:sp-augmented}. By
Theorem~\ref{c:sp-resonance-count}, for all sufficiently small $\tau$,
each $B_{\rho_j}(\omega_j)$ contains exactly $\dim E_{\omega_j}$
resonances, counted with algebraic multiplicity, and $S$ contains no
resonance outside these disks.

\subsection{The local resolvent and first complex corrections}
\label{subsec:te-completed-reduction}

The finite-rank reduction also describes the resolvent near the selected
frequency $\omega$. Recall $W_\tau=\widehat A_\tau^{-1}F$ and
$H_\tau=I_N-\Pi W_\tau$ from \eqref{c:sp-characteristic-matrix}.

\begin{proposition}
\label{prop:te-local-resolvent}
For sufficiently small $\tau$ and
$z\in\overline{B_r(\omega)}\setminus\Sigma_\tau$,
\begin{equation}
\label{eq:te-resolvent-formula}
A_\tau(z)^{-1}=\widehat A_\tau(z)^{-1}
 +W_\tau(z)H_\tau(z)^{-1}\Pi\widehat A_\tau(z)^{-1},
\end{equation}
and
\begin{equation}
\label{eq:te-resolvent-comparison}
C^{-1}\bigl(1+\|H_\tau(z)^{-1}\|\bigr)
\le 1+\|A_\tau(z)^{-1}\|_{\mathcal L(\mathbb X_\tau^*,\mathbb X_\tau)}
\le C\bigl(1+\|H_\tau(z)^{-1}\|\bigr),
\end{equation}
with $C$ independent of $z$ and $\tau$.
\end{proposition}
\begin{proof}
By \eqref{c:sp-characteristic-matrix} and
$(I-W_\tau\Pi)^{-1}=I+W_\tau H_\tau^{-1}\Pi$, we obtain
\eqref{eq:te-resolvent-formula}. The uniform bounds on $F$, $\Pi$ and
$\widehat A_\tau^{-1}$ then give the upper bound in
\eqref{eq:te-resolvent-comparison}, and
$H_\tau^{-1}=I_N+\Pi A_\tau^{-1}F$ gives the lower bound.
\end{proof}

The preceding results, including the resonance count in
Theorem~\ref{c:sp-resonance-count} and the
Proposition~\ref{prop:te-local-resolvent}, require only Lipschitz
regularity of $\Gamma$. The coefficient of $\tau$ in the resonance expansion \eqref{eq:te-first-order-branches} involves $\nabla\Theta_j$ and
$\gamma_\Gamma\Theta_j$, which requires additional regularity.

\begin{assumption}
\label{ass:te-pressure-h1}
The pressures $p_j$ associated with the basis $e_1,\ldots,e_N$ of
$E_\omega$ belong to $H^1(D)$ for $j=1,\ldots,N$. Equivalently,
$\Theta_j=p_j/\gamma_-\in H^1(D)$ for each $j$.
\end{assumption}

If $\Gamma$ is of class $C^{2,1}$, this assumption holds for every
eigenspace. Indeed, adding $\mu_-e$ to both sides of the first
equation in \eqref{c:sp-strong-limit} gives a Stokes resolvent problem
with zero traction and datum in $L^2(D)^d$. Its solution belongs to
$H^2(D)^d\times H^1(D)$ by \cite[Theorem~2.1]{ShibataShimizu} and
coincides with $(e,p)$ by uniqueness. The assumption also holds if $D$
is a convex polygon \cite[Corollary~2.1]{Li2020}.

Set $U_j=(e_j,\Theta_j)$ and write
\begin{equation}
\label{eq:te-b0-b1-decomposition}
\widetilde J_\tau(z;U,V)=b_0(z;U,V)+\tau b_1(z;U,V),
\qquad b_0(z;U,V)=\langle A_0(z)U,V\rangle,
\end{equation}
where $A_0$ is \eqref{c:sp-limiting-pencil} and
\begin{equation}
\label{eq:te-b1}
\begin{aligned}
b_1(z;U,V)={}&\lambda_{0,-}
 \bigl[(\nabla\theta,\nabla\vartheta)_D
                      -q_-(z)(\theta,\vartheta)_D\bigr]-\langle\Lambda_\Gamma^+(z)\gamma_\Gamma U,
                                      \gamma_\Gamma V\rangle_\Gamma.
\end{aligned}
\end{equation}
This form is uniformly bounded on $\mathbb H(D)\times\mathbb H(D)$, but not
uniformly on $\mathbb X_\tau\times\mathbb X_\tau$ as $\tau\to0$.
Motivated by the choice of test function in the proof of
Lemma~\ref{c:setup-exterior-dirichlet}, we set, for $z$ near $\omega$,
\begin{equation}
\label{eq:te-left-states}
Z_i(z)=\left(e_i,\frac{\I}{\overline zT_0}\Theta_i\right),
\qquad d(z)=1+\omega^2-z^2.
\end{equation}
With this choice, $\Div e_i=0$, and the pressure term obtained by
testing the mixed eigenproblem against $u$ is canceled by
$-\I zh_-(\Div u,\I\Theta_i/(\overline zT_0))_D$. Hence, for every
$U=(u,\theta)$,
\begin{equation}
\label{eq:te-left-state-cancellation}
b_0(z;U,Z_i(z))=(\omega^2-z^2)m(u,e_i).
\end{equation}
Since the form is conjugate-linear in its second slot, evaluation at the
antiholomorphic $Z_i(z)$ is holomorphic in $z$.
\begin{lemma}
\label{lem:te-first-coefficient-convergence}
Under Assumption~\ref{ass:te-pressure-h1}, let $r,\tau_0$ be as in
Proposition~\ref{c:sp-augmented} and
$W_\tau^j(z)=W_\tau(z)\mathbf e_j$. Uniformly for $0<\tau<\tau_0$ and
$z\in\overline{B_r(\omega)}$,
\begin{equation}
\label{eq:te-column-estimates}
\|W_\tau^j(z)-d(z)^{-1}U_j\|_{\mathbb X_\tau}\le C\sqrt\tau,
\qquad \|W_\tau^j(z)\|_{\mathbb H(D)}\le C.
\end{equation}
Define
\begin{equation}
\label{eq:te-Ctau}
C_\tau(z)_{ij}:=b_1(z;W_\tau^j(z),Z_i(z)),
\qquad C_0(z)_{ij}:=d(z)^{-1}b_1(z;U_j,Z_i(z)).
\end{equation}
Then $C_\tau$ and $C_0$ are holomorphic, $C_\tau\to C_0$ uniformly on
$\overline{B_r(\omega)}$, and
\begin{equation}
\label{eq:te-exact-scaled-matrix}
d(z)H_\tau(z)=(\omega^2-z^2)I_N+\tau C_\tau(z).
\end{equation}
\end{lemma}
\begin{proof}
Since $\widehat A_0(z)U_j=d(z)F\mathbf e_j$, substituting $d^{-1}U_j$ into
$\widehat A_\tau W_\tau^j=F\mathbf e_j$ leaves the residual
$\tau b_1(z;d^{-1}U_j,\cdot)$. For $V=(v,\vartheta)$, the gradient term
of $b_1$ is estimated by Cauchy--Schwarz and
$\sqrt\tau\|\nabla\vartheta\|_{L^2(D)}\le\|V\|_{\mathbb X_\tau}$, and the
boundary term by the trace estimate
$\|\gamma_\Gamma V\|_{\mathbb H^{1/2}(\Gamma)}
\le C\tau^{-1/2}\|V\|_{\mathbb X_\tau}$. Hence the residual has
$\mathbb X_\tau^*$ norm at most $C\sqrt\tau$. By the estimate \eqref{eq:te-augmented-inverse}, this proves the first bound in
\eqref{eq:te-column-estimates}. For the second, write
$W_\tau^j=(w_\tau^j,\theta_\tau^j)$. Then the first bound contains
$\sqrt\tau\|\nabla(\theta_\tau^j-d^{-1}\Theta_j)\|_{L^2(D)}\le C\sqrt\tau$,
so $\theta_\tau^j$ is uniformly bounded in $H^1(D)$. 
Let $\tau_n\downarrow0$ and $z_n\to z$ in $\overline{B_r(\omega)}$, and write
$W_{\tau_n}^j(z_n)=(w_n,\theta_n)$. By \eqref{eq:te-column-estimates},
$w_n\to d(z)^{-1}e_j$ in $H^1(D)^d$, $\theta_n\to d(z)^{-1}\Theta_j$ in
$L^2(D)$ and $\theta_n\rightharpoonup d(z)^{-1}\Theta_j$ in $H^1(D)$.

Since $Z_i(z_n)\to Z_i(z)$ in $\mathbb H(D)$ and
$\Lambda_\Gamma^+$ is continuous, the
gradient and trace pairings in $b_1$ pass to the limit, and
$C_{\tau_n}(z_n)_{ij}\to d(z)^{-1}b_1(z;U_j,Z_i(z))=C_0(z)_{ij}$.
Since $C_0$ is continuous and the sequences were arbitrary, compactness
of $\overline{B_r(\omega)}$ gives $C_\tau\to C_0$ uniformly.
Finally, testing $\widehat A_\tau W_\tau^j=F\mathbf e_j$ with $Z_i(z)$
gives $d(z)(\Pi W_\tau)_{ij}+\tau C_\tau(z)_{ij}=\delta_{ij}$ by
\eqref{eq:te-left-state-cancellation}, which proves
\eqref{eq:te-exact-scaled-matrix} since $H_\tau=I_N-\Pi W_\tau$.
\end{proof}

Define the first effective matrix by
$C^{(1)}_{ij}(\omega):=-b_1(\omega;U_j,Z_i(\omega))=-C_0(\omega)_{ij}$.
Explicitly,
\begin{equation}
\label{eq:te-effective-H-explicit}
\begin{aligned}
C^{(1)}_{ij}(\omega)={}&
\left\langle\Lambda_\Gamma^+(\omega)\gamma_\Gamma(e_j,\Theta_j),
 \gamma_\Gamma\left(e_i,\frac{\I}{\omega T_0}\Theta_i\right)
\right\rangle_\Gamma\\
&+\frac{\I\lambda_{0,-}}{\omega T_0}
                 (\nabla\Theta_j,\nabla\Theta_i)_D
 +\frac{\lambda_{0,-}}{\kappa_-T_0}(\Theta_j,\Theta_i)_D.
\end{aligned}
\end{equation}
The last term defines a Hermitian matrix, while the gradient
term accounts for thermal dissipation in $D$. The boundary
term involves the thermoelastic DtN map acting on the coupled
datum $\gamma_\Gamma(e_j,\Theta_j)$ and contains both
radiation and thermal dissipation in $D^+$.
These contributions are quantified in
Proposition~\ref{prop:te-positive-damping}.

\begin{theorem}[First-order resonance asymptotics]
\label{thm:te-first-order-resonances}
Under Assumption~\ref{ass:te-pressure-h1}, let
$\varkappa_1,\ldots,\varkappa_N$
be the eigenvalues of $C^{(1)}(\omega)$, counted with algebraic multiplicity.
The resonances in Theorem~\ref{c:sp-resonance-count} can be labeled so that
\begin{equation}
\label{eq:te-first-order-branches}
z_\ell(\tau)=\omega-\frac{\tau}{2\omega}\varkappa_\ell+o(\tau)
\quad\text{as }\tau\to0,
\qquad \ell=1,\ldots,N.
\end{equation}
\end{theorem}
\begin{proof}
Let $z\in\Sigma_\tau\cap B_r(\omega)$ and choose
$c\in\ker H_\tau(z)$ with $|c|=1$. Then \eqref{eq:te-exact-scaled-matrix}
gives $(\omega^2-z^2)c=-\tau C_\tau(z)c$, so $|z-\omega|\le C\tau$ since
$C_\tau$ is bounded by \eqref{eq:te-column-estimates}. Moreover, \eqref{eq:te-exact-scaled-matrix}, $C_\tau\to C_0$ and the
holomorphy of $C_0$ yield, uniformly as $(\tau,z)\to(0,\omega)$,
\begin{equation}
\label{eq:te-matrix-first-expansion}
\begin{aligned}
d(z)H_\tau(z)={}&-2\omega(z-\omega)I_N-\tau C^{(1)}(\omega)+O(|z-\omega|^2)+O(\tau|z-\omega|)+o(\tau).
\end{aligned}
\end{equation}
Set $z=\omega+\tau{\delta}$ and
$p({\delta})=\det(-2\omega{\delta} I_N-C^{(1)}(\omega))$. By
\eqref{eq:te-matrix-first-expansion},
$\tau^{-N}\det\bigl(d(z)H_\tau(z)\bigr)\to p({\delta})$ as $\tau\to0$,
uniformly for ${\delta}$ in compact sets. The roots of $p$ are
$-\varkappa_\ell/(2\omega)$. Let ${\delta_*}$ be one of them, of multiplicity
$k_*$, and let $\varepsilon>0$ be such that $p\ne0$ for
$0<|{\delta}-{\delta_*}|\le\varepsilon$. By Rouch\'e's theorem, for small $\tau$,
$\det H_\tau(\omega+\tau{\delta})$ has exactly $k_*$ zeros in
$|{\delta}-{\delta_*}|<\varepsilon$, counted with multiplicity. The
multiplicities $k_*$ sum to $N$, so by
Theorem~\ref{c:sp-resonance-count} these zeros are all the resonances
in $B_r(\omega)$. Since $\varepsilon$ is arbitrary, this gives
\eqref{eq:te-first-order-branches}.
\end{proof}
The argument does not require the resonances to be simple or to depend
analytically on $\tau$. The factor $2\omega$ uses the mass-orthonormal
basis; for an unweighted $L^2$-orthonormal basis the denominator is
$2\rho_-\omega$, with the corresponding unweighted matrix entries.

\subsection{Radiative and thermal contributions to the width}
For $G=(g_u,g_\theta)\in\mathbb H^{1/2}(\Gamma)$, let
$(u_G^+,\theta_G^+)$ be its outgoing extension at the real frequency
$\omega>0$ and $u_{G,s}^+$ its shear part. Set
$\mathcal S_\omega G=(g_u,\I g_\theta/(\omega T_0))$ and
$\mathcal F_{\rm rad}(G):=\mu_+k_{s,+}\lim_{A\to\infty}
\int_{\partial B_A}|u_{G,s}^+|^2\,dS$.
As in the proof of Lemma~\ref{c:setup-exterior-dirichlet}, Green's
formula on $B_A\setminus\overline D$ with the weighted test field
$(u_G^+,\I\theta_G^+/(\omega T_0))$ gives, after taking imaginary parts
and letting $A\to\infty$,
\begin{equation}
\label{eq:te-exterior-dissipation}
\operatorname{Im}\langle\Lambda_\Gamma^+(\omega)G,
                                      \mathcal S_\omega G\rangle_\Gamma
=\mathcal F_{\rm rad}(G)+\frac{\lambda_{0,+}}{\omega T_0}
                    \|\nabla\theta_G^+\|_{L^2(D^+)}^2\ge0.
\end{equation}
Here the outward normal on $\Gamma$ is $-\nu$, and the imaginary
part of the boundary integral over $\partial B_A$ converges
to $\mathcal F_{\rm rad}(G)$.

\begin{proposition}
\label{prop:te-positive-damping}
Under the assumptions of Theorem~\ref{thm:te-first-order-resonances},
$D^{(1)}=(C^{(1)}-C^{(1)*})/(2\I)$ is positive definite. Consequently,
\begin{equation}
\label{eq:te-positive-widths}
\operatorname{Im}\varkappa_\ell>0,
\qquad
-\operatorname{Im}z_\ell(\tau)
=\frac{\tau}{2\omega}\operatorname{Im}\varkappa_\ell+o(\tau)
\quad\text{as }\tau\to0.
\end{equation}
For $c\in\mathbb C^N$, write $e_c=\sum_jc_je_j$,
$\Theta_c=\sum_jc_j\Theta_j$ and
$G_c=\gamma_\Gamma(e_c,\Theta_c)$. Then
\begin{equation}
\label{eq:te-loss-decomposition}
\begin{aligned}
c^*D^{(1)}c={}&\mathcal F_{\rm rad}(G_c)
 +\frac{\lambda_{0,+}}{\omega T_0}            \|\nabla\theta_{G_c}^+\|_{L^2(D^+)}^2+\frac{\lambda_{0,-}}{\omega T_0}
                    \|\nabla\Theta_c\|_{L^2(D)}^2.
\end{aligned}
\end{equation}
\end{proposition}
\begin{proof}
Since $c^*D^{(1)}c=\operatorname{Im}(c^*C^{(1)}c)$,
\eqref{eq:te-loss-decomposition} follows from
\eqref{eq:te-effective-H-explicit} and
\eqref{eq:te-exterior-dissipation}.
If $c^*D^{(1)}c=0$, then $\Theta_c$ is constant on the connected set $D$.
In $D_\infty^+$, decay at infinity gives $\theta_{G_c}^+=0$, the thermal
equation gives $\Div u_{G_c}^+=0$, and Rellich's lemma gives
$u_{G_c}^+=0$. Hence $G_c=0$ on the part of $\Gamma$ adjacent to
$D_\infty^+$, so $\Theta_c=0$ in $D$, $p_c=0$ and $\gamma_\Gamma e_c=0$
there. By \eqref{c:sp-strong-limit}, $2\mu_-\varepsilon(e_c)\nu=0$ on
$\Gamma$. Moreover, $-\mu_-\Delta e_c=\rho_-\omega^2e_c$ in $D$, with zero Dirichlet
and traction traces on the part of $\Gamma$ adjacent to $D_\infty^+$.
As in the proof of Theorem~\ref{c:fred-real-wellposed}, the extension of
$e_c$ by zero across that part solves the same equation, so $e_c=0$ in the connected
domain $D$ by unique continuation. Hence $c=0$, so $D^{(1)}$ is positive definite. If
$C^{(1)}v=\varkappa_\ell v$ with $|v|=1$, then
$\operatorname{Im}\varkappa_\ell=\operatorname{Im}(v^*C^{(1)}v)
=v^*D^{(1)}v>0$, and \eqref{eq:te-first-order-branches} gives
\eqref{eq:te-positive-widths}.
\end{proof}

\subsection[Wavelength-scale resonances of a ball]{Wavelength-scale resonances of a ball}
\label{subsec:sphere-positive}
The toroidal sector of a ball gives an explicit instance of
Theorem~\ref{main:wavelength}, proved in
Theorems~\ref{c:sp-resonance-count}
and~\ref{thm:te-first-order-resonances}, and will also serve at the
subwavelength scale. Let $D=B_R\subset\mathbb R^3$, with outward radial unit vector
$\nu=x/|x|$. For $a\in\mathbb C^3$, the degree-one toroidal fields
\begin{equation}
 u^-=A j_1(k_-r)(a\times\nu),\qquad
 u^+=B h_1^{(1)}(k_+r)(a\times\nu),\qquad
 \theta^\pm=0,\qquad k_\pm=z\sqrt{\rho_\pm/\mu_\pm}
 \label{eq:z-sphere-rot-fields}
\end{equation}
have zero divergence. Their tangential traction is $\mu(f'-f/r)(a\times\nu)$
for radial amplitude $f$. The transmission conditions in \eqref{c:setup-full} therefore give,
wherever the quotients are defined,
\begin{equation}
 \mu_-\left(s_-\frac{j_1'(s_-)}{j_1(s_-)}-1\right)
 -\tau\mu_+\left(s_+\frac{h_1^{(1)\prime}(s_+)}{h_1^{(1)}(s_+)}-1\right)=0,
 \qquad s_\pm=c_\pm z,\quad c_\pm=R\sqrt{\rho_\pm/\mu_\pm}.
 \label{eq:z-sphere-rotation-det}
\end{equation}
Let $s_n$ be any positive zero of $j_2$, put $\omega_n=s_n/c_-$ and
$t_n=c_+\omega_n$. By the recurrence $s j_1'-j_1=-s j_2$, the traction of
$e_a=j_1(k_-r)(a\times\nu)$ vanishes on $\Gamma$ for $z=\omega_n$. Thus
$(e_a,0)$ solves \eqref{c:sp-strong-limit} and
$\omega_n\in\Lambda_{\rm TE}$. At $s_n$,
$j_2'(s_n)=j_1(s_n)\ne0$ by the recurrence and uniqueness for the
Bessel equation. Since $s j_1'/j_1-1=-s j_2/j_1$, its derivative at $s_n$
is $-s_n$. The outgoing function $h_1^{(1)}$ has no positive real zeros,
so the exterior quotient in \eqref{eq:z-sphere-rotation-det} is
holomorphic near $t_n$.
The implicit-function theorem applied to \eqref{eq:z-sphere-rotation-det}
at $(z,\tau)=(\omega_n,0)$ now gives one simple scalar branch at each
fixed $\omega_n$, with
\begin{equation}
 z_n(\tau)=\omega_n-\tau\frac{\mu_+}{\mu_-c_-s_n}
 \left(t_n\frac{h_1^{(1)\prime}(t_n)}{h_1^{(1)}(t_n)}-1\right)
 +O(\tau^2).
 \label{eq:sphere-positive-shift}
\end{equation}
The spherical Bessel Wronskian gives
$\operatorname{Im}(t h_1^{(1)\prime}(t)/h_1^{(1)}(t))
=1/(t|h_1^{(1)}(t)|^2)>0$ for $t>0$
\cite[\S\S10.50--10.51]{NISTDLMF10}. The width is therefore of order
$\tau$, entirely due to shear radiation. Each branch has angular
multiplicity three within this sector. The small root of the same
equation is analyzed in Section~\ref{subsec:z-sphere-rotation}.

We next consider the spheroidal fields of degree one.
Let $y$ be a real spherical harmonic of degree one with
$\|y\|_{L^2(\mathbb S^2)}=1$, and denote by $S[f]$ the
displacement in \eqref{eq:z-poloidal-mode} for $\ell=1$.
Since $\Delta p=0$, the regular spheroidal solutions of the
interior equations in \eqref{c:sp-strong-limit} associated
with $y$ are of the form
$e=A S[j_1(kr)]+B\nabla(ry)$ and
$p=B\rho_-\omega^2ry$, where $k=\omega\sqrt{\rho_-/\mu_-}$.

Since $\nabla(ry)$ is constant, the tangential traction condition
reduces, by \eqref{eq:z-shear-columns}, to
$j_1''(s)=0$, where $s=kR$. At each positive zero $s$ of
$j_1''$, the spherical Bessel equation gives
$sj_1'(s)-j_1(s)=-s^2j_1(s)/2$, with $j_1(s)\ne0$.
The radial traction condition then gives
$B=-2Aj_1(s)/R$. Choosing $B=4/s^2$, we obtain
\begin{equation}
\label{eq:sphere-spheroidal-datum}
 \gamma_\Gamma e=\nabla_Sy,\qquad
 \Theta=\frac{p}{\gamma_-}
       =\frac{4\mu_-}{\gamma_-R^2}ry,\qquad
 \|\nabla\Theta\|_{L^2(B_R)}^2
       =\frac{16\mu_-^2}{\gamma_-^2R}.
\end{equation}
Radial integration using
\cite[Eqs.~10.22.5, 10.47.3 and~10.51.2]{NISTDLMF10}
gives $M_s:=m(e,e)=\rho_-R^3(1-6/s^2)$.

Let $\omega=s/c_-$ belong to an admissible outgoing
neighborhood and put $G=\gamma_\Gamma(e,\Theta)$.
Assumption~\ref{ass:te-pressure-h1} holds, since $\Theta$ is linear.
By spherical symmetry, the restriction of $C^{(1)}(\omega)$
to this sector is a scalar multiple of $I_3$.
Theorem~\ref{thm:te-first-order-resonances} and
Proposition~\ref{prop:te-positive-damping} therefore give
\begin{equation}
\label{eq:sphere-spheroidal-width}
 -\operatorname{Im}z_s(\tau)
 =\tau\left[
 \frac{\operatorname{Im}
 \langle\Lambda_\Gamma^+(\omega)G,\mathcal S_\omega G
 \rangle_\Gamma}{2\omega M_s}
 +\frac{8\lambda_{0,-}\mu_-}
 {T_0\gamma_-^2R^2(s^2-6)}
 \right]+o(\tau)\quad\text{as }\tau\to0.
\end{equation}
Both interior and exterior thermal losses are strictly
positive, since $\Theta$ and its Dirichlet trace are
nonconstant.
The first term is determined by the exterior columns of
Appendix~\ref{subsec:z-spherical-matrices} and does not depend on
$\lambda_{0,-}$, so the coefficient of $\tau$ is affine and increasing
in $\lambda_{0,-}$.

\section[Subwavelength resonances in three dimensions]{Subwavelength resonances in three dimensions}
\label{sec:zero-audited}

We first derive the static compliance and the two complementary reductions
for $d\in\{2,3\}$. The expansion of the outgoing exterior map that follows
is three-dimensional and yields the counts of
Theorem~\ref{main:subwavelength}.
Section~\ref{sec:planar-threshold} treats the planar threshold separately.
We retain the contrast scaling \eqref{c:setup-scaling} and the convention
$e^{-\I zt}$.

Recall $\cV$, $\mathcal R$ and $\cV_{\mathcal R}$ from \eqref{c:sp-forms},
and put $N_d=\dim\mathcal R=d(d+1)/2$. We assume
\eqref{c:setup-coefficients}, except that the exterior coupling may
vanish, in which case $\gamma_+=\eta_+=0$. 
In the three-dimensional threshold expansions below, $\Gamma$ and $D^+$
are connected.

\subsection{Static compliance and the two scales}
\label{subsec:z-scales}
The interior equations are
\begin{equation}
 \begin{cases}
 \Delta_-^*u+\rho_-z^2u-\gamma_-\nabla\theta=0,\\
 \Delta\theta+\I z\theta/\kappa_-+
             \I (z/\tau)\eta_-\Div u=0.
 \end{cases}
 \label{eq:z-exact-pde}
\end{equation}
The ratios $z/\tau$ in the heat equation and $z^2/\tau$ in the
equations for the rigid motions suggest the following two scalings.
\begin{equation}
 \begin{array}{c|c|c}
  \text{scale}&\text{leading interior displacement}&\text{reduced problem}\\ \hline
  z=\sqrt\tau\,w,\quad w\ne0
      &r\in\mathcal R&\text{rigid stiffness matrix}\\
  z=\tau{\varpi},\quad {\varpi}\ne0
      &r+S\theta&\text{conductivity--capacity pencil}.
 \end{array}
 \label{eq:z-two-scales}
\end{equation}
A planar disk calculation below also gives the scale
$\tau/|\log\tau|$ for its constant-temperature mode.

\begin{proposition}
\label{prop:te-static-kernel}
At fixed $\tau>0$, the homogeneous static transmission problem has trivial
kernel if $u^+,\theta^+\to0$ at infinity, the elastic and thermal energies
are finite, and the outer boundary work tends to zero. On the other hand,
the limiting pencil \eqref{c:sp-limiting-pencil} satisfies
\begin{equation}
 \ker A_0(0)=\{(r+S\theta,\theta):
                  r\in\mathcal R,\ \theta\in L^2(D)\},
 \label{eq:te-joint-zero-kernel}
\end{equation}
where the bounded static compliance $S:L^2(D)\to\cV_{\mathcal R}$ is defined by
\begin{equation}
 a(S\theta,v)=\gamma_-(\theta,\Div v)\quad(v\in\cV).
 \label{eq:te-static-compliance}
\end{equation}
Neither statement counts the resonances converging to zero.
\end{proposition}
\begin{proof}
At $z=0$ the heat equation decouples. Green's identity in the two phases
and heat-flux continuity give
\begin{equation*}
 \lambda_{0,-}\|\nabla\theta^-\|_{L^2(D)}^2+
 \lambda_{0,+}\|\nabla\theta^+\|_{L^2(D^+)}^2=0.
\end{equation*}
Continuity and the reference at infinity give $\theta=0$. The mechanical
identity then gives $\tau^{-1}a(u^-,u^-)+a_+(u^+,u^+)=0$. By positivity of the elastic energy, $u^\pm$ are rigid motions, and
decay together with continuity gives $u^\pm=0$. For the second assertion, the thermal row of $A_0(0)$ is zero. By the
first estimate in \eqref{eq:te-infsup-korn} and Lax--Milgram on
$\cV_{\mathcal R}$, \eqref{eq:te-static-compliance} defines the static
compliance $S$. Subtracting it from the mechanical row gives
$a(u-S\theta,v)=0$ for all $v\in\cV$, hence $u-S\theta\in\mathcal R$.
This proves \eqref{eq:te-joint-zero-kernel}.
\end{proof}

\begin{proposition}
\label{prop:te-joint-zero-kernel}
The capacity form
\begin{equation}
 c(\theta,\psi)=h_-(\Div S\theta,\psi)
              =T_0a(S\theta,S\psi)
 \label{eq:te-capacity-form}
\end{equation}
is an inner product equivalent to the $L^2(D)$ inner product. For a constant
$C$, the compliance is
\begin{equation}
 SC=\frac{\gamma_-C}{d\lambda_-+2\mu_-}\,x
                      \pmod{\mathcal R}.
 \label{eq:te-uniform-expansion}
\end{equation}
\end{proposition}
\begin{proof}
Taking complex conjugates in \eqref{eq:te-static-compliance}, with $\psi$
in place of $\theta$ and $v=S\theta$, gives
$a(S\theta,S\psi)=\gamma_-(\Div S\theta,\psi)$, which is the second
equality in \eqref{eq:te-capacity-form} since $h_-=T_0\gamma_-$. By \eqref{eq:te-static-compliance} and the inf--sup estimate in
\eqref{eq:te-infsup-korn},
$\|\theta\|_{L^2(D)}\le C_0\|S\theta\|_{H^1(D)}$. Together with the first
estimate in \eqref{eq:te-infsup-korn} and the boundedness of $S$,
$c_0\|\theta\|_{L^2(D)}^2\le c(\theta,\theta)\le C_0\|\theta\|_{L^2(D)}^2$.
For $u=\alpha x$,
$a(u,v)=\alpha(d\lambda_-+2\mu_-)\int_D\Div\overline v\dd x$, and the
right-hand side of \eqref{eq:te-static-compliance} with $\theta=C$ is
$\gamma_-C\int_D\Div\overline v\dd x$. Hence
$\alpha=\gamma_-C/(d\lambda_-+2\mu_-)$, which proves
\eqref{eq:te-uniform-expansion}.
\end{proof}

\subsection{Exact complementary elimination}
\label{subsubsec:te-zero-schur}
At nonzero $z$, write the outgoing exterior Dirichlet-to-Neumann map as
\begin{equation}
 \Lambda_\Gamma^+(z)=\begin{pmatrix}L_{uu}(z)&L_{u\theta}(z)\\
                 L_{\theta u}(z)&L_{\theta\theta}(z)\end{pmatrix}.
 \label{eq:te-exterior-blocks}
\end{equation}
The thermal output is the conductive flux $\lambda_{0,+}\partial_\nu\theta$;
$\nu$ points out of $D$, not out of the exterior. In boundary pairings we omit the trace operator $\gamma_\Gamma$. Let $r_1,\ldots,r_{N_d}$ be mass-orthonormal, write
$Rc=\sum c_jr_j$, and set $u=Rc+w$. Define on $\cV_{\mathcal R}$
\begin{equation}
 \langle A_Qw,v\rangle=a(w,v)-z^2m(w,v)
                         -\tau\langle L_{uu}(z)w,v\rangle.
 \label{eq:te-AQ}
\end{equation}
It is invertible whenever
\begin{equation}
 |z|^2+\tau\|L_{uu}(z)\|<c_Q,
 \label{eq:te-AQ-smallness}
\end{equation}
and the exact complementary solution is
\begin{align}
 W_Rc&=A_Q^{-1}(\tau L_{uu}(z)Rc)|_{\cV_{\mathcal R}^*},
 \label{eq:te-WR}\\
 W_\theta\theta&=A_Q^{-1}
    \{\gamma_-(\theta,\Div\cdot)+\tau L_{u\theta}(z)\theta\}
                         |_{\cV_{\mathcal R}^*}.
 \label{eq:te-Wtheta}
\end{align}
Put $w=W_Rc+W_\theta\theta$ and
$k(z;\theta,\psi)=\lambda_{0,-}[(\nabla\theta,\nabla\psi)
-\I z(\theta,\psi)/\kappa_-]-\langle L_{\theta\theta}(z)\theta,\psi\rangle.$\\
The remaining two equations are exactly
\begin{equation}
 \begin{pmatrix}F_{RR}&F_{R\theta}\\G_R&D_\theta\end{pmatrix}
          \binom{c}{\theta}=0,
 \label{eq:te-zero-block-system}
\end{equation}
where
\begin{align}
 (F_{RR}c)_i&=-z^2c_i-\tau
       \langle L_{uu}(z)(R+W_R)c,r_i\rangle,
 \label{eq:te-FRR}\\
 (F_{R\theta}\theta)_i&=-\tau\langle
       L_{uu}(z)W_\theta\theta+L_{u\theta}(z)\theta,r_i\rangle,
 \label{eq:te-FRT}\\
 \langle G_Rc,\psi\rangle&=-\I(z/\tau)h_-(\Div W_Rc,\psi)
       -\langle L_{\theta u}(z)(R+W_R)c,\psi\rangle,
 \label{eq:te-GR}\\
 \langle D_\theta\theta,\psi\rangle&=k(z;\theta,\psi)
       -\I(z/\tau)h_-(\Div W_\theta\theta,\psi)
       -\langle L_{\theta u}(z)W_\theta\theta,\psi\rangle.
 \label{eq:te-Dtheta}
\end{align}

\begin{proposition}
\label{prop:te-zero-schur}
Under \eqref{eq:te-AQ-smallness}, \eqref{eq:te-zero-block-system} is equivalent
to the outgoing transmission resonance equation. Where $D_\theta$ is
invertible it reduces to the $N_d\times N_d$ matrix
\begin{equation}
 \mathcal M_R=F_{RR}-F_{R\theta}D_\theta^{-1}G_R.
 \label{eq:te-rigid-schur}
\end{equation}
Where $F_{RR}$ is invertible it instead reduces to
\begin{equation}
 \mathcal P_{\rm th}=D_\theta-G_RF_{RR}^{-1}F_{R\theta}.
 \label{eq:z-thermal-schur}
\end{equation}
Both factorizations preserve algebraic multiplicity on their respective
invertibility regions. In particular, a pole of an eliminated inverse is
not, by itself, a resonance.
\end{proposition}
\begin{proof}
Projection of the mechanical equation onto $\cV_{\mathcal R}$ gives
\eqref{eq:te-WR}--\eqref{eq:te-Wtheta}. Testing it against $r_i$ uses
$a(u,r_i)=0$, $\Div r_i=0$, and $m(w,r_i)=0$. Dividing only the exact thermal
row by $\tau$ gives the second row of \eqref{eq:te-zero-block-system}.
The stated Schur complements follow by invertible holomorphic triangular
block operations. These operations also prove the multiplicity assertion.
\end{proof}
\begin{proposition}
\label{prop:te-pole-char}
Fix $\tau>0$ and let $\mathcal U$ be a disk with
$0\notin\overline{\mathcal U}$ on which the outgoing Dirichlet problems
outside $B_R$ and outside $D$ are uniquely solvable, with holomorphic
solution operators, and \eqref{eq:te-AQ-smallness} holds. Let $H(z)$ be a finite matrix obtained
from \eqref{eq:te-zero-block-system} by eliminating blocks that are
invertible on $\mathcal U$, and assume $\det H\not\equiv0$. Then
Theorem~\ref{c:fred-meromorphic} and Proposition~\ref{c:fred-reduction}
hold with $\mathcal O$ replaced by $\mathcal U$. The resonances in
$\mathcal U$ are the zeros of $\det H$, and their algebraic
multiplicities are the orders of these zeros. For $d=3$ the assumption on
the exterior Dirichlet problem holds for small $|z|$ on the continuation
of Theorem~\ref{thm:z-exterior3}. The
same statements hold in an invariant angular sector of a planar disk.
\end{proposition}
\begin{proof}
For fixed $\tau>0$, $z\mapsto z/\tau$ and $z\mapsto z/\sqrt\tau$ are
biholomorphic changes of local coordinate. On $\mathcal U$ the operator $P(z)$ in \eqref{c:fred-poisson-dr} is
defined and holomorphic, and the exterior part of a resonant state is
$U^+=P(z)\gamma_\Gamma U^-$. Lifting the trace on $\Gamma$ by this solution operator, as in
\eqref{c:fred-schur-equivalence}, expresses the transmission pencil
$\mathscr A_\tau(z)$ as its interior pencil plus an invertible exterior
block, up to holomorphic invertible factors. In three dimensions, Theorem~\ref{thm:z-exterior3} applied to $B_R$ gives
$\Lambda_R(s^2)$ holomorphic for $s$ near zero, where $z=s^2$. Define
$\mathscr B_R(z)$ by \eqref{c:fred-shell-form} with this $\Lambda_R$. By
\eqref{c:setup-volume-forms}, \eqref{eq:z-dtn-thermal} and
\eqref{eq:z-dtn-mechanical}, $\mathscr B_R(0)$ is upper triangular.
Its diagonal forms are the static elastic and thermal energies in
$D_R$ plus the corresponding energies outside $B_R$. They are
coercive for fields vanishing on $\Gamma$ by Korn's and Poincar\'e's
inequalities. Hence $\mathscr B_R(s^2)^{-1}$ exists and is holomorphic
for $s$ near zero. The resulting DtN map on $\Gamma$ agrees with that of
Theorem~\ref{thm:z-exterior3} for $z=\I t$, $t>0$ small, by uniqueness
for the decaying exterior Dirichlet problem, and hence for $s$ near zero
by holomorphy in $s$. In a disk sector the same lifting and
reconstruction commute with its angular projection. As in the proofs of Proposition~\ref{c:fred-reduction} and
Theorem~\ref{c:sp-resonance-count}, holomorphic triangular block
operations are applied successively to the mechanical complement, to the
block in Proposition~\ref{prop:te-zero-schur} appropriate to the scale,
and to the complement of the selected limiting eigenspace. The inverse of
the resulting diagonal pencil consists of $H^{-1}$ and holomorphic blocks.
The adjugate formula gives finite-rank principal parts, and the invertible
factors preserve characteristic multiplicity
\cite{GohbergSigal1971}.
The estimates on the contours in the proofs below supply the required
invertible point. In an exact separated-variable determinant the same
argument uses a local basis of regular interior and outgoing exterior
solutions; the unquotiented determinant also applies when an impedance
quotient has a pole.
\end{proof}
The disk calculations use the outgoing logarithmic Hankel branches in the indicated
angular sectors. All counts below are local on these continuations.

\subsection{The exterior threshold expansion in three dimensions}
\label{subsec:z-exterior3}
For this subsection coefficients without a subscript refer to the exterior.
Set
\begin{equation}
 L=\lambda+2\mu,\quad \epsilon=\frac{\gamma\eta\kappa}{L},\quad
 A=\frac{1+\epsilon}{\kappa},\quad
 \alpha=\frac{\epsilon}{12\pi L(1+\epsilon)},\quad
 \beta=\alpha\sqrt{\frac A2}.
 \label{eq:z-exterior-constants}
\end{equation}
The longitudinal roots satisfy
\begin{equation}
 {\xi_T}=k_T^2=\I A z+O(z^2),\qquad
 {\xi_E}=k_E^2=\frac{\rho}{L(1+\epsilon)}z^2+O(z^3),\qquad
 {\xi_s=k_s^2}=\rho z^2/\mu.
 \label{eq:te-threshold-wavenumbers}
\end{equation}
On the continuation from $z>0$, $k_T=e^{\I\pi/4}\sqrt{Az}(1+O(z))$.
All continuations below are parametrized by $s=\sqrt z$.

Let $N$ be the decaying static elastic exterior DtN map, and $N_0$ the
decaying scalar Laplace exterior DtN map. For boundary displacement $g$ let
$U_g$ be its decaying static elastic extension and define its resultant
\begin{equation}
 \mathcal F(g)=-\int_\Gamma Ng\,\dd S\in\C^3.
 \label{eq:z-force}
\end{equation}
The integral is interpreted by duality against constant vectors.

\begin{theorem}
\label{thm:z-exterior3}
The exterior map $\Lambda_\Gamma^+(z)$ in \eqref{eq:te-exterior-blocks} is
holomorphic at $s=0$ on the outgoing continuation $z=s^2$. In boundary
Sobolev operator norms it satisfies
\begin{equation}
\begin{aligned}
 L_{\theta\theta}(z)&=\lambda_{0,+}N_0+O(\sqrt z),&
 L_{\theta u}(z)&=O(z),
 \label{eq:z-dtn-thermal}
\end{aligned}
\end{equation}
\begin{equation}
\begin{aligned}L_{u\theta}(z)&=L_{u\theta}^{0}+O(\sqrt z),&
 L_{uu}(z)&=N+\I\alpha k_T\mathcal F^*\mathcal F+zN_1+O(z^{3/2}).
 \label{eq:z-dtn-mechanical}
\end{aligned}
\end{equation}
Here $\langle\mathcal F^*\mathcal Fg,h\rangle
=\mathcal F(g)\cdot\overline{\mathcal F(h)}$ and $L_{u\theta}^0$ is the
value of $L_{u\theta}$ at $s=0$.
The matrix elements of $N_1$ on real data are purely imaginary.
\end{theorem}
\begin{proof}
Write $\Phi_k(r)=e^{\I kr}/(4\pi r)$ and
\begin{equation*}
 w_T=\frac{{\xi_T}-q}{L({\xi_T-\xi_E})},\qquad
 w_E=\frac{q-{\xi_E}}{L({\xi_T-\xi_E})},\qquad q=\I z/\kappa.
\end{equation*}
Then $w_T\to\epsilon/[L(1+\epsilon)]$,
$w_E\to1/[L(1+\epsilon)]$. Fourier inversion of the longitudinal and
transverse projectors gives the mechanical fundamental block
\begin{equation}
 \Gamma_{uu}=\mu^{-1}\Phi_{k_s}I+
 \nabla\nabla\left[
 w_T\frac{\Phi_0-\Phi_{k_T}}{{\xi_T}}
 +w_E\frac{\Phi_0-\Phi_{k_E}}{{\xi_E}}
 -\mu^{-1}\frac{\Phi_0-\Phi_{k_s}}{k_s^2}\right].
 \label{eq:z-green-uu}
\end{equation}
Indeed its longitudinal Fourier multiplier is
$(t-q)/[L(t-{\xi_T})(t-{\xi_E})]$, $t=|{\boldsymbol{\xi}}|^2$; its transverse multiplier is
$1/[\mu(t-k_s^2)]$. Since
\begin{equation*}
 \frac{\Phi_0-\Phi_k}{k^2}
 =-\frac{\I}{4\pi k}+\frac r{8\pi}
        +\frac{\I k r^2}{24\pi}+O(k^2r^3),
\end{equation*}
the Hessian removes the $1/k$ term and gives
\begin{equation}
 \Gamma_{uu}=\Gamma_{\rm Kelvin}+\I\alpha k_TI+O(z)
 \quad\text{on bounded separation sets}.
 \label{eq:z-green-half}
\end{equation}
For the normalization with both scalar diagonal operators negative,
the other blocks are
\begin{equation*}
\begin{aligned}
 \Gamma_{u\theta}&=-\frac\gamma L\nabla
                          \frac{\Phi_{k_T}-\Phi_{k_E}}{{\xi_T-\xi_E}},\\
 \Gamma_{\theta u}&=\frac{\I z\eta}{L}\nabla^T
                          \frac{\Phi_{k_T}-\Phi_{k_E}}{{\xi_T-\xi_E}},\\
 \Gamma_{\theta\theta}&=\frac{{\xi_T}-k_p^2}{{\xi_T-\xi_E}}\Phi_{k_T}
                      +\frac{k_p^2-{\xi_E}}{{\xi_T-\xi_E}}\Phi_{k_E}.
\end{aligned}
\end{equation*}
Thus $\Gamma_{u\theta}\to\gamma\nabla r/(8\pi L)$,
$\Gamma_{\theta u}=O(z)$, and $\Gamma_{\theta\theta}\to\Phi_0$.
To obtain the corresponding operator-norm expansions between the
boundary Sobolev spaces, we estimate the kernel remainders near $x=y$. Let $G(s)$ be the full fundamental matrix and
$G_{\rm sing}=\operatorname{diag}(\Gamma_{\rm Kelvin},\Phi_0)$.
Choose $\chi\in C_c^\infty(\R^3)$ equal to one on all differences $x-y$
of points in a fixed collar of $\Gamma$. The series above, after the displayed spatial
derivatives, gives
\begin{equation}
 \chi(G(s)-G_{\rm sing})\in W^{2,1}(\R^3)^{4\times4}
 \quad\text{holomorphically in }s.
 \label{eq:z-kernel-norm}
\end{equation}
Indeed, apparent negative powers are spatial constants and vanish under
the indicated derivatives. Every remaining homogeneous term has degree
$\ell\ge0$, so its first two derivatives are at worst $O(r^{-2})$,
which is integrable in three dimensions. The boundary terms in integration
by parts over $r>\delta$ tend to zero, so these are also the weak
derivatives. The factorially convergent exponential series gives locally
uniform convergence in $W^{2,1}$.
For a surface density $\varphi\in H^{-1/2}(\Gamma)$, the adjoint trace
$J\varphi$ belongs to $H^{-1}(\R^3)$. Fourier transformation gives
\begin{equation}
 \|K*J\varphi\|_{H^1(\R^3)}
 \le C\|K\|_{W^{2,1}(\R^3)}
            \|\varphi\|_{H^{-1/2}(\Gamma)},
 \label{eq:z-kernel-trace-bound}
\end{equation}
since $(1+|{\boldsymbol{\xi}}|^2)|\widehat K({\boldsymbol{\xi}})|$ is bounded by
$C\|K\|_{W^{2,1}}$. Thus the local single-layer potential $\mathcal S(s)$
and its trace $V(s)$ are holomorphic in local $H^1$ and
$H^{-1/2}(\Gamma)\to H^{1/2}(\Gamma)$ operator norms. At zero,
\begin{equation}
 V(0)=\begin{pmatrix}V_{\rm el}&B_0\\0&V_{\rm L}\end{pmatrix},
 \label{eq:z-static-layer-matrix}
\end{equation}
where both diagonal static single layers are isomorphisms in three
dimensions, by their whole-space elastic and Laplace energy identities
and Lax--Milgram, cf.\ \cite[Corollary~8.13 and
Theorem~10.7]{McLean2000}. Hence $V(s)^{-1}$ is holomorphic near zero.
The weak exterior conormal operator $Q^+(s)$ is also holomorphic: for a
fixed lifting $E$ supported in the collar, its pairing is
$-a_+(s^2;\mathcal S(s)\varphi,E\psi)$ by Green's identity. The volume
coefficients are polynomial in $s^2$ and the potential is locally $H^1$.
Consequently $\Lambda^+(s^2)=Q^+(s)V(s)^{-1}$ is holomorphic in the
claimed trace operator norm, and Cauchy's formula controls its Taylor
remainders. In the physical upper-half-plane this layer solution is the
unique decaying Dirichlet solution; it therefore gives the outgoing
continuation. The triangular structure proves
\eqref{eq:z-dtn-thermal}.

For pure mechanical data $(g,0)$, the lower layer equation gives a
scalar density $O(z)$, since ${V_{\theta u}}=O(z)$ and ${V_{\theta\theta}}$
is invertible. The bounded upper block therefore contributes only $O(z)$
to the mechanical boundary equation and cannot change its half-order
coefficient. If $\varphi_g$ is the static elastic
single-layer density, the traction jump and zero interior resultant give
$\int_\Gamma\varphi_g=\mathcal F(g)$. The constant perturbation
$\I\alpha k_T\int_\Gamma\varphi_g$  changes the density, but its direct elastic
traction is zero. Hence the perturbed exterior traction is
$-\I\alpha k_TN(\mathcal F(g))$. Static reciprocity yields
\begin{equation*}
 \langle N a,h\rangle=-a\cdot\overline{\mathcal F(h)}
 \quad(a\in\C^3),
\end{equation*}
which proves the coefficient in \eqref{eq:z-dtn-mechanical}. All remaining
terms admit a series in $\sqrt z$. At $z=\I t$, $t>0$, the equations and
the decaying kernels are real. The coefficient of $z$ is consequently
purely imaginary on real data. This proves the assertions. The layer
mapping and jump framework is also described in
\cite{HsiaoSanchezVizuet2020}. The half-order coefficient is given by the calculation above.
\end{proof}

For thermal Dirichlet data, a $1/r$ temperature may produce a bounded
nondecaying angular displacement. The outgoing limiting map therefore
need not belong to the decaying static class in
Proposition~\ref{prop:te-static-kernel}.

\subsection{Slow thermal clusters in three dimensions}
\label{subsec:z-slow3}
Every cluster and algebraic count in this and the next subsection refers
to a fixed local sheet of $\sqrt z$ and a fixed limiting eigenvalue. Define
\begin{equation}\label{eq:te-thermal-static-form}
 k_0(\theta,\psi)=\lambda_{0,-}(\nabla\theta,\nabla\psi)_D
 -\lambda_{0,+}\langle N_0\theta,\psi\rangle_\Gamma.
\end{equation}
The static scalar extension defining $N_0$ tends to zero at infinity.
Its Dirichlet energy is positive also for nonzero constant boundary data.

\begin{theorem}[Thermal clusters]\label{thm:z-slow3}
The generalized eigenproblem
\begin{equation}\label{eq:te-slow-eigenproblem}
 k_0(\theta,\psi)=\sigma c(\theta,\psi),\qquad \psi\in H^1(D),
\end{equation}
has eigenvalues $0<\sigma_1\le\sigma_2\le\cdots\to\infty$, repeated
with multiplicity. For each fixed eigenvalue $\sigma$ of multiplicity $m$,
there are exactly $m$ outgoing resonances, counted algebraically, in a
sufficiently small fixed disk about $-i\sigma$ in the variable $z/\tau$,
for small $\tau$. They satisfy
\begin{equation}\label{eq:z-slow3-rate}
 z_j(\tau)=-i\tau\sigma+O(\tau^{3/2}),\qquad j=1,\ldots,m.
\end{equation}
\end{theorem}
\begin{proof}
The interior gradient and exterior Dirichlet energies make $k_0$ coercive
on $H^1(D)$, by the trace theorem and Poincar\'e's inequality. Since $c$ is equivalent to the $L^2$ inner product by
Proposition~\ref{prop:te-joint-zero-kernel}, its Riesz representative in the
$k_0$ Hilbert space is positive, compact and injective. The compact
self-adjoint spectral theorem proves the eigenvalue assertion and excludes
zero.

Put $z=\tau{\varpi}$ on a fixed disk about $-\I\sigma$ excluding zero. Static
mechanical inversion, \eqref{eq:te-WR}--\eqref{eq:te-Wtheta}, and
Theorem~\ref{thm:z-exterior3} give $W_R=O(\tau)$ and
$W_\theta=S+O(\tau)$ in their solution-operator norms. The rigid stiffness
matrix
\begin{equation}\label{eq:z-K}
 K_{ij}=-\langle Nr_j,r_i\rangle
\end{equation}
is positive definite. Its quadratic form is
$c^*Kc=a_+(U_{Rc},U_{Rc})$, and zero energy with decay gives $Rc=0$.
By \eqref{eq:te-FRR} and \eqref{eq:z-dtn-mechanical},
$F_{RR}/\tau=K+O(\sqrt\tau)$ is invertible, and the first row of
\eqref{eq:te-zero-block-system} with \eqref{eq:te-FRT} yields
\begin{equation}\label{eq:z-slow-rigid-coordinate}
 c=K^{-1}b(\theta)+O(\sqrt\tau)\|\theta\|_{H^1(D)},\qquad
 b_i(\theta)=\langle NS\theta+L_{u\theta}^0\theta,r_i\rangle.
\end{equation}
Hence $|c|\le C\|\theta\|_{H^1(D)}$. Because $\Div Rc=0$,
$\Div u=\Div S\theta+O(\tau)\|\theta\|_{H^1(D)}$ in $L^2(D)$.
Substitution in the second row of \eqref{eq:te-zero-block-system}, with
\eqref{eq:z-dtn-thermal}, gives
\begin{equation}\label{eq:z-slow-operator-limit}
 \mathcal P_{\rm th}(\tau,\tau{\varpi})=k_0-\I{\varpi} c+O(\sqrt\tau)
 \quad\text{in }\mathcal L(H^1(D),H^1(D)^*),
\end{equation}
uniformly and holomorphically on the chosen disk. Let $\theta_1,\ldots,\theta_m$ be a $c$-orthonormal basis of the eigenspace
${\mathcal E_\sigma}$ of $\sigma$ and let ${\mathcal E_\sigma^{\perp_c}}$
be its $c$-orthogonal complement in $H^1(D)$. In
this decomposition $k_0-\I{\varpi} c$ is block diagonal. It equals
$(\sigma-\I{\varpi})I_m$ on the eigenspace and is invertible on ${\mathcal E_\sigma^{\perp_c}}$ for ${\varpi}$
in the disk. By \eqref{eq:z-slow-operator-limit}, the block of
$\mathcal P_{\rm th}$ on ${\mathcal E_\sigma^{\perp_c}}$ is uniformly invertible for small $\tau$, and
eliminating it gives the Schur matrix
$H({\varpi})=(\sigma-\I{\varpi})I_m+O(\sqrt\tau)$. Hence
$|\det H({\varpi})-(\sigma-\I{\varpi})^m|<|\sigma-\I{\varpi}|^m$ on the boundary of the
disk for small $\tau$. By Rouch\'e's theorem, $\det H$ has exactly $m$
zeros in the disk, counted with multiplicity. If $H({\varpi})v=0$ with $|v|=1$,
then $|{\varpi}+\I\sigma|\le C\sqrt\tau$, which proves \eqref{eq:z-slow3-rate}.
By Propositions~\ref{prop:te-zero-schur} and~\ref{prop:te-pole-char},
these zeros are the resonances $z=\tau{\varpi}$ in the disk, with their
algebraic multiplicities.
\end{proof}

This result does not enumerate sequences with $z\to0$ and
$|z|/\tau\to\infty$, which would require estimates uniform in the thermal
mode number.

\subsection{Rigid clusters and damping criteria in three dimensions}
\label{subsec:z-rigid3}
For an eigenvalue $\kappa$ of $K$, write $E_\kappa\subset\mathbb C^6$
for its eigenspace, $P_\kappa$ for the orthogonal projection,
$\nu=\sqrt\kappa$ and $m_\kappa=\dim E_\kappa$. On that eigenspace set
\begin{equation}\label{eq:z-Dk}
 D_\kappa=P_\kappa\mathcal F_R^*\mathcal F_RP_\kappa,
 \qquad\mathcal F_Rc=\mathcal F(Rc).
\end{equation}

\begin{lemma}
\label{lem:z-rigid-temperature}
For $z=\sqrt\tau w$, with $w$ in a sufficiently small fixed complex
neighborhood of a positive number, $D_\theta^{-1}:H^1(D)^*\to H^1(D)$
is uniformly bounded. For bounded rigid coordinates, the exact response
satisfies
\begin{equation}\label{eq:z-rigid-small}
 \|\theta\|_{H^1(D)}+\|w_{\rm mech}\|_{H^1(D)}=o(|z|).
\end{equation}
Moreover,
\begin{equation}\label{eq:z-rigid-expansion}
 \tau^{-1}\mathcal M_R
 =K-\frac{z^2}{\tau}I_6-\I\alpha_+k_T\mathcal F_R^*\mathcal F_R
       -zN_{1,R}+o(|z|),
 \qquad (N_{1,R})_{ij}=\langle N_1r_j,r_i\rangle.
\end{equation}
\end{lemma}
\begin{proof}
Put $b=z/\tau$. Since $W_\theta-S=O(\tau+|z|^2)$,
$|b|(\tau+|z|^2)=O(|z|)$ and $L_{\theta u}=O(z)$, the Riesz
representative of $D_\theta$ in $H=(H^1(D),k_0)$ is
\begin{equation*}
 I-\I bC_0+E,\qquad (C_0\theta,\psi)_H=c(\theta,\psi),\qquad
 \|E\|=O(\sqrt{|z|}+|z|).
\end{equation*}
The compact operator $C_0$ is positive and injective. For $b$ in the
resulting small sector about the positive real axis, multiplication by
$e^{\I\pi/4}$ gives
\begin{equation*}
 |k_0(\theta,\theta)-\I bc(\theta,\theta)|
 \ge c_1\big(\|\theta\|_{H^1(D)}^2+|b|\|\theta\|_{L^2(D)}^2\big).
\end{equation*}
Thus $(I-\I bC_0)^{-1}$, and then $D_\theta^{-1}$, are uniformly bounded.
By \eqref{eq:te-GR}, $W_R=O(\tau)$ and $L_{\theta u}=O(z)$, we have
$G_R=O(z)$. Hence $\theta=-D_\theta^{-1}G_Rc=O(z)$ for bounded $c$.

For each fixed $f\in H$, the spectral theorem gives
$(I-\I bC_0)^{-1}f\to0$ as $|b|\to\infty$ in the sector, since every
spectral coefficient tends to zero and the inverse is uniformly bounded.
The convergence is uniform for $f$ in compact subsets of $H$, but not in
operator norm.
The finitely many columns of $G_R/z$ converge in $H^1(D)^*$, uniformly in
$w$, by Theorem~\ref{thm:z-exterior3} and \eqref{eq:te-WR}. The small
perturbation $E$ does not alter this strong convergence. Thus
$\theta=o(z)$ in $H^1(D)$, uniformly in $w$ and for bounded rigid
coordinates. Also $W_R=O(\tau)=o(z)$ and $W_\theta\theta=o(z)$.
Substitution into the first row of \eqref{eq:te-zero-block-system}, with
\eqref{eq:z-dtn-mechanical}, proves \eqref{eq:z-rigid-expansion}.
\end{proof}

\begin{theorem}[Rigid clusters]\label{thm:z-rigid3}
For each eigenvalue $\kappa$ of $K$, exactly
$m_\kappa$ outgoing resonances lie near $\nu$ in the scaled
variable $z/\sqrt\tau$, counted algebraically. If $d_j\ge0$ are the
eigenvalues of $D_\kappa$, they can be matched, with multiplicity, so that
\begin{equation}\label{eq:z-rigid3-leading}
 z_j(\tau)=\nu\sqrt\tau+
 (1-\I)\frac{\beta_+d_j}{2\sqrt\nu}\tau^{3/4}+O(\tau).
\end{equation}
If $\epsilon_+>0$, each $d_j>0$ gives a positive width of order
$\tau^{3/4}$, and the subspace on which this correction vanishes is
\begin{equation}\label{eq:z-forcefree-space}
 E_\kappa^{(0)}=E_\kappa\cap\ker\mathcal F_R.
\end{equation}
\end{theorem}
\begin{proof}
Set $z=\sqrt\tau w$ in \eqref{eq:z-rigid-expansion}. Since
$k_T=e^{\I\pi/4}\sqrt{A_+z}\,(1+O(z))$ and
$\beta_+=\alpha_+\sqrt{A_+/2}$ by \eqref{eq:z-exterior-constants}, we have
$-\I\alpha_+k_T=(1-\I)\beta_+\tau^{1/4}\sqrt w+O(\tau^{3/4})$. The block of
$K-w^2I_6$ on the orthogonal complement of $E_\kappa$ is invertible for
$w$ near $\nu$. Eliminating it gives the Schur matrix
\begin{equation*}
 (\kappa-w^2)I+(1-\I)\beta_+\tau^{1/4}\sqrt w\,D_\kappa
                  +O(\tau^{1/2}).
\end{equation*}
On a fixed circle about $\nu$ its determinant differs from
$(\kappa-w^2)^{m_\kappa}$ by $O(\tau^{1/4})$. Rouch\'e's theorem
gives the count. A unit null vector first gives
$|w-\nu|=O(\tau^{1/4})$. Since $D_\kappa$ is Hermitian, the first-order matrix is diagonal in an
orthonormal eigenbasis of $D_\kappa$, with entries
$\mu_j(w)=\kappa-w^2+(1-\I)\beta_+\tau^{1/4}\sqrt w\,d_j$. At a zero $w$
of the Schur determinant, $\min_j|\mu_j(w)|=O(\tau^{1/2})$. Since $w-\nu=O(\tau^{1/4})$, expansion at $\nu$ gives, for some $j$,
$w=\nu+(1-\I)\beta_+d_j\tau^{1/4}/(2\sqrt\nu)+O(\tau^{1/2})$. The zeros of the $\mu_j$ with distinct $\beta_+d_j$ are separated by a
multiple of $\tau^{1/4}$. Rouch\'e's theorem on circles of radius
$\rho\tau^{1/4}$ about them, with $\rho$ small, gives the multiplicities.
Multiplication by $\sqrt\tau$ proves \eqref{eq:z-rigid3-leading}.
By Lemma~\ref{lem:z-rigid-temperature}, $D_\theta$ is invertible in this
region. By Propositions~\ref{prop:te-zero-schur}
and~\ref{prop:te-pole-char}, the zeros of $\det\mathcal M_R$ are the
resonances, with the same algebraic multiplicities.
\end{proof}

Let $x_D=|D|^{-1}\int_Dx$ and write $r=a+\Omega(x-x_D)$. For a stiffness
eigenmode $r=Rc$, $c\in E_\kappa$, testing against constant translations
gives
\begin{equation}\label{eq:z-force-translation}
 \mathcal F(r)=\kappa\rho_-|D|\,a.
\end{equation}
Consequently \eqref{eq:z-forcefree-space} selects the stiffness eigenmodes
without translational component. Translation and rotation need not be
invariant subspaces of $K$ for a general shape. They are invariant for a sphere.

For force-free rigid data $r$, the static exterior elastic field satisfies
$U_r=O(|x|^{-2})$. Let $\Psi_r$ be the finite-Dirichlet-energy solution of
\begin{equation}\label{eq:z-psi}
 \Delta\Psi_r=-\eta_+\Div U_r\quad\text{in }D^+,\qquad
 \Psi_r|_\Gamma=0,\qquad \Psi_r\to0\quad(|x|\to\infty),
\end{equation}
and set
\begin{equation}\label{eq:z-B}
 B(r,s)=\frac{\lambda_{0,+}}{T_0}
              (\nabla\Psi_r,\nabla\Psi_s)_{D^+}.
\end{equation}
The harmonic source is $O(|x|^{-3})$ and belongs to $L^{6/5}(D^+)$.
By the Sobolev inequality and Lax--Milgram, the zero-trace problem
has a unique weak solution $\Psi_r\in L^6(D^+)$ with
$\nabla\Psi_r\in L^2(D^+)$. Interior estimates on unit balls give
$\Psi_r(x)\to0$ as $|x|\to\infty$. Thus $B$ is well defined and
nonnegative.

\begin{proposition}
\label{prop:z-forcefree-next}
Assume $\epsilon_+>0$. On the force-free rigid space,
$\langle N_1r,s\rangle=\I B(r,s)$. If $b_j\ge0$ are the eigenvalues of
$B$ compressed to $E_\kappa^{(0)}$, the resonances of
Theorem~\ref{thm:z-rigid3} with $d_j=0$ satisfy
\begin{equation}\label{eq:z-forcefree-rate}
 z_j(\tau)=\nu\sqrt\tau-\frac{\I b_j}{2}\tau+o(\tau).
\end{equation}
Furthermore,
\begin{equation}\label{eq:z-B-kernel}
 \ker B=\{r\in\mathcal R:\mathcal F(r)=0,
                            \ \Div U_r=0\text{ in }D^+\}.
\end{equation}
\end{proposition}
\begin{proof}
Let $(u_z,\theta_z)$ be the outgoing exterior solution with data $(r,0)$
on $\Gamma$, where $\mathcal F(r)=0$. In the proof of
Theorem~\ref{thm:z-exterior3}, the order-$\sqrt z$ term of the mechanical
single layer with density $\varphi_r$ is a constant matrix applied to
$\int_\Gamma\varphi_r=\mathcal F(r)=0$, and the thermal density is
$O(z)$. Hence, on bounded subsets of $D^+$,
\begin{equation*}
 u_z=U_r+\I zV_r+O(z^{3/2}),\qquad
 \theta_z=\I z\Psi_r+O(z^{3/2}).
\end{equation*}
Substitution into the exterior equations gives \eqref{eq:z-psi} and
$\Delta_+^*V_r=\gamma_+\nabla\Psi_r$ in $D^+$, with $V_r=0$ and
$\Psi_r=0$ on $\Gamma$. The order-$z$ term of $\Gamma_{uu}$ consists of a
constant matrix and a term homogeneous of degree one. The mixed terms
contributing at this order are the order-$z$ term of $\Gamma_{\theta u}$
and the static term of $\Gamma_{u\theta}$, both homogeneous of degree
zero. Since $\int_\Gamma\varphi_r=0$, each kernel acting on $\varphi_r$
may be replaced by its difference from its value at $x$, which improves
the estimate at infinity by one power of $|x|$. The static scalar layer
is $O(|x|^{-1})$. Hence
\begin{equation*}
 V_r=O(1),\quad\nabla V_r=O(|x|^{-1}),\qquad
 \Psi_r=O(|x|^{-1}),\quad\nabla\Psi_r=O(|x|^{-2}).
\end{equation*}
The thermal stress of $(u_z,\theta_z)$ has zero trace on $\Gamma$. Let
$s$ be rigid with $\mathcal F(s)=0$, so that $U_s=O(|x|^{-2})$, and let
$T$ be the elastic traction on $\Gamma$. By the preceding estimates the
boundary terms at infinity vanish in Betti's formula for $V_r$ and $U_s$
and in \eqref{eq:z-psi} for $\Psi_s$ tested with $\Psi_r$. With
\eqref{eq:z-dtn-mechanical} and \eqref{c:setup-coefficients}, this gives
\begin{equation*}
 \langle N_1r,s\rangle=\I\langle TV_r,s\rangle
 =\I\gamma_+(\Psi_r,\Div U_s)_{D^+}
 =\I\frac{\gamma_+}{\eta_+}(\nabla\Psi_r,\nabla\Psi_s)_{D^+}
 =\I B(r,s).
\end{equation*}
In view of \eqref{eq:z-rigid3-leading} for $d_j=0$, set
$w=z/\sqrt\tau=\nu+\sqrt\tau\,\zeta$, with $\zeta$ bounded.
In \eqref{eq:z-rigid-expansion}, the term $\mathcal F_R^*\mathcal F_R$
vanishes on $E_\kappa^{(0)}$ from both sides. Hence $E_\kappa^{(0)}$ is
coupled to its complement only through entries of order $O(z)$. The
inverse is $O(|z|^{-1/2})$ on the orthogonal complement of
$E_\kappa^{(0)}$ in $E_\kappa$ and bounded on the complement of
$E_\kappa$. Eliminating both gives Schur corrections $O(|z|^{3/2})$,
and the remaining matrix on $E_\kappa^{(0)}$ is
$(\kappa-z^2/\tau)I-\I zB+o(z)$. After division by $\sqrt\tau$, the
remaining matrix converges locally uniformly in $\zeta$ to
$-2\nu\zeta I-\I\nu B$, whose determinant vanishes at
$\zeta=-\I b_j/2$. Rouch\'e's theorem, as in the proof of
Theorem~\ref{thm:z-rigid3}, gives \eqref{eq:z-forcefree-rate}.
Finally $B(r,r)=0$ implies $\Psi_r=0$, and \eqref{eq:z-psi}, with
$\eta_+\ne0$, gives $\Div U_r=0$. The converse is immediate.
\end{proof}

If $\mathcal F(r)=0$ and $B(r,r)=0$, the width is $o(\tau)$ and a further
expansion is needed to determine its order. For an uncoupled
exterior, $\gamma_+=\eta_+=0$, the half-order term is absent and ordinary
elastic radiation gives the generic order-$\tau$ width. The small-coupling
limit is not uniform in $\tau$.

\subsection[Example of a ball]{{Example of a ball}}
The general subwavelength criteria yield two different widths even for a single ball.
Translations have nonzero resultant. A rotation has a divergence-free static
exterior extension, so both thermal damping coefficients vanish. Its exact
scalar equation resolves the remaining shear-radiation width. The coupled
transmission matrices used below are derived in
Appendix~\ref{subsec:z-spherical-matrices}.

\subsubsection[Rotations and shear radiation]{{Rotations and shear radiation}}
\label{subsec:z-sphere-rotation}
{In the toroidal sector of Section~\ref{subsec:sphere-positive}, the
interior traction vanishes quadratically as $z\to0$. Its balance with the
exterior traction in \eqref{eq:z-sphere-rotation-det} yields the branch
converging to a rigid rotation. Both quotients are defined near the
nonzero scaled roots considered below.}

\begin{theorem}
\label{thm:z-sphere-rotation}
Set
\begin{equation}
 c_3=\frac1R\sqrt{\frac{15\mu_+}{\rho_-}},\qquad
 b_3=\frac{75}{2R}\frac{\rho_+^{3/2}\sqrt{\mu_+}}{\rho_-^2}.
 \label{eq:z-sphere-rotation-constants}
\end{equation}
Equation~\eqref{eq:z-sphere-rotation-det} has exactly one simple scalar
zero near $z/\sqrt\tau=c_3$, and
\begin{equation}
\label{eq:z-sphere-rotation-expansion}
\begin{aligned}
 z_{\rm rot}^{(3)}(\tau)={}&c_3\sqrt\tau
 -c_3\left(\frac52\frac{\rho_+}{\rho_-}
                +\frac3{14}\frac{\mu_+}{\mu_-}\right)\tau^{3/2}
 -\I b_3\tau^2+O(\tau^{5/2}),\\
 -\operatorname{Im}z_{\rm rot}^{(3)}(\tau)
       ={}&b_3\tau^2+O(\tau^3).
\end{aligned}
\end{equation}
Its angular multiplicity is three and its negative-frequency counterpart
is $-\overline{z_{\rm rot}^{(3)}(\tau)}$. Thermal dissipation vanishes
identically for arbitrary coupling coefficients in both phases.
\end{theorem}
\begin{proof}
The spherical Bessel formulas \cite[\S10.49]{NISTDLMF10} give
\begin{equation}
 j_1(s)=\frac{\sin s}{s^2}-\frac{\cos s}{s},\qquad
 h_1^{(1)}(s)=-\frac{e^{\I s}(s+\I)}{s^2}.
 \label{eq:z-sphere-elementary}
\end{equation}
Consequently,
\begin{equation}
\label{eq:z-sphere-ratios}
\begin{aligned}
 s\frac{j_1'(s)}{j_1(s)}-1&=-\frac{s^2}{5}-\frac{s^4}{175}+O(s^6),\\
 s\frac{h_1^{(1)\prime}(s)}{h_1^{(1)}(s)}-1
   &=-3+\frac{s^2}{1-\I s}
     =-3+s^2+\I s^3-s^4+O(s^5).
\end{aligned}
\end{equation}
Dividing \eqref{eq:z-sphere-rotation-det} by $\rho_-R^2/5$ yields
\begin{equation}
\label{eq:z-sphere-expanded}
\begin{aligned}
 0={}&-z^2+c_3^2\tau-5\frac{\rho_+}{\rho_-}\tau z^2
     -\frac{\rho_-R^2}{35\mu_-}z^4
     -\I\frac{5\rho_+^{3/2}R}{\rho_-\sqrt{\mu_+}}\tau z^3+O(z^6)+O(\tau z^4).
\end{aligned}
\end{equation}
With $t=\sqrt\tau$ and $z=tw$, division by $t^2$ gives a holomorphic
function $F(t,w)$ with $F(0,w)=-w^2+c_3^2$. The implicit-function theorem
and coefficient comparison give a unique simple root near $c_3$ with
\begin{equation*}
 w(t)=c_3-c_3\left(\frac52\frac{\rho_+}{\rho_-}
                +\frac3{14}\frac{\mu_+}{\mu_-}\right)t^2
             -\I b_3t^3+O(t^4).
\end{equation*}
For real $t$, $\overline{F(t,w)}=F(-t,\overline w)$. Uniqueness implies
$w(-t)=\overline{w(t)}$. The $t^4$ coefficient is therefore real, proving
the sharper imaginary remainder. Finally,
$j_1(k_-r)=k_-r/3+O(k_-^3r^3)$, so a normalized interior field converges
to $a\times x$.
\end{proof}

\subsubsection[Translations and exterior diffusion]{{Translations and exterior diffusion}}
\label{subsec:z-sphere-translation}
For a sphere, the translational stiffness, mass and leading frequency are
\begin{equation}
 K_T=\frac{12\pi\mu_+R(\lambda_++2\mu_+)}{2\lambda_++5\mu_+},\qquad
 M_T=\frac{4\pi}{3}\rho_-R^3,\qquad c_T=\sqrt{K_T/M_T}.
 \label{eq:z-translation-constants}
\end{equation}
For a unit translation $a$, the static elastic single layer of a constant
vector density equals
$R(2\lambda_++5\mu_+)a/[3\mu_+(\lambda_++2\mu_+)]$ times its density
amplitude inside the ball, by integration of the Kelvin tensor. Its
resultant gives $K_T$, while the interior mass integral gives $M_T$.

\begin{corollary}
\label{cor:z-sphere-translation}
If $\epsilon_+>0$, the $\ell=1$ spheroidal determinant
\eqref{eq:z-sphere-six} has a translational branch of angular multiplicity
three satisfying
\begin{equation}
 z_{\rm tr}^{(3)}(\tau)=c_T\sqrt\tau+(1-\I)b_T\tau^{3/4}+O(\tau),
 \qquad b_T=\frac{\beta_+K_T^2}{2M_T\sqrt{c_T}}>0.
 \label{eq:z-sphere-translation}
\end{equation}
Thus $-\operatorname{Im}z_{\rm tr}^{(3)}\sim b_T\tau^{3/4}$, whereas the
rotational width is $b_3\tau^2$.
\end{corollary}
\begin{proof}
The force Gram matrix of the mass-normalized translations
$a/\sqrt{M_T}$ is $(K_T^2/M_T)I_3$. Spherical symmetry decouples
translations and rotations, and
$K_T/M_T<15\mu_+/(\rho_-R^2)$. Theorem~\ref{thm:z-rigid3} gives
\eqref{eq:z-sphere-translation}. The longitudinal--poloidal basis spans
the spheroidal sector, so these operator resonances are determinant
zeros. Rotational symmetry gives angular multiplicity three.
\end{proof}

\subsubsection[Radial thermal relaxation]{{Radial thermal relaxation}}
\label{subsec:z-spherical-slow}
For radial $\theta$, put
$\overline\theta=|B_R|^{-1}\int_{B_R}\theta$,
$L_-=\lambda_-+2\mu_-$ and $b=4\mu_-/(3\lambda_-+2\mu_-)$.
The static compliance satisfies
\begin{equation}
 \Div S\theta=\frac{\gamma_-}{L_-}
                       (\theta+b\overline\theta).
 \label{eq:z-radial-capacity}
\end{equation}
Writing $S\theta=f(r)\nu$, equilibrium and zero leading traction
give $\Div S\theta=\gamma_-\theta/L_-+C$ and
$L_-C=4\mu_-f(R)/R$. Integration of
$(r^2f)'=r^2\Div S\theta$ yields
$C=\gamma_-b\overline\theta/L_-$.
With $s=kR$ and $k^2=\sigma\gamma_-\eta_-/L_-$, the radial capacity
 equation has the solution
\begin{equation}
 \theta(r)=A\left[j_0(kr)-\frac{b}{1+b}\frac{3j_1(s)}s\right].
 \label{eq:z-radial-temperature}
\end{equation}
The exterior static temperature is $R\theta(R)/r$. Heat-flux continuity
therefore gives
\begin{equation}
\label{eq:z-radial-slow-equation}
\begin{aligned}
 &\lambda_{0,-}s j_0'(s)+\lambda_{0,+}
          \left[j_0(s)-\frac{4\mu_-}{L_-}\frac{j_1(s)}s\right]=0,\\
 &\sigma=\frac{L_-}{\gamma_-\eta_-}\frac{s^2}{R^2}.
\end{aligned}
\end{equation}
Its left-hand side at $s=0$ is
$\lambda_{0,+}(3\lambda_-+2\mu_-)/(3L_-)>0$, so zero is not a root.
Every fixed positive root produces an outgoing resonance cluster by
Theorem~\ref{thm:z-slow3}. The exact finite-$\tau$ condition is the
$\ell=0$ version of \eqref{eq:z-sphere-three}, wherever defined.

\section[The planar threshold and resonances of a disk]{{The planar threshold and resonances of a disk}}
\label{sec:planar-threshold}
We retain the interior scaling and material assumptions of
Section~\ref{sec:zero-audited} in $d=2$. For a general planar
inclusion, the static thermal comparison problem uses the bounded
exterior harmonic extension of the boundary temperature. For a disk,
we use the small-argument expansions of the Hankel functions on the
chosen outgoing logarithmic sheet to locate resonances in the
rotational and radial sectors.

\subsection[The planar thermal comparison problem]{{The planar thermal comparison problem}}
\label{subsec:z-planar-thermal}

Let $N_b$ be the Dirichlet-to-Neumann map of the bounded exterior
harmonic extension in two dimensions. Its limit at infinity is determined
by the Dirichlet data. Then
\begin{equation*}
 k_b(\theta,\psi)=\lambda_{0,-}(\nabla\theta,\nabla\psi)_D
   -\lambda_{0,+}\langle N_b\theta,\psi\rangle_\Gamma
\end{equation*}
is nonnegative, with kernel $\operatorname{span}\{1\}$.

\begin{proposition}
\label{prop:te-slow-comparison}
The pencil $k_b-\I{\varpi} c$ has a simple zero characteristic value and
discrete nonzero characteristic values ${\varpi_j}=-\I\sigma_j$,
$\sigma_j>0$. This comparison statement does not assert continuation
for the full outgoing problem on a general planar domain.
\end{proposition}
\begin{proof}
The form $k_b+c$ defines an equivalent inner product on $H^1(D)$.
Since $c$ is equivalent to the $L^2(D)$ inner product, Rellich's theorem
and the compact self-adjoint spectral theorem give a discrete spectrum
for $k_b(\theta,\psi)=\sigma c(\theta,\psi)$. Its zero eigenvalue is
simple since $\ker k_b=\operatorname{span}\{1\}$, and the remaining
eigenvalues are positive. The characteristic values are
$\varpi=-\I\sigma$.
\end{proof}

\subsection[Example of a disk]{{Example of a disk}}
In two dimensions the exterior harmonic extension, bounded at infinity,
of a constant boundary temperature is constant, so the static heat flux
vanishes. For the disk, the leading logarithmic term in the outgoing heat
flux gives this mode the relaxation scale $\tau/|\log\tau|$. We treat the
rotational and radial sectors in turn.

\subsubsection[Rotations and shear radiation]{{Rotations and shear radiation}}
\label{subsubsec:te-disk-rotation}

Let $D=B_R(0)\subset\R^2$. The azimuthal fields
\begin{equation}
 u^-(r,\varphi)=A J_1(k_-r)e_\varphi,\qquad
 u^+(r,\varphi)=B H_1^{(1)}(k_+r)e_\varphi,
 \qquad \theta^- =\theta^+=0,
 \label{eq:te-disk-fields}
\end{equation}
where $k_\pm=z\sqrt{\rho_\pm/\mu_\pm}$, are divergence free. Hence the
thermal equations hold with $\theta^\pm=0$, and these fields form an
invariant sector of the full thermoelastic transmission problem for
every $\tau$ and every coupling coefficient.
The tangential traction of $f(r)e_\varphi$ is
$\mu(f'(R)-f(R)/R)$, so the characteristic equation is
\begin{equation}
 \mu_-\left(s_-\frac{J_1'(s_-)}{J_1(s_-)}-1\right)
 -\tau\mu_+\left(s_+\frac{H_1^{(1)\prime}(s_+)}{H_1^{(1)}(s_+)}-1\right)=0,
 \qquad s_\pm=zR\sqrt{\rho_\pm/\mu_\pm}.
 \label{eq:te-disk-characteristic}
\end{equation}
Both denominators are nonzero for sufficiently small nonzero $z$ on
the chosen outgoing branch. Multiplying by their product gives the
equivalent $2\times2$ displacement--traction determinant.

\begin{theorem}[Planar rotational resonance]
\label{thm:te-disk-rotation}
Set
\begin{equation}
 c_*:=\frac1R\sqrt{\frac{8\mu_+}{\rho_-}},\qquad
 r_\rho:=\frac{\rho_+}{\rho_-},\qquad
 L_*:=\log\left(\frac{c_*R}{2}\sqrt{\frac{\rho_+}{\mu_+}}\right)
                    +\gamma_{\!E},
 \label{eq:te-disk-constants}
\end{equation}
where $\gamma_{\!E}$ is Euler's constant. On the outgoing continuation from positive real frequencies, the azimuthal
sector has exactly one simple resonance in a sufficiently small fixed
neighborhood of $c_*$ in the variable $z/\sqrt\tau$. It satisfies
\begin{equation}
 \begin{aligned}
 z_{\rm rot}(\tau)={}&c_*\sqrt\tau
      +c_*r_\rho\tau^{3/2}\log\tau+c_*\left(2r_\rho L_* -\frac{\mu_+}{6\mu_-}
                       -\I\pi r_\rho\right)\tau^{3/2}
      +O\bigl(\tau^{5/2}|\log\tau|^2\bigr).
 \end{aligned}
 \label{eq:te-disk-expansion}
\end{equation}
Consequently,
\begin{equation}
 -\operatorname{Im}z_{\rm rot}(\tau)
       =\pi c_*\frac{\rho_+}{\rho_-}\tau^{3/2}
          +O\bigl(\tau^{5/2}|\log\tau|^2\bigr).
 \label{eq:te-disk-width}
\end{equation}
With $A=2/k_-$, the interior displacement converges in $H^1(D)^2$
to the rigid rotation $r e_\varphi$. Thermal loss vanishes identically
on this branch.
\end{theorem}
\begin{proof}
The Bessel and Hankel expansions \cite[\S10.8]{NISTDLMF10} give
\begin{equation}
 s\frac{J_1'(s)}{J_1(s)}-1=-\frac{s^2}{4}-\frac{s^4}{96}+O(s^6),
 \label{eq:te-disk-J-expansion}
\end{equation}
and, on a fixed sector containing the positive real axis,
\begin{equation*}
 H_1^{(1)}(s)=-\frac{2\I}{\pi s}+\frac{s}{2}
 +\frac{\I s}{\pi}\bigl(\log(s/2)+\gamma_{\!E}-\tfrac12\bigr)
 +O(s^3\log s).
\end{equation*}
Factoring the leading term and differentiating the convergent logarithmic
series yields
\begin{equation}
 s\frac{H_1^{(1)\prime}(s)}{H_1^{(1)}(s)}-1
 =-2-s^2\bigl(\log(s/2)+\gamma_{\!E}\bigr)
                   +\frac{\I\pi}{2}s^2+O(s^4\log^2s).
 \label{eq:te-disk-H-expansion}
\end{equation}
Substitution into \eqref{eq:te-disk-characteristic}, followed by division
by $\rho_-R^2/4$, gives
\begin{equation}
 \begin{aligned}
 0={}&-z^2+c_*^2\tau
  +4r_\rho\tau z^2
          \left[\log\left(\frac{zR}{2}\sqrt{\frac{\rho_+}{\mu_+}}\right)
                         +\gamma_{\!E}\right]
  -2\I\pi r_\rho\tau z^2\\
 &-\frac{\rho_-R^2}{24\mu_-}z^4
   +O(z^6)+O(\tau z^4\log^2z).
 \end{aligned}
 \label{eq:te-disk-expanded-equation}
\end{equation}
With $z=\sqrt\tau\,w$, division by $\tau$ gives
$c_*^2-w^2+O(\tau|\log\tau|)=0$ uniformly on a small fixed disk about
$c_*$. Rouch\'e's theorem gives one zero there, hence a simple zero, and
at this zero the equation gives $w=c_*+O(\tau|\log\tau|)$.
Using
$\log(zR\sqrt{\rho_+/\mu_+}/2)+\gamma_{\!E}
 =\tfrac12\log\tau+L_*+O(\tau|\log\tau|)$
in \eqref{eq:te-disk-expanded-equation} gives
\eqref{eq:te-disk-expansion}. The remaining terms in the divided equation
are $O(\tau^2|\log\tau|^2)$.
Finally, $J_1(k_-r)=k_-r/2+O(k_-^3r^3)$ gives the limit
$r e_\varphi=(-x_2,x_1)$ for $A=2/k_-$.
\end{proof}

\subsubsection[Radial thermal relaxation]{{Radial thermal relaxation}}
For radial longitudinal modes of the disk $D=B_R\subset\R^2$, the
displacement--temperature and traction--flux columns at $r=R$ are
\begin{equation}
 \mathbf d=(f',b_k f)^T,\qquad
 \mathbf t=(2\mu(f''+k^2f)-\rho z^2f,\lambda_0 b_kf')^T,
 \label{eq:z-disk-radial-columns}
\end{equation}
where $f=J_0(kr)$ inside, $f=H_0^{(1)}(kr)$ outside, and $b_k$ and
the roots are given by \eqref{eq:z-longitudinal-mode} and
\eqref{eq:z-exact-roots}. For $\gamma_+=0$, the exterior columns are formed with the amplitudes
\eqref{audit18-regular-amplitudes}. Assembling the two columns
in each phase gives
\begin{equation}
 \det\begin{pmatrix}D_-&-D_+\\
        T_-&-\operatorname{diag}(\tau,1)T_+
       \end{pmatrix}=0.
 \label{eq:z-disk-radial-det}
\end{equation}
The heat-flux row is unscaled.

\begin{theorem}[Radial thermal resonances of a disk]
\label{thm:z-disk-slow}
Let $L_-=\lambda_-+2\mu_-$ and set
\begin{equation}
 \mathcal C_2=\frac{\pi R^2 h_-\gamma_-}{\lambda_-+\mu_-},\qquad
 a_2=\frac{4\pi\lambda_{0,+}}{\mathcal C_2}
     =\frac{4\lambda_{0,+}(\lambda_-+\mu_-)}{h_-\gamma_-R^2}>0.
 \label{eq:z-disk-slow-constants}
\end{equation}
Write $\mathcal L=|\log\tau|$. For all sufficiently small $\tau>0$,
a small fixed disk about $-\I a_2$ in the variable $z\mathcal L/\tau$
contains exactly one radial resonance on the chosen outgoing sheet.
It is simple, corresponds to the constant-temperature mode, and satisfies
\begin{equation}
 z_{\rm const}^{(2)}(\tau)
       =-\I a_2\frac\tau{\mathcal L}
          +O\left(\frac{\tau\log\mathcal L}{\mathcal L^2}\right).
 \label{eq:z-disk-slow-constant}
\end{equation}
For each fixed positive zero $s_j$ of $J_1$, there is also a simple
radial thermal resonance satisfying
\begin{equation}
 z_j^{(2)}(\tau)=-\I\tau\frac{L_-s_j^2}{\gamma_-\eta_-R^2}
                           +O(\tau/\mathcal L).
 \label{eq:z-disk-slow-positive}
\end{equation}
Both families are zeros of the determinant in \eqref{eq:z-disk-radial-det}.
\end{theorem}
\begin{proof}
Write $S\theta=g(r)e_r$. By \eqref{eq:te-static-compliance},
$L_-\nabla\Div S\theta=\gamma_-\nabla\theta$ in $D$ and
$L_-\Div S\theta-2\mu_-g/r-\gamma_-\theta=0$ at $r=R$. Integrating
$(rg)'=r\Div S\theta$ gives
\begin{equation*}
 \Div S\theta=\frac{\gamma_-}{L_-}
       \left(\theta+\frac{\mu_-}{\lambda_-+\mu_-}\overline\theta\right),
 \qquad \overline\theta:=|D|^{-1}\int_D\theta\,\dd x.
\end{equation*}
Thus $c(1,1)=h_-\int_D\Div S1\dd x=\mathcal C_2$, in agreement with
\eqref{eq:te-uniform-expansion}.
The radial exterior harmonic extension bounded at infinity is constant,
so the
comparison heat boundary condition is Neumann. Its positive radial modes
have zero mean, satisfy $J_1(s_j)=0$, and give the frequencies in
\eqref{eq:z-disk-slow-positive}.

Set $\ell_T(z)=\log(k_T(z)R/2)+\gamma_E-\I\pi/2$.
The convergent Hankel expansions \cite[\S10.8]{NISTDLMF10} give
\begin{equation}
 \frac{k_TH_0^{(1)\prime}(k_TR)}{H_0^{(1)}(k_TR)}
     =\frac1{R\ell_T(z)}+O(z|\log z|).
 \label{eq:z-disk-thermal-log}
\end{equation}
Inverting the two exterior columns in
\eqref{eq:z-disk-radial-columns} yields, for bounded radial boundary data,
\begin{equation}
 \lambda_{0,+}\partial_r\theta^+(R)
     =\frac{\lambda_{0,+}\theta(R)}{R\ell_T(z)}
                  +O(z|\log z|^2)(|u(R)|+|\theta(R)|).
 \label{eq:z-disk-exterior-heat}
\end{equation}
To see the inversion explicitly, set $d_j=f_j'(R)/f_j(R)$ for
$f_j(r)=H_0^{(1)}(k_jr)$, $j=E,T$. For coupled exterior coefficients
write $A_j$ for the boundary value of the $j$th potential. Then
$u(R)=d_EA_E+d_TA_T$ and $\theta(R)=b_EA_E+b_TA_T$. Consequently
\[
 \partial_r\theta^+(R)=d_T\theta(R)+b_E(d_E-d_T)A_E,\qquad
 A_E=\frac{u(R)-d_T\theta(R)/b_T}{d_E-d_T b_E/b_T}.
\]
On the disks considered below, $b_E=O(z^2)$, $b_T/z$ tends to a nonzero
constant, and $|d_E|,|d_T|\asymp |\log z|^{-1}$ by the Hankel series.
Since $d_E-d_Tb_E/b_T=d_E(1+O(z))$,
$|A_E|\le C(|\log z|\,|u(R)|+|z|^{-1}|\theta(R)|)$.
The identity for $\partial_r\theta^+$ and \eqref{eq:z-disk-thermal-log}
give \eqref{eq:z-disk-exterior-heat}. Also
$A_T=(\theta(R)-b_EA_E)/b_T$. The radial Bessel equation makes the total
traction $-2\mu_+u(R)/R-\rho_+z^2(A_E+A_T)$, which is uniformly bounded
by the boundary data. For an uncoupled exterior the thermal flux formula
reduces directly to $\lambda_{0,+}d_T\theta(R)$, and the elastic radial
traction follows from the elastic column alone. The radial interior
mechanical space contains no rigid motion, so Korn coercivity and this
bounded exterior traction give an $O(\tau+|z|^2)$ perturbation of static
mechanical elimination on the slow-frequency disks.
For $z=\tau\varpi$, the radial thermal pencil differs from the Neumann
comparison pencil by $O(\mathcal L^{-1})$, uniformly for $\varpi$ in a
small fixed disk about $-\I L_-s_j^2/(\gamma_-\eta_-R^2)$.
The positive radial eigenvalues are simple, so one-dimensional Schur
reduction and Rouch\'e's theorem give
\eqref{eq:z-disk-slow-positive}.

For the constant mode, put $z=\tau\zeta/\mathcal L$, with $\zeta$ in a
fixed disk about $-\I a_2$. The nonconstant radial thermal and radial
mechanical complements are uniformly invertible. With mean temperature
one, $\theta=1+O(1/\mathcal L)$ and
$u=S1+O(1/\mathcal L)+O(\tau)$ locally.
Integrating the heat equation and using \eqref{eq:z-disk-exterior-heat}
gives the scalar Schur equation
\begin{equation}
 -\frac{2\pi\lambda_{0,+}}{\ell_T(z)}
             -\I\frac z\tau\mathcal C_2
                  +O(\mathcal L^{-2})+O(|z||\log z|^2)=0.
 \label{eq:z-disk-mean-schur}
\end{equation}
The $O(\mathcal L^{-2})$ term includes the nonconstant thermal and capacity
corrections. Since
$\ell_T(z)=-\mathcal L/2+O(\log\mathcal L)$, multiplication by
$\mathcal L$ gives
$4\pi\lambda_{0,+}-\I\zeta\mathcal C_2
 +O(\log\mathcal L/\mathcal L)=0$.
Its limiting zero $-\I a_2$ is simple. Rouch\'e's theorem gives one simple
root with the error in \eqref{eq:z-disk-slow-constant}, on the fixed
outgoing sheet.
\end{proof}

\subsection{Dimensional comparison}
\label{subsec:z-summary}

The preceding results give the following locations and widths, subject
to the hypotheses of each theorem:
\begin{equation}
 \begin{array}{c|c|c}
 \text{case}&\text{leading location}&\text{leading width}\\ \hline
 \text{3D, rigid resultant visible}
   &\nu\sqrt\tau&\displaystyle\frac{\beta_+d}{2\sqrt\nu}\tau^{3/4}\\
 \text{3D, force-free with exterior compression}
   &\nu\sqrt\tau&\tfrac12 b\tau\\
 \text{3D, sphere rotation}
   &c_3\sqrt\tau&b_3\tau^2\\
 \text{2D, disk rotation}
   &c_*\sqrt\tau&\pi c_*\rho_+/\rho_-\,\tau^{3/2}\\
 \text{3D or radial sector of a disk, fixed $\sigma>0$}
    &-\I\tau\sigma&\tau\sigma\\
 \text{2D, disk constant thermal mode}
   &-\I a_2\tau/|\log\tau|&a_2\tau/|\log\tau|.
 \end{array}
 \label{eq:z-summary-table}
\end{equation}
The first row assumes $\epsilon_+>0$ and $d>0$. The second applies
to modes with $b>0$ and is absent for a ball. The spherical rotational law concerns
an exact invariant sector. The pure Lam\'e dichotomy
\cite{LiSiniLame2026} remains a mode-selection principle, but its powers
of $\tau$ change when the coupled exterior produces a thermal half-order
term.

\begin{remark}[Scope of the local reductions]
\label{rem:te-zero-scope}
The general three-dimensional results give local existence and algebraic
counting on fixed thermal and rigid scales and the first two rigid damping
tests. The exact spherical calculations determine rotational and
translational widths and radial thermal comparison frequencies.
For disks we obtain the rotational and radial thermal branches,
including the logarithmic constant mode. No uniform enumeration for
mode indices diverging with $\tau$, universal third damping law after
both cancellation tests, or general-domain planar translation
classification is asserted.
\end{remark}

\appendix
\section[Exact transmission matrices for a ball]{{Exact transmission matrices for a ball}}
\label{subsec:z-spherical-matrices}
Let $D=B_R\subset\R^3$, let ${y_{\ell m}}$ be a scalar spherical harmonic,
and let $\nabla_S$ denote the gradient on the unit sphere. With
$L=\lambda+2\mu$ and $f(r)=j_\ell(kr)$ inside or
$f(r)=h_\ell^{(1)}(kr)$ outside, the longitudinal modes are
\begin{equation}
 u=f'{y_{\ell m}}\nu+\frac f r\nabla_S{y_{\ell m}},\qquad
 \theta=b_k f{y_{\ell m}},\qquad b_k=\frac{\rho z^2-Lk^2}{\gamma}.
 \label{eq:z-longitudinal-mode}
\end{equation}
{The squared longitudinal wavenumbers are the two roots in $\xi=k^2$ of}
\begin{equation}
 \xi^2-\left(\frac{\I z}{\kappa}+\frac{\rho z^2}{L}
                      +\frac{\I z\gamma\eta^{\rm eff}}{L}\right)\xi
                  +\frac{\I\rho z^3}{\kappa L}=0,
 \qquad
 \eta^{\rm eff}=\begin{cases}\eta_-/\tau&\text{inside},\\
                              \eta_+&\text{outside}.
                 \end{cases}
 \label{eq:z-exact-roots}
\end{equation}
{For the acoustic and thermal roots $\xi_E$ and $\xi_T$, we continue the wavenumbers as}
$k_E=z\sqrt{{\xi_E}/z^2}$ and
$k_T=e^{\I\pi/4}\sqrt z\sqrt{{\xi_T}/(\I z)}$, with the remaining square
roots continued from their positive leading constants; a fresh principal
square root of ${\xi_E}$ need not preserve the acoustic radiation sheet.
For $\ell\ge1$, the poloidal shear mode is
\begin{equation}
 u=\frac{\ell(\ell+1)f}{r}{y_{\ell m}}\nu
             +\left(f'+\frac f r\right)\nabla_S{y_{\ell m}},
 \qquad\theta=0,\qquad k=k_s.
 \label{eq:z-poloidal-mode}
\end{equation}
Collect the boundary coefficients in
$\mathbf d=(u_r,u_t,\theta)^\top$ and
$\mathbf t=(t_r,t_t,\lambda_0\theta')^\top$. At $r=R$,
\begin{equation}
\label{eq:z-longitudinal-columns}
\begin{aligned}
 \mathbf d_L(f,k)&=(f',f/R,b_kf)^\top,\\
 \mathbf t_L(f,k)&=
 \left(2\mu(f''+k^2f)-\rho z^2f,
        2\mu(f'/R-f/R^2),\lambda_0 b_kf'\right)^\top,
\end{aligned}
\end{equation}
\begin{equation}
\label{eq:z-shear-columns}
\begin{aligned}
 \mathbf d_S(f)&=(\ell(\ell+1)f/R,f'+f/R,0)^\top,\\
 \mathbf t_S(f)&=
 \left(2\mu\ell(\ell+1)(f'/R-f/R^2),
       \mu\{f''+[\ell(\ell+1)-2]f/R^2\},0\right)^\top.
\end{aligned}
\end{equation}
For distinct longitudinal roots in each phase, let $D_\pm,T_\pm$
have columns $L_E,L_T,S$. The exact spheroidal resonance condition is
\begin{equation}
 \det\begin{pmatrix}D_-&-D_+\\
              T_-&-\operatorname{diag}(\tau,\tau,1)T_+
      \end{pmatrix}=0.
 \label{eq:z-sphere-six}
\end{equation}
When both displacement matrices are invertible, this is equivalent to
\begin{equation}
 \det\left[T_-D_-^{-1}
       -\operatorname{diag}(\tau,\tau,1)T_+D_+^{-1}\right]=0.
 \label{eq:z-sphere-three}
\end{equation}
For $\ell=0$, deleting the tangential row and the shear column gives a
$4\times4$ transmission determinant and, where defined, a $2\times2$
impedance determinant. At singular displacement matrices one uses the
unquotiented transmission determinant.

\medskip

These formulas are obtained as follows.
For ${y=y_{\ell m}}$ and $u=A(r){y}\nu+B(r)\nabla_S{y}$,
\begin{equation*}
\begin{aligned}
 t_r&=2\mu A'+\lambda\left[A'+2A/r-\ell(\ell+1)B/r\right]-\gamma\theta,\\
 t_t&=\mu\left[B'+(A-B)/r\right].
\end{aligned}
\end{equation*}
The longitudinal mode satisfies $\Div u=-k^2f{y}$ and
$\gamma b_k=\rho z^2-Lk^2$; substitution in the tractions and thermal
equation gives \eqref{eq:z-longitudinal-columns} and
\eqref{eq:z-exact-roots}. The poloidal mode has zero divergence and gives
\eqref{eq:z-shear-columns}. The two block rows of
\eqref{eq:z-sphere-six} impose Dirichlet and conormal continuity,
respectively, with mechanical tractions scaled by $\tau$ and conductive
flux unscaled.

\begin{remark}[Longitudinal columns for an uncoupled phase]
\label{audit18-regular-modal}
Put $q=\I z/\kappa$. At small nonzero frequencies with
${\xi_E\ne\xi_T}$, $q-{\xi_E}\ne0$ and $\rho z^2-L{\xi_T}\ne0$, the longitudinal columns can
instead be generated by $u=a\nabla(f{y_{\ell m}})$, $\theta=bf{y_{\ell m}}$,
with
\begin{equation}
 (a_E,b_E)=\left(1,\frac{\I z\eta^{\rm eff}{\xi_E}}{q-{\xi_E}}\right),\qquad
 (a_T,b_T)=\left(\frac\gamma{\rho z^2-L{\xi_T}},1\right).
 \label{audit18-regular-amplitudes}
\end{equation}
Their boundary columns are
\begin{equation}
\label{audit18-regular-tractions}
\begin{aligned}
 \mathbf d(a,b,f)&=(af',af/R,bf)^\top,\\
 \mathbf t(a,b,f)&=\left(
 2\mu a(f''+k^2f)-\rho z^2af,
 2\mu a(f'/R-f/R^2),\lambda_0bf'\right)^\top.
\end{aligned}
\end{equation}
Indeed, their amplitudes solve
$(\rho z^2-L\xi)a-\gamma b=0$ and
$(q-\xi)b-\I z\eta^{\rm eff}\xi a=0$, whose compatibility is
\eqref{eq:z-exact-roots}. For $\gamma\ne0$, they are holomorphic nonzero
rescalings of the original columns and preserve the local determinant
zeros and multiplicities. For $\gamma=\eta^{\rm eff}=0$, one has
${\xi_E}=\rho z^2/L$, ${\xi_T}=q$, and the pairs are $(1,0)$ and $(0,1)$.
Thus these columns also cover an uncoupled phase. They are local bases
on the stated nonsingularity region; impedance quotients are still
replaced by the unquotiented determinant at their poles.
\end{remark}

\end{document}